\documentclass[11pt,letterpaper]{article}
\usepackage[margin=0.98in,headheight=15pt,headsep=18pt,footskip=28pt]{geometry}
\usepackage{needspace}
\usepackage[T1]{fontenc}
\usepackage{lmodern,amsmath,amssymb,amsthm,mathtools,microtype,booktabs,xcolor,fancyhdr,tikz}
\usetikzlibrary{arrows.meta}
\definecolor{ink}{HTML}{205966}
\definecolor{rust}{HTML}{984323}
\definecolor{linkblue}{HTML}{164D91}
\usepackage[unicode,linktoc=all,colorlinks,linkcolor=linkblue,citecolor=linkblue,urlcolor=linkblue,
pdftitle={Arithmetic Matrix Approximation and Rank-Constrained Lifts},pdfauthor={Shuhong Gao}]{hyperref}
\newcommand{\Z}{\mathbb Z}
\newcommand{\Q}{\mathbb Q}
\newcommand{\R}{\mathbb R}
\newcommand{\SL}{\mathrm{SL}}
\newcommand{\diag}{\operatorname{diag}}
\newcommand{\dist}{\operatorname{dist}}
\newcommand{\norm}[1]{\left\lVert#1\right\rVert}
\newcommand{\lead}[1]{\textbf{\color{ink}#1}\enspace}
\newcommand{\tr}{\operatorname{tr}}
\newcommand{\nint}{\operatorname{nint}}

\newcommand{\sm}[1]{\left(\begin{smallmatrix}#1\end{smallmatrix}\right)}
\newtheorem{theorem}{Theorem}
\newtheorem{lemma}[theorem]{Lemma}
\newtheorem{corollary}[theorem]{Corollary}
\newtheorem{prop}[theorem]{Proposition}
\newcommand{\GL}{\mathrm{GL}}
\newcommand{\LL}{\mathcal L}
\newcommand{\rk}{\operatorname{rank}}
\newcommand{\RR}{\mathcal R}
\newcommand{\crit}{\mathcal S}

\newcommand{\eps}{\varepsilon}
\newcommand{\ip}[2]{\langle #1,#2\rangle_F}
\newcommand{\gap}{\mathfrak e}
\newcommand{\direrr}{\mathfrak u}
\newcommand{\ball}{\mathbb B}
\newcommand{\htm}[1]{\lvert #1\rvert_{\max}}
\newcommand{\SN}{\operatorname{Smith}}
\numberwithin{equation}{section}
\begin{document}
\thispagestyle{plain}
\begin{center}
{\LARGE\bfseries Arithmetic Matrix Approximation\\[4pt] and Rank-Constrained Lifts\par}
\medskip
{\large Shuhong Gao}\\[3pt]
{\small School of Mathematical and Statistical Sciences, Clemson University\\
Clemson, SC 29634-0975 \quad \texttt{sgao@clemson.edu}}
\par\medskip
{\small December 21, 2026\par}
\end{center}
\begin{abstract}
How closely can a low-rank rational matrix with a prescribed common denominator approximate a real matrix if we may adjust each entry by multiples of a fixed positive integer? In OpenAI's arithmetic tensor geometry, an index shared by two sites gives an identity matrix, and the question is how much rank a given accuracy requires. Nilsson described two limiting regimes as the denominator and the correction step grow. In one, a rank bound alone determines which matrices can be approached. In the other, certain subdeterminants must also lie on a common grid. We use elementary matrix operations to construct the approximants and give explicit convergence rates for the sets of attainable matrices and the minimum squared error. Several rates are sharp. In fixed dimension, our square construction runs in polynomial time for rational targets in a bounded family.
\end{abstract}

\clearpage
\pdfbookmark[1]{Contents}{contents}
\begingroup
\renewcommand{\baselinestretch}{.86}\small
\setlength{\parskip}{0pt}
\setcounter{tocdepth}{2}
\tableofcontents
\endgroup
\clearpage
\setlength{\parskip}{3pt plus 1pt minus 1pt}
\setlength{\abovedisplayskip}{5pt plus 2pt minus 2pt}
\setlength{\belowdisplayskip}{5pt plus 2pt minus 2pt}
\setlength{\belowdisplayshortskip}{3pt plus 1pt minus 1pt}
\setlength{\topsep}{4pt plus 1pt minus 1pt}
\section{Introduction}\label{sec:start}
How closely can a rational matrix of rank at most $r$ and common denominator $d$ approximate a real $m\times n$ matrix if we may adjust each entry by an integer multiple of $\mu$? How does the minimum error depend on the relative growth of the positive integers $d$ and $\mu$?

\lead{The identity in size two.}
Take $T=I_2$ and $r=1$. We use the Frobenius norm $\norm A_F=(\sum_{i,j}|A_{ij}|^2)^{1/2}$ for matrices and the Euclidean norm $\norm v_2$ for vectors. Without corrections the minimum squared error is one. Indeed, any $2\times2$ matrix $Z$ of rank at most one has a unit kernel vector $v$, so $\norm{I_2-Z}_F\ge\norm{(I_2-Z)v}_2=1$, with equality for $Z=\diag(1,0)$.

Now take $d=\mu=a$ for an integer $a\ge2$. Thus $aZ$ must be integral and we may add $aH$ for any integer matrix $H$. We use the size-two case of OpenAI's rank-one construction $Z_{ij}=a^{i-j}$~\cite[p.~21]{atg}. A single correction cancels the large entry,
\[
 I_2=\underbrace{\begin{pmatrix}1&a^{-1}\\ a&1\end{pmatrix}}_{Z}
       +\underbrace{\begin{pmatrix}0&0\\ -a&0\end{pmatrix}}_{\mu H}
       +\underbrace{\begin{pmatrix}0&-a^{-1}\\0&0\end{pmatrix}}_{E}.
\]
As $a\to\infty$, $\norm Z_F\to\infty$ while $Z+\mu H\to I_2$. The squared error $a^{-2}$ is optimal. Indeed, $E=0$ would give $Z=I_2-aH$ and hence $\det Z\equiv1\pmod a$, contradicting $\rk Z\le1$. Since $aE$ is integral, every feasible error has norm at least $1/a$. If we keep $\mu=a$ and set $d=1$, the same argument forces $E$ to be a nonzero integer matrix. The minimum squared error then returns to one, attained with $Z=\diag(1,0)$ and $H=0$.

\Needspace{10\baselineskip}
\lead{Two kinds of error.}
The example separates a correction $\mu H$ of unrestricted size from a residual $E$ of small norm. How much rank is needed for a given accuracy? We state the identity-matrix case of OpenAI's bound in arithmetic tensor geometry~\cite[Theorem~2.1]{atg}. Let $u\ge1$, $b\ge0$ and $q\ge1$ be integers, and let $0\le\eps<1$. If
\[
 I_u=Z+2^q H+E,\qquad 2^bZ,H\in\Z^{u\times u},\qquad
 \norm E_F\le\eps\sqrt u ,
\]
then
\[
 \rk Z\ \ge\ (1-\eps^2)u\,
 \frac{q-\log_2(1+\eps/\sqrt{1-\eps^2})}{q+b}.
\]
Here $\eps$ measures relative error since $\norm{I_u}_F=\sqrt u$. If $\eps\to0$ and $b/q\to0$, the required rank is at least $(1-o(1))u$. In the opening example with $a=2^q$, we have $b=q$ and $\eps=1/(\sqrt2\,a)$. The bound tends to one as $q\to\infty$, and rank one suffices.

\Needspace{12\baselineskip}
\phantomsection
\pdfbookmark[2]{The approximation problem}{approxproblem}
\lead{The approximation problem.}
We now fix the rank budget and minimize the error. Let $m,n,d,r,\mu$ be positive integers. For any $T\in\R^{m\times n}$, consider
\[
 T=Z+\mu H+E,\qquad dZ,H\in\Z^{m\times n},\qquad \rk Z\le r.
\]
Only $Z$ is subject to the rank bound. For a given absolute tolerance $\tau>0$, which targets $T$ admit such a decomposition with $\norm E_F\le\tau$? Along a given sequence $d,\mu\to\infty$, which targets admit errors tending to zero?

With $m,n,r$ fixed, define the set of attainable matrices
\begin{equation}\label{eq:family}
 \LL_{d,\mu}=\{Z+\mu H:\ dZ,H\in\Z^{m\times n},\ \rk Z\le r\}.
\end{equation}

\Needspace{8\baselineskip}
For any nonempty $S\subseteq\R^{m\times n}$ and any $T\in\R^{m\times n}$, define
\[
 \dist_S(T)=\inf_{X\in S}\norm{T-X}_F,\qquad \varphi_S(T)=\dist_S(T)^2.
\]
For $S=\LL_{d,\mu}$ we abbreviate these to $\dist_{d,\mu}(T)$ and $\varphi_{d,\mu}(T)$. Given $d,\mu,r$ and $T$, the approximation problem is to find an $X$ attaining
\[
 \varphi_{d,\mu}(T)=\min_{X\in\LL_{d,\mu}}\norm{T-X}_F^2 .
\]
A minimum exists because zero is feasible and the grid $d^{-1}\Z^{m\times n}$ has only finitely many points within distance $\norm T_F$ of $T$. Thus the tolerance $\tau$ is attainable exactly when $\varphi_{d,\mu}(T)\le\tau^2$.

Write $r_{\max}=\min(m,n)$. If $r\ge r_{\max}$, then $\LL_{d,\mu}=d^{-1}\Z^{m\times n}$ and entrywise rounding of $dT$ gives a minimizer after division by $d$. Henceforth assume $1\le r<r_{\max}$. For rational matrices the ranks over $\R$ and $\Q$ agree.

\Needspace{8\baselineskip}
\lead{The lift problem.}
Given $B\in\Z^{m\times n}$ and a positive integer $\nu$, find an integer matrix $C$ of minimum rank subject to $C\equiv B\pmod\nu$ entrywise. Any integer representative of this residue class is a \emph{lift}. We call $B$ \emph{$(\nu,r)$-liftable} if some lift has rank at most $r$.

Set $\nu=\mu d$. Clearing denominators turns the approximation problem into a search over liftable numerators. For every $B\in\Z^{m\times n}$,
\begin{equation}\label{eq:lift-test}
 B/d\in\LL_{d,\mu}
 \quad\Longleftrightarrow\quad
 B\text{ is }(\nu,r)\text{-liftable}.
\end{equation}
Indeed, $B/d=Z+\mu H$ gives $B=dZ+\nu H$, so $C=dZ$ is a lift. Conversely, a lift $C$ of rank at most $r$ gives $Z=C/d$ and $H=(B-C)/\nu$. With $\nu,r$ understood,
\[
 \varphi_{d,\mu}(T)=\frac{1}{d^2}
 \min_{\substack{B\in\Z^{m\times n}\\ B\ \text{liftable}}}\norm{dT-B}_F^2.
\]

\Needspace{7\baselineskip}
\lead{The possible limit sets.}
The rank bound on $Z$ restricts the minors of $X=Z+\mu H$ even when $X$ has full rank. Fix $r\le s\le r_{\max}$ and let $X_{I,J}$ denote the submatrix on $s$ rows $I$ and $s$ columns $J$ in increasing order. In the row expansion of the corresponding minor of $dX=dZ+\nu H$, any term using more than $r$ rows of $dZ$ vanishes by linear dependence. Every surviving term contains at least $s-r$ rows of $\nu H$ and is divisible by $\nu^{s-r}$. Dividing by $d^s$ gives
\begin{equation}\label{eq:minor-grid}
 \det X_{I,J}\in\delta_s\Z,\qquad
 \delta_s=\frac{\nu^{s-r}}{d^s}=\frac{\mu^{s-r}}{d^r},\qquad
 \rho_s=\delta_s^{1/s}\qquad (|I|=|J|=s).
\end{equation}
The \emph{spacing} $\delta_s$ is the gap between successive points of this grid. We call its $s$th root $\rho_s$ the \emph{scale} at order $s$. In size two with $r=1$, the determinant spacing is $\mu/d$. For fixed $s$ and $\zeta>0$, Hadamard's inequality gives $|\det X_{I,J}|\le\zeta^s$ whenever $\norm X_F\le\zeta$. If $\delta_s\to\infty$, eventually $\delta_s>\zeta^s$, forcing all these minors to vanish.

Let $\RR_0=\{0\}$. For integers $1\le s\le r_{\max}$ and real $\lambda>0$, define
\begin{align*}
 \RR_s&=\{X\in\R^{m\times n}:\rk X\le s\},\\
 \crit_s(\lambda)&=\{X\in\RR_s:\det X_{I,J}\in\lambda^s\Z
           \text{ for all } |I|=|J|=s\}.
\end{align*}
If $\rk X<s$, every $s$-minor of $X$ vanishes. Since $0\in\lambda^s\Z$, such an $X$ belongs to $\crit_s(\lambda)$. The definition also requires rank at most $s$, so
\[
 \RR_{s-1}\subseteq\crit_s(\lambda)\subseteq\RR_s
 \qquad(1\le s\le r_{\max}).
\]
Both sets in the definition are closed by continuity of minors.

\Needspace{9\baselineskip}
\lead{Convergence of sets.}
For $L_i,S\subseteq\R^{m\times n}$ write $L_i\to S$ if both conditions hold.
\begin{enumerate}\setlength{\itemsep}{1pt}
\renewcommand{\theenumi}{(\alph{enumi})}
\renewcommand{\labelenumi}{\theenumi}
\item\label{cond:limits} Whenever $i_1<i_2<\cdots$ and $X_j\in L_{i_j}$ satisfy $X_j\to X$, we have $X\in S$.
\item\label{cond:approx} For every $Y\in S$ there are $Y_i\in L_i$ for all sufficiently large $i$ such that $Y_i\to Y$.
\end{enumerate}

\Needspace{10\baselineskip}
The following theorem identifies the targets that can be approached in two regimes. The limiting rank bound $s$ can exceed the original budget $r$.

\begin{theorem}[Nilsson {\cite[Theorem~13]{nilsson}}]\label{thm:nil}
Let $d,\mu\to\infty$ along any sequence of positive integer pairs, with no coprimality hypothesis.
\begin{enumerate}
\item If $r\le s\le r_{\max}$, $\rho_s\to0$ and either $s=r_{\max}$ or $\rho_{s+1}\to\infty$, then $\LL_{d,\mu}$ converges to $\RR_s$.
\item If $r<s\le r_{\max}$ and $\rho_s\to \lambda\in(0,\infty)$, then $\LL_{d,\mu}$ converges to $\crit_s(\lambda)$.
\end{enumerate}
In either case, with $S$ the indicated limit, $\varphi_{d,\mu}\to \varphi_S$ uniformly on compact sets.
\end{theorem}

\Needspace{6\baselineskip}
\lead{Checking condition~\ref{cond:limits}.}
Consider any subsequence, relabel it by $i$, and suppose $X_i=Z_i+\mu_iH_i\in\LL_{d_i,\mu_i}$ converges to $X$. In both regimes $\rk X\le s$. This is automatic for $s=r_{\max}$. Otherwise $\delta_{s+1}\to\infty$, by hypothesis in the first regime and by $\delta_{s+1}=\mu_i\delta_s$ with $\delta_s\to\lambda^s>0$ in the second. Since $(X_i)$ is bounded, its $(s+1)$-minors eventually vanish. They also vanish at $X$ by continuity.

In the second regime, for each $|I|=|J|=s$,
\[
 \Z\ni\frac{\det (X_i)_{I,J}}{\delta_s(d_i,\mu_i)}
       \longrightarrow\frac{\det X_{I,J}}{\lambda^s}.
\]
A convergent sequence of integers is eventually constant, so $X\in\crit_s(\lambda)$.

\lead{Why condition~\ref{cond:approx} is harder.}
For $r=1$ and $d=\mu=a\to\infty$, we have $I_2\in\crit_2(1)$. Yet the numerator $aI_2$ has no rank-one lift modulo $a^2$, by the determinant argument in the opening example. The opening construction changes one entry by one and gives
\[
 B=\begin{pmatrix}a&1\\0&a\end{pmatrix}
 \equiv\begin{pmatrix}a&1\\a^2&a\end{pmatrix}=aZ\pmod{a^2},
 \qquad \norm{B/a-I_2}_F=1/a .
\]
In general, for each $Y$ in the limit set we must find liftable numerators $B_i$ for all sufficiently large $i$ with $B_i/d_i\to Y$. In the second regime the integer ratios above must eventually stabilize for all $s$-minors at once.

Nilsson's proof of condition~\ref{cond:approx} uses the equidistribution of Hecke points. In his square approximation lemma~\cite[Lemma~14]{nilsson}, he applies a theorem of Eskin and Oh~\cite[Theorem~1.2]{eo} to approximate a prescribed real matrix by rescaled integer matrices with a fixed pattern of Smith entries. Section~\ref{sec:spectral} explains this argument and discusses related recent work, including the tensor results of Pullagurla~\cite{pullone,pulltwo}, Zhan~\cite{zhan} and Feng~\cite{feng} (Section~\ref{sec:pull}).

\Needspace{9\baselineskip}
\phantomsection
\pdfbookmark[2]{Our goal and main results}{maingoal}
\lead{Our goal and main results.}
Our proof of Nilsson's theorem uses elementary matrix operations to construct the approximants in condition~\ref{cond:approx} with explicit error bounds. Theorem~\ref{th:rates} gives rates of convergence for the attainable sets and the minimum squared errors in both regimes, uniformly on bounded sets of targets. Both rates in the first regime are sharp when $m,n\ge2s$.

Theorem~\ref{th:rate} makes the square approximation lemma quantitative for every sufficiently large modulus. For bounded rational targets in fixed dimension, our construction runs in deterministic polynomial time (Proposition~\ref{prop:bitcost}).

\Needspace{8\baselineskip}
\lead{Measuring convergence.}
We compare sets on fixed balls because their global Hausdorff distance can be infinite. For instance, for $r=1$ in size two, Theorem~\ref{thm:nil} gives $\LL_{i,i^2}\to\RR_1$. Yet each $\LL_{i,i^2}$ contains $ji^2 I_2$ for every positive integer $j$, at distance $ji^2$ from $\RR_1$ by the opening kernel argument.

For $\zeta>0$ let $\ball_\zeta=\{T\in\R^{m\times n}:\norm T_F\le\zeta\}$. For nonempty sets $L,S\subseteq\R^{m\times n}$ define
\begin{equation}\label{eq:local-distance}
 e_\zeta(L,S)=
 \begin{cases}
 \displaystyle\sup_{X\in L\cap\ball_\zeta}\dist_S(X)& L\cap\ball_\zeta\ne\varnothing,\\[3pt]
 0 & L\cap\ball_\zeta=\varnothing,
 \end{cases}
 \qquad
 h_\zeta(L,S)=\max\{e_\zeta(L,S),e_\zeta(S,L)\}.
\end{equation}
The supremum tests every point of $L$ in the ball against the whole of $S$. All sets in Theorem~\ref{thm:nil} contain zero. For nonempty closed sets, conditions~\ref{cond:limits} and~\ref{cond:approx} are equivalent, respectively, to $e_\zeta(L_i,S)\to0$ and $e_\zeta(S,L_i)\to0$ for every fixed $\zeta>0$. We give the proof in Section~\ref{sec:transfer}.

\lead{Rates for sets and minimum errors.}
At positive limiting spacing, two quantities affect the error. One measures how well we can approximate matrices on the current grid. The other measures the change in scale $|\rho_s-\lambda|$. Theorem~\ref{th:rates} separates these contributions.

For $g\ge0$ write $f\ll g$, $g\gg f$ or $f=O(g)$ if $|f|\le c\,g$ for some $c>0$ independent of the growing parameters once they are sufficiently large. Subscripts allow dependence on the indicated quantities. For nonnegative functions $f\asymp g$ means $f\ll g$ and $g\ll f$.

For integers $s>r$ let $\ell_s=s/\gcd(s,r)$ and define
\begin{equation}\label{eq:exps}
 \alpha_s=\begin{cases}
 1/10&s=2,\\
 1/\{2\ell_s[(s+1)(s+2)-1]\}&s\ge3.
 \end{cases}
\end{equation}

\Needspace{9\baselineskip}
\begin{theorem}[Rates of convergence]\label{th:rates}
Fix $\zeta\ge1$. The following estimates hold for sufficiently large parameters along the two regimes of Theorem~\ref{thm:nil}, uniformly for $T\in\ball_\zeta$.
\begin{enumerate}
\item In the first regime,
\begin{align}
 h_\zeta(\LL_{d,\mu},\RR_s)&\ll \sqrt{\rho_s},\label{eq:van1}\\
 0\le \varphi_{d,\mu}(T)-\varphi_{\RR_s}(T)&\ll \rho_s.\label{eq:van2}
\end{align}
If $m,n\ge2s$, both orders are sharp. More precisely,
\[
 h_\zeta(\LL_{d,\mu},\RR_s)\asymp\sqrt{\rho_s},\qquad
 \sup_{T\in\ball_\zeta}\big(\varphi_{d,\mu}(T)-\varphi_{\RR_s}(T)\big)\asymp\rho_s .
\]
\item In the second regime, take any fixed $0<\beta<\alpha_s$ (also $\beta=\alpha_s$ when $s=2$) and let $\Delta_\rho=|\rho_s-\lambda|$. Then
\begin{align}
 h_\zeta(\LL_{d,\mu},\crit_s(\lambda))&\ll \Delta_\rho+\nu^{-\beta},\label{eq:crit1}\\
 |\varphi_{d,\mu}(T)-\varphi_{\crit_s(\lambda)}(T)|&\ll \Delta_\rho+\nu^{-2\beta}.\label{eq:crit2}
\end{align}
At the actual scale $\lambda_{d,\mu}=\rho_s$ we have the one-sided bound
\begin{equation}\label{eq:critmove}
 0\le \varphi_{d,\mu}(T)-\varphi_{\crit_s(\lambda_{d,\mu})}(T)\ll \nu^{-2\beta}.
\end{equation}
\end{enumerate}
The constants may depend on $m,n,r,s,\zeta$ and in the second case on $\beta$ and a compact positive interval containing $\lambda,\lambda_{d,\mu}$. The bounds for $h_\zeta$ also hold for the uniform discrepancy of the distance functions on $\ball_\zeta$, by using $h_{2\zeta}$.
\end{theorem}

\Needspace{8\baselineskip}
\lead{The square approximation theorem.}
The proof of Theorem~\ref{th:rates} reduces a rectangular problem to a square one. When $Y\in\crit_s(\lambda)$ has rank $s$, ratios of its $s$-minors are rational whenever the denominator is nonzero. As we show in Section~\ref{sec:transfer}, unimodular integer changes of basis then reduce $Y$ to one invertible $s\times s$ block, with zeros elsewhere. If necessary we change the sign of one row to make the determinant positive. Dividing the block by the $s$th root of its determinant then gives a target of determinant one.

Consider any size $t>r$ and modulus $\nu\ge2$. Write $k=t-r$. Call $B\in\Z^{t\times t}$ \emph{admissible} if its Smith normal form and determinant satisfy
\[
 \SN(B)=\diag(I_r,\nu I_k),\qquad \det B=\nu^k.
\]
Such a matrix admits a lift of rank $r$ modulo $\nu$ and none of smaller rank (Section~\ref{sec:smith}). Dividing by $\xi=\nu^{k/t}$ gives $\det(B/\xi)=1$. Write $\SL_t(\R)$ for the group of real $t\times t$ matrices of determinant one. In this notation Nilsson~\cite[Lemma~14]{nilsson} proved that for each $U\in\SL_t(\R)$ there are admissible $B$ with $B/\xi\to U$ as $\nu\to\infty$.

We construct $B=P\diag(I_r,\nu I_k)Q$ by integer row and column operations. The multipliers $P,Q$ are unimodular (integer matrices of determinant $\pm1$) with $\det P\det Q=1$. The task is to choose them so that $B/\xi$ is close to $U$.

Write $g=\gcd(t,r)$, $r_0=r/g$, $k_0=k/g$, $\ell=t/g$ and $h=\min(r_0,k_0)$. We use $\htm U=\max_{i,j}|U_{ij}|$.

\Needspace{21\baselineskip}
\begin{theorem}[Square approximation]\label{th:rate}
Fix $1\le r<t$ and a family bound $\zeta\ge1$. For each $U\in\SL_t(\R)$ and every sufficiently large integer $\nu$ there is an admissible $B$ with $\norm{B/\xi-U}_F\ll \nu^{-\beta}$ for the exponents below. Put $\gamma=1/(2\ell)$.
\begin{center}
\renewcommand{\arraystretch}{1.07}
\begin{tabular}{@{}ll@{}}
\toprule
Target $U$ & Exponent $\beta$\\
\midrule
Fixed rational $U$, including $I_t$ & $\min(h,2)\gamma$ \textup{(sharp if $h\le2$)}\\
Bounded unit lower triangular family & $\gamma$\\
Compact positive diagonal family & $\gamma/(t+1)$\\
Bounded family, $t\ge3$ & $0<\beta<\gamma/[(t+1)(t+2)-1]$\\
Bounded family, $t=2$ & $1/10$\\
\bottomrule
\end{tabular}
\end{center}
More precisely, for the general bounded family in size $t\ge3$, set
\[
 b_\nu=\lceil\log_2(2\nu)\rceil,\qquad u_t=(t+1)(t+2)-1,\qquad v_t=2t(t+1).
\]
The same construction satisfies
\begin{equation}\label{eq:lograte}
 \boxed{\displaystyle \norm{B/\xi-U}_F\ll_{t,r,\zeta}
               \nu^{-\gamma/u_t} b_\nu^{\,v_t/u_t}.}
\end{equation}
Constants and thresholds may depend on $t,r$ and $\beta$. In the first row they may also depend on $U$. In the family rows they are uniform for $\htm U\le\zeta$ in the stated class and may depend on $\zeta$.
\end{theorem}

\lead{The logarithmic factor.}
The construction uses elementary row and column operations. To bound the coefficients in Section~\ref{s:smith}, we apply Iwaniec's unconditional estimate for Jacobsthal's function~\cite[p.~226]{bitiwa}. Appendix~\ref{app:gcdscan} shows how this estimate controls the number of gcd tests and gives the logarithmic factor in \eqref{eq:lograte}. In size three we obtain $O(\nu^{-1/114}b_\nu^{24/19})$. For $(t,r)=(5,2)$ the bound is $O(\nu^{-1/410}b_\nu^{60/41})$, while the Hecke argument gives every $0<\beta<1/24$ without selecting a representative (Section~\ref{sec:operator}).

\Needspace{6\baselineskip}
\lead{Cost of the construction.}
For arbitrary directions, the last two rows of Theorem~\ref{th:rate} use $O_t(\log\nu)$ integer shears and signed permutations (Sections~\ref{s:cost} and~\ref{s:uniform2}). For a rational target $U$ of binary length $h_0$, let $b_{\rm in}=b_\nu+h_0$, using $b_\nu=\lceil\log_2(2\nu)\rceil$ also in size two. For fixed $t$ and $\htm U\le\zeta$, the algorithm in Appendix~\ref{app:bitcost} computes $P,Q$ without integer factorization. The cost is $O_{t,\zeta}(b_{\rm in}^4)$ bit operations. For real targets, the uniform bounds require $O_t(b_\nu)$ bits of precision, whose cost depends on the input representation. These complexity bounds concern the square construction. Exact minimization in the rectangular problem is a separate question.

\lead{Fixed rational targets.}
For every fixed rational target, Section~\ref{barrier} proves that for infinitely many moduli every admissible $B$ satisfies
\[
 \norm{B/\xi-U}_F\gg_{t,r,U}\nu^{-h/(2\ell)}.
\]
Consequently, no exponent above $h/(2\ell)$ can hold for all sufficiently large moduli. Our construction attains this bound when $h\le2$.

For $(t,r)=(5,2)$ we have $\ell=5$ and $h=2$, so $1/5$ is optimal at each fixed rational target, including $I_5$. A faster rate along a subsequence is compatible with this conclusion. 

For $(t,r)=(7,3)$ we have $\ell=7$ and $h=3$. We obtain $1/7$, and the trace bound leaves open whether one can attain $3/14$ for all large moduli, even at $I_7$.

\lead{Guide to the proof.}
After the background in Section~\ref{sec:spectral}, Sections~\ref{s:overview}--\ref{sec:sharp} prove the square approximation theorem. Section~\ref{sec:transfer} transfers the construction to rectangular matrices and proves convergence of the sets. Section~\ref{sec:loss} opens with two examples of limiting errors, then proves the error estimates in Theorem~\ref{th:rates} and the sharp bound at half rank (Theorem~\ref{th:fixed}). Section~\ref{sec:appl} treats common radices and open questions. Appendices~\ref{s:examples} and~\ref{app:bitcost} give exact tests and the bit complexity proof.

\Needspace{40\baselineskip}
\phantomsection
\pdfbookmark[2]{Notation at a glance}{notation}
\begingroup\small
\lead{Notation at a glance.}
We use lowercase Latin or Greek letters for scalars and capitals for matrices.
The approximation problem uses $\nu=\mu d$. The square problem allows any $\nu\ge2$.
\begin{center}
\renewcommand{\arraystretch}{1.06}
\begin{tabular*}{\linewidth}{@{\extracolsep{\fill}}ll@{}}
\toprule
Symbol & Meaning\\
\midrule
$m,n$ and $r_{\max}=\min(m,n)$ & Dimensions of $T$ and maximum possible rank\\
$r$ and $s$ & Rank budget for $Z$ and rank bound in the limit set\\
$d,\mu$ & Prescribed denominator ($dZ$ integral) and correction step\\
$Z,\ \mu H,\ E$ & Rational approximation, correction and residual error\\
$B,\ C,\ \nu$ & Given integer matrix, its lift and modulus ($C\equiv B\bmod\nu$)\\
$(\nu,r)$-liftable $B$ & Some lift $C$ of $B$ modulo $\nu$ satisfies $\rk C\le r$\\
$\LL_{d,\mu}$ & Feasible matrices $X=Z+\mu H$ from \eqref{eq:family}\\
$\RR_s$ & Real matrices of rank at most $s$\\
$\crit_s(\lambda)$ & Matrices in $\RR_s$ with every $s$-minor in $\lambda^s\Z$\\
$R=T-Y$ & Residual error at a nearest point $Y$ in Section~\ref{sec:loss}\\
$\dist_S(T),\ \varphi_S(T)$ & Distance to $S$ and its square\\
$\ball_\zeta$ & Closed Frobenius ball of radius $\zeta$ centered at zero\\
$h(L,S)$ & Global Hausdorff distance, possibly infinite\\
$e_\zeta(L,S),\ h_\zeta(L,S)$ & One-sided and symmetric errors on $\ball_\zeta$ in \eqref{eq:local-distance}\\
\midrule
$\rho_s=\nu^{(s-r)/s}/d$ & $s$th root of the spacing, $r\le s\le r_{\max}$\\
$\delta_s=\rho_s^s=\mu^{s-r}/d^r$ & Spacing of the grid containing the $s$-minors of $X$\\
$\lambda_{d,\mu}=\rho_s$ and $\lambda$ & Actual scale at order $s$ and its positive limit\\
$\Delta_\rho=|\rho_s-\lambda|$ & Absolute difference between the scales in Theorem~\ref{th:rates}\\
\midrule
$t$ and $k=t-r$ & Square size and multiplicity of $\nu$ in the Smith form\\
$g=\gcd(t,r)$ and $\ell=t/g$ & Common divisor and reduced size\\
$r_0=r/g$ and $k_0=k/g$ & Reduced multiplicities of $1$ and $\nu$, respectively\\
$h=\min(r_0,k_0)$ & Smaller reduced multiplicity in Theorem~\ref{th:rate}\\
$\xi=\nu^{k/t}$ & Normalizing factor in the original orientation\\
$\xi_*=\nu^{h/\ell}$ & Normalizing factor in the balanced orientation (Section~\ref{s:overview})\\
$\gamma=1/(2\ell)$ and $u_t,v_t$ & Exponents and parameters in \eqref{eq:lograte}\\
$b_\nu=\lceil\log_2(2\nu)\rceil$ & Size parameter for the modulus\\
$b_{\rm in}=b_\nu+h_0$ & Input size including $h_0$ bits for the rational direction\\
$\beta$ & Approximation exponent in an error bound $O(\nu^{-\beta})$\\
$\alpha_s$ & Constructive exponent threshold in size $s$ from \eqref{eq:exps}\\
$\alpha_s^{\mathrm H}$ & Hecke exponent threshold in size $s$ from Section~\ref{sec:operator}\\
\midrule
$\htm A$ & Largest absolute entry, $\max_{i,j}|A_{ij}|$\\
$\norm x_2$ & Euclidean length of a vector $x$\\
$\norm A_2$ & Euclidean operator norm, $\sup_{\norm x_2=1}\norm{Ax}_2$\\
$\norm A_F$ & Frobenius norm, $(\sum_{i,j}|A_{ij}|^2)^{1/2}$\\
\bottomrule
\end{tabular*}
\end{center}
\endgroup

\Needspace{10\baselineskip}
\section{Smith Normal Forms, Hecke Points and Related Work}\label{sec:spectral}
The Smith form connects two questions. Which numerators admit a lift of rank at most $r$? Among the numerators with a prescribed Smith form, how can we find one close to a given real matrix after rescaling? Section~\ref{sec:smith} gives the lift criterion. Sections~\ref{sec:orbit} and~\ref{sec:operator} explain the role of Hecke points. Sections~\ref{sec:coverings} and~\ref{sec:pull} compare the results with earlier work.

\subsection{Smith normal form and rank-constrained lifts}\label{sec:smith}
A square integer matrix is \emph{unimodular} if its determinant is $\pm1$. Its inverse is integral. We write $\GL_t(\Z)$ for these matrices of order $t$ and $\SL_t(\R)$ for the real matrices of order $t$ with determinant one.

The Smith normal form theorem gives $UBV=\diag(b_1,\ldots,b_{r_{\max}})$ for an integral $m\times n$ matrix $B$, allowing rectangular padding, with $U,V$ unimodular and $b_i\ge0$, $b_i\mid b_{i+1}$. Zeros come last. One proof uses the Euclidean algorithm. A zero matrix is already in Smith form. Otherwise, move a nonzero pivot into the first position and divide entries in its row and column by it with remainder. Any nonzero remainder gives a smaller pivot in absolute value. Once the row and column have been cleared, if a remaining entry is not divisible by the pivot, add its row to the first row and repeat the reduction. This descent eventually gives a positive pivot dividing the entire remaining block. Recursing there preserves this divisibility and gives the chain. For $j\le\rk B$, the product $b_1\cdots b_j$ is the gcd of the $j$-minors. Indeed, Cauchy--Binet applied to the multipliers and their integral inverses shows that this gcd is unchanged, and on the diagonal it equals the indicated product by divisibility. This also proves uniqueness.

\lead{Minimum lift rank.}
For $\nu=1$ the zero matrix lifts every $B$. Suppose $\nu\ge2$. The minimum rank over $\Q$ of an integral lift is the number of Smith entries not divisible by $\nu$ \cite[Lemma~8]{nilsson}. Indeed, in Smith coordinates we can zero all the divisible entries and undo the operations. Conversely, if $\nu\nmid b_j$, a lift of rank less than $j$ would have a singular leading $j$-square block in those coordinates. Clearing denominators in a nonzero rational kernel vector of this block and dividing by the gcd of its entries gives a primitive integral vector $v$. Reduction modulo $\nu$ then gives $\nu\mid b_i v_i$ for each $i\le j$, hence $\nu\mid b_j v_i$ for all $i\le j$ since $b_i\mid b_j$. By B\'ezout's identity, $\nu\mid b_j$, a contradiction.

Thus $B$ is $(\nu,r)$-liftable if and only if $\#\{i:\nu\nmid b_i\}\le r$. In particular the prescribed Smith class has minimum lift rank exactly $r$ for $\nu\ge2$. Having minimum lift rank $r$ does not determine the Smith form. For $\nu>2$, the matrix $\diag(2,\nu)$ has minimum lift rank one modulo $\nu$ but determinant $2\nu$. More generally, if $B\equiv C\bmod \nu$ and $\rk C\le r$, then $PBQ\equiv PCQ\bmod \nu$ for any compatible integral matrices $P,Q$, and $\rk(PCQ)\le r$. This observation permits rectangular factors, zero padding and fixed changes of determinant.

\Needspace{8\baselineskip}
\lead{An exact algorithm for rational targets.}
Set $\nu=\mu d$. Liftability depends only on the residue class. Enumerate the $\nu^{mn}$ matrices $A$ with entries in $\{0,\ldots,\nu-1\}$ and keep those passing the Smith test. For each retained $A$ compute
\[
 B_A=A+\nu\,\nint\big((dT-A)/\nu\big),
\]
where $\nint$ rounds each entry to a nearest integer, breaking ties arbitrarily. This minimizes $\norm{dT-B}_F^2$ over $B\equiv A\pmod\nu$ because the squared error is a sum of independent entrywise errors. Select a $B_A$ with the smallest error. Then $X=B_A/d$ is a global minimizer by \eqref{eq:lift-test}. A minimum-rank lift $C$ from the Smith test gives $Z=C/d$ and $H=(B_A-C)/\nu$. For rational $T$ all comparisons are exact. The search can be expensive even in small dimensions.

The lift criterion allows many different Smith forms. For the square approximation in Theorem~\ref{th:rate} we restrict to $\diag(I_r,\nu I_k)$. We now describe all matrices in this class with positive determinant.

\Needspace{7\baselineskip}
\subsection{Hecke orbits for a prescribed Smith form}\label{sec:orbit}
Write $G=\SL_t(\R)$, $\Gamma=\SL_t(\Z)$ and $\mathcal X=\Gamma\backslash G$. A coset $\Gamma U$ records the lattice $\Z^tU$ of covolume one using row vectors. With $k,\xi$ as in Theorem~\ref{th:rate}, put
\[
 D_\nu=\xi^{-1}\diag(I_r,\nu I_k),\qquad
 \mathcal H_{\nu,r}=\Gamma\backslash\Gamma D_\nu\Gamma .
\]
The double coset in $G$ consists precisely of $B/\xi$ with $B$ admissible. Indeed, the two Smith multipliers for a positive determinant have the same sign of determinant. If both have determinant $-1$, insert a diagonal sign change on both sides of the Smith diagonal. This gives two determinant-one multipliers. The reverse implication follows from invariance of Smith form.

Before scaling, the points record sublattices $\Lambda\subset\Z^t$ with quotient $(\Z/\nu\Z)^k$. There are finitely many because each contains $\nu\Z^t$. For $t=2$, $r=1$ and prime $p=\nu$, the possible sublattices are inverse images of lines in $\mathbb F_p^2$. The $p+1$ representatives have row bases
\[
 \begin{pmatrix}1&a\\0&p\end{pmatrix}\quad(0\le a<p),
 \qquad\begin{pmatrix}p&0\\0&1\end{pmatrix}.
\]
Scaling by $p^{-1/2}$ puts all these bases in $G$. A Hecke point records the lattice. A matrix approximation also chooses a basis near the prescribed $U$.

For general $\nu$, conjugation by $D_\nu$ is rational since the normalizing scalar cancels. Both conjugation directions take the principal congruence subgroup of level $\nu$ into $\Gamma$. Thus $D_\nu$ commensurates $\Gamma$. Write $e_{ij}$ for the matrix unit with a single one at $(i,j)$. The $\nu$ cosets $\Gamma D_\nu(I+u e_{1t})$, $0\le u<\nu$, are distinct since the conjugation divides the upper right parameter by $\nu$. In particular the degree tends to infinity. The group $\SL_t$ is connected, noncompact over $\R$ and $\Q$-simple for $t\ge2$, and $\Gamma$ is arithmetic. Eskin and Oh~\cite[Theorem~1.2]{eo} prove equidistribution for such sequences. Nilsson~\cite[Lemma~14]{nilsson} applies it to the image of a neighborhood of $U$ in $\mathcal X$. The image is open. Choose a nonnegative continuous function supported in that image, with compact support and positive integral. Its Hecke averages at the identity coset converge to this integral. Hence every sufficiently large orbit meets the image. Multiplying a representative on the left by an element of $\Gamma$ puts it in the original neighborhood.

\lead{From distribution to approximation.}
Equidistribution tests fixed neighborhoods. To bound the approximation error as a function of $\nu$, we need neighborhoods whose radii shrink with $\nu$. The next argument uses an operator estimate to show that at least one representative enters each such neighborhood at the stated scale.

\Needspace{6\baselineskip}
\subsection{Uniform approximation from a Hecke operator estimate}\label{sec:operator}
Give $\mathcal X$ invariant probability measure $\vartheta$. Define the averaging operator
\[
 \mathcal T_\nu f(\Gamma Y)=\frac1{|\mathcal H_{\nu,r}|}
             \sum_{\Gamma D\in\mathcal H_{\nu,r}} f(\Gamma D Y).
\]
Changing the representative of $\Gamma Y$ permutes the summands. The group has dimension $\dim G=t^2-1$. Define
\[
 \lambda_t=\begin{cases}25/64&t=2,\\ \min(r,t-r)/2&t\ge3,\end{cases}
 \qquad \alpha_t^{\mathrm H}=\lambda_t/(\dim G) .
\]
We use the $L^2$ estimate of El-Baz, Lee and Str\"ombergsson~\cite[proof of Proposition~4.2, (4.9)]{els}. For every integer $\nu\ge2$, every $\eps>0$ and every $f\in L^2(\mathcal X,\vartheta)$ it gives
\begin{equation}\label{eq:operator}
 \left\|\mathcal T_\nu f-\int f\,d\vartheta\right\|_2
   \ll_{t,\eps}\nu^{-\lambda_t+\eps}\|f\|_2 .
\end{equation}

\lead{Matching the operator.}
In the notation of~\cite[Section~4, (4.1)--(4.5)]{els} take $(d,n,q)=(t,k,\nu)$. The required $1\le n<d$ follows from $1\le r<t$. The normalized diagonal is $\nu^{-k/t}\diag(I_{t-k},\nu I_k)=D_\nu$, and the measure $\mu_0$ there is the invariant probability measure $\vartheta$. Put $\Gamma_\nu=\Gamma\cap D_\nu^{-1}\Gamma D_\nu$. The map
\[
 \Gamma_\nu\backslash\Gamma\longrightarrow\mathcal H_{\nu,r},
 \qquad \Gamma_\nu\delta\longmapsto\Gamma D_\nu\delta
\]
is bijective since equality of two images is equivalent to $\delta_1\delta_2^{-1}\in\Gamma_\nu$. Thus the summands and the normalizing index agree. The estimate includes composite moduli and repeated prime factors. In size two, the sum over square divisors in~\cite[(4.10)]{els} accounts for the restriction to this Smith class.

For $t\ge3$ the decay exponent in~\cite[(4.9)]{els} is $\min(k,t-k)/2$, using the bounds of Clozel, Oh and Ullmo~\cite{cou}. Equation~(4.9) of~\cite{els} already includes the scalar normalization, which need not be rational. For $t=2$ we have $k=1$. The admissible Ramanujan parameter $\theta_{\rm KS}=7/64$ of Kim and Sarnak, recorded in~\cite[Section~1]{els}, gives $1/2-\theta_{\rm KS}=25/64$. We use only the $L^2$ inequality. The smoothness hypotheses for the pointwise estimate~\cite[(4.8)]{els} are unnecessary here.

\begin{prop}[Consequence of the Hecke operator estimate]\label{prop:hecke}
Fix a compact set $K\subset G$ and $0<\beta<\alpha_t^{\mathrm H}$. For every sufficiently large integer $\nu$ and every $U\in K$ there is an admissible $B$ with
$\norm{B/\xi-U}_F\ll_{t,r,K,\beta}\nu^{-\beta}$. The threshold for $\nu$ is independent of $U\in K$.
\end{prop}
\begin{proof}
Let $V_z$ be a coordinate ball about the identity in $G$ of small radius $z$, and write $\pi:G\to\mathcal X$. Take $A=\pi(V_z)$ and $C=\pi(UV_z)$. Both have measure comparable to $z^{\dim G}$ uniformly for $U$ in the given compact set. Indeed the quotient is locally injective there uniformly. Otherwise some nonidentity $L_i\in\Gamma$ would equal $U_i V_i W_i^{-1}U_i^{-1}\to I$ for bounded $U_i,U_i^{-1}$ and $V_i,W_i\to I$, contradicting discreteness. Haar density in a smooth chart is positive and smooth.
The indicators of $A$ and $C$ lie in $L^2(\mathcal X,\vartheta)$, with norms $\vartheta(A)^{1/2}$ and $\vartheta(C)^{1/2}$. Apply \eqref{eq:operator} to $\mathbf1_C$ and pair with $\mathbf1_A$. Cauchy--Schwarz gives
\[
 \int_A\mathcal T_\nu\mathbf1_C\,d\vartheta
 =\vartheta(A)\vartheta(C)+O_{t,\eps}\!\left(\nu^{-\lambda_t+\eps}
                      \sqrt{\vartheta(A)\vartheta(C)}\right).
\]
The main term is $\asymp z^{2\dim G}$, and the ratio of the error bound to the main term is $O(\nu^{-\lambda_t+\eps}z^{-\dim G})$. Set $z=\nu^{-\beta}$ and choose $0<\eps<\lambda_t-\beta\dim G$. For all sufficiently large $\nu$ the integral is positive, so for some $V\in V_z$ and some coset $\Gamma D\in\mathcal H_{\nu,r}$ we have $\pi(DV)\in C$. Thus $LDV=UW$ for some $L\in\Gamma$ and $W\in V_z$. Now $LD=UWV^{-1}=U+O_K(z)$ lies in the required double coset, so $B=\xi LD$ is admissible.
\end{proof}
Every bounded subset of $G$ has compact closure there, since $\det=1$ is closed in the ambient matrix space. Thus the proposition and Theorem~\ref{th:rate} apply to the same bounded families.

\Needspace{13\baselineskip}
\lead{Uniform exponents for arbitrary directions.}
For $\norm{B/\xi-U}_F=O(\nu^{-\beta})$ the two arguments give the following ranges, with $\ell=t/\gcd(t,r)$.
\begin{center}
\renewcommand{\arraystretch}{1.32}
\setlength{\tabcolsep}{11pt}
\begin{tabular}{@{}lcc@{}}
\toprule
Size & Elementary construction & Hecke argument\\
\midrule
$t=2$ & $\beta=1/10$ & $0<\beta<25/192$\\[5pt]
$t\ge3$ & $0<\beta<\dfrac{1}{2\ell[(t+1)(t+2)-1]}$
 & $0<\beta<\dfrac{\min(r,t-r)}{2(t^2-1)}$\\[4pt]
\bottomrule
\end{tabular}
\end{center}
The Hecke threshold is larger since $\ell\min(r,t-r)=th$. The rational rates in Theorem~\ref{th:rate} are pointwise.

\lead{How to find a representative.}
The proof does not select $D$ or $L$. Exhaustive search attains the Hecke rate for real algebraic targets (Section~\ref{sec:critical-scale}). For bounded rational input in fixed dimension, Appendix~\ref{app:bitcost} attains the rates of Theorem~\ref{th:rate} in polynomial time.

\Needspace{6\baselineskip}
\subsection{Prescribed determinants and Smith forms}\label{sec:coverings}
Tijdeman~\cite{tijdeman} and Harman~\cite{harman} studied approximation with prescribed determinant, and Chiu~\cite{chiu} studied covering by Hecke points. The determinant alone need not determine the Smith form. In size two we also need the entries to have gcd one. This follows for squarefree $\nu$, since a common prime divisor would force its square to divide $\det B=\nu$. Thus for odd squarefree $\nu$, Sardari's determinant estimate~\cite[Corollary~1.1 and Theorem~1.2]{sardari} gives normalized error $O_{K,\eps}(\nu^{-1/6+\eps})$ uniformly on compact sets $K$. For $\nu=p^2$, the matrix $pI_2$ shows why primitivity matters. In size three, even for a prime modulus $p$, the Smith forms $\diag(1,1,p^2)$ and $\diag(1,p,p)$ have the same determinant. Only the second is admissible for $r=1$.

Nilsson~\cite[Theorems~11 and~13, (7)]{nilsson} gives the qualitative limits and some exact or quantitative results for identity matrices. We give uniform rates for bounded rectangular targets (Theorem~\ref{th:rates}) and construct both Smith multipliers to approximate a prescribed real direction for every sufficiently large modulus (Theorem~\ref{th:rate}). At half rank, Nilsson's block already gives the upper order in Theorem~\ref{th:fixed}. Our trace argument gives matching lower bounds for the excess above the moving minimum on the stated sets of moduli.

\Needspace{8\baselineskip}
\subsection{Two errors in matrices and tensors}\label{sec:pull}
A cut groups tensor indices into rows and columns of a matrix. In the dyadic setting $d=2^b$, $\mu=2^q$ with integers $b\ge0$, $q\ge1$, the key distinction is which ranks are constrained.

\lead{Pullagurla.}
For $I_n$, rank at most $r$ suffices at relative tolerance $\eps\ge0$ exactly when $\varphi_{2^b,2^q}(I_n)\le n\eps^2$. Pullagurla also considers one tensor required to attain several cut ranks simultaneously~\cite{pullone,pulltwo}. Section~\ref{sec:threshold} uses his single-cut bound and explains how his constructions apply outside its stated error range.

\lead{Zhan.}
For diagonal tensors of fixed order and side length $n\to\infty$, Zhan~\cite[Theorem~1.1]{zhan} obtains the same asymptotic law for the squared relative error for rank at most $r$ on one cut and for complex tensor rank at most $r$ when $1\le r=o(n)$ and $q/\log_2(n/r)\to\infty$. The distinction matters at fixed size $\ell\ge2$. At $b=(\ell-1)q$, the rank-one matrix error tends to zero as $q\to\infty$ (Section~\ref{sec:aligned}), while for tensor order at least three the relative error at tensor rank one exceeds $1/(2\ell)$~\cite[Remark~6.1 and Section~8]{zhan}.

\lead{Feng.}
Feng~\cite[Section~4.3]{feng} sharpens the identity rank bound by accounting for error on the kernel. His retrieval model constrains two summands across different cuts~\cite[Theorem~14.3]{feng}. Even identical singular values across all cuts can give different attainable errors~\cite[Proposition~15.1]{feng}. Example~2 on p.~\pageref{ex:rotation} illustrates this for a single matrix.

\Needspace{10\baselineskip}
\section{Balancing the Smith diagonal}\label{s:overview}
\lead{How the two multiplicities enter.}
Replacing $B$ by $\nu B^{-1}$ exchanges the multiplicities $r$ and $k$ of $1$ and $\nu$. We put the smaller multiplicity on $\nu$ and balance $g$ groups of length $\ell$. In each group a pivot adjustment controls a neighboring entry below the diagonal. Section~\ref{s:lower} then corrects the lower blocks in order of increasing distance from the diagonal. A quadratic term matters even for adjacent blocks.

\subsection{Orientation and groups of coordinates}
For an admissible $B$ the Smith decomposition gives
\[
 B'=\nu B^{-1}\in\Z^{t\times t},\qquad
 \SN(B')=\diag(I_k,\nu I_r),\qquad B'/\nu^{r/t}=(B/\xi)^{-1}.
\]
The determinant of $B'$ is $\nu^r$. Inversion is Lipschitz in a sufficiently small neighborhood of any compact family of determinant-one matrices, by cofactors and the inverse difference identity. It preserves rationality and maps bounded unit lower triangular families to bounded families of the same kind. If $k>r$, we therefore approximate $U^{-1}$ in the complementary problem and invert the normalized result to approximate $U$. We return to the original orientation before applying any further real changes of direction.

In the \emph{balanced orientation} the multiplicity of $\nu$ is $\min(k,r)=gh$. Write
\[
 \theta=\nu^{-1/\ell},\qquad \xi_*=\theta^{-h}=\nu^{h/\ell},\qquad
 \gcd(\ell,h)=1,\qquad 2h\le\ell.
\]
Thus $\xi_*=\xi$ if $k\le r$ and $\xi_*=\nu/\xi$ otherwise. Each consecutive group starts with $\ell-h$ ones and $h$ copies of $\nu$. A block is a subinterval of a group. After balancing the groups separately, we apply integral block operations to their direct sum, preserving its Smith form.

Write $E_{ij}(a)=I+a e_{ij}$ for the elementary shear with $i\ne j$, and $\nint$ for nearest-integer rounding, entrywise on arrays. In size $t$, $\htm{XY}\le t\htm X\htm Y$.

\Needspace{6\baselineskip}
\subsection{The block induction}\label{s:balance}
\begin{lemma}\label{lem:bal}
Let $c_1,\ldots,c_\ell$ lie in a fixed compact subinterval of $(0,\infty)$, with $\prod_{s=1}^{\ell}c_s=1$. For all sufficiently large $\nu$, unimodular row and column operations with determinant product one transform $\diag(I_{\ell-h},\nu I_h)$ into a matrix $A$ of determinant $\nu^h$. The matrix $X=A/\xi_*$ is bounded with $X_{ss}=c_s+O(\theta)$, upper entries $O(\theta)$ and no entries above the second superdiagonal. If $h=1$, only the first superdiagonal can be nonzero above the diagonal. For $h\ge2$ and $1\le a\le\ell$, let $\omega$ be the least nonnegative residue of $-(a-1)h$ modulo $\ell$. At each $a$ with $0<\omega<h$, the upper entries satisfy \eqref{eq:uppersupport}. The opposite lower entries satisfy
\[
 X_{a,a-1}=O(\theta)\quad\text{if }\omega=1,\qquad
 X_{a+1,i}=0\quad(1\le i\le a)\quad\text{if }\omega=h-1 .
\]
For $h=2$ both conclusions hold at the same $a$.
\end{lemma}
\begin{proof}
Start with $(1)$. At stage $j$ there are $j$ settled coordinates and one pending coordinate. Let $n_j$ count the copies of $\nu$ already appended. The determinant of the current matrix is $\nu^{n_j}$. We keep
\[
 \omega_j=\ell n_j-jh\in\{0,\ldots,\ell-1\}.
\]
Thus $\omega_j=(-jh\bmod\ell)$. These residues are distinct for $0\le j<\ell$, with $\omega_{\ell-1}=h$. For $j<\ell-1$, append $\nu$ if $\omega_j<h$ and one otherwise. This adds $\ell-h$ to the residue or subtracts $h$, respectively. In particular $n_{\ell-1}=h$.

Write the current matrix as $\left(\begin{smallmatrix}P&u\\v&z\end{smallmatrix}\right)$ with $P$ the settled block. Maintain the claimed diagonal and upper estimates on $P/\xi_*$, boundedness of $P/\xi_*$, and $v=O(\xi_*)$. The scale of the pending pivot now follows directly from the determinant,
\begin{equation*}
 w=z-vP^{-1}u
   =\frac{\nu^{n_j}}{\det P}
   =\frac{\theta^{-\omega_j}}{\prod_{s\le j}c_s}(1+O(\theta)).
\end{equation*}
Indeed $\det(P/\xi_*)=\prod_{s\le j}c_s+O(\theta)$ by expansion, and $P^{-1}=O(\xi_*^{-1})$ by cofactors. We also maintain $u=O(\theta\min(\xi_*,w))$, so $z=w+O(\theta\min(\xi_*,w))$. Initially $P$ is empty and $w=z=1$.

With $c=c_{j+1}$ the two operations before reducing the last row are
\[
\begin{array}{c@{\qquad}c}
 \omega_j<h,\quad b=\nint(c\xi_*/w)& \omega_j>h,\quad b=\nint(c\xi_*)\\[2pt]
 \begin{pmatrix}P&bu&-u\\v&bz&-z\\0&\nu&0\end{pmatrix}&
 \begin{pmatrix}P&u&0\\0&b&-1\\v&z&0\end{pmatrix}.
\end{array}
\]
Append $\nu$ in the first case. In the second append one and swap the last two rows and columns. In both cases multiply the last two columns on the right by $\left(\begin{smallmatrix}b&-1\\1&0\end{smallmatrix}\right)$. For $h\ge2$ we modify the second rounding once.

In the first case $w/\xi_*=O(\theta)$, so $bz=c\xi_*+O(\theta\xi_*)$ and $bu=O(\theta\xi_*)$. In the second case the new diagonal entry is $b=c\xi_*+O(\theta\xi_*)$ and the column above it is $u$. Thus the enlarged settled block has the required estimates in either case. The determinant formula above now gives $w'\asymp\theta^{-\omega_{j+1}}$ for the new pending pivot. In the first case the new pending column above the diagonal is $O(w)$, with $w/w'\asymp\theta^{\ell-h}\le\theta$. In the second it ends in $-1$ with zeros above, and $\omega_{j+1}\ge1$. Both columns are therefore $O(\theta\min(\xi_*,w'))$.

\lead{Ordinary row reduction.}
Write $P'$ for the enlarged settled block, $v_0$ for the last row on its columns. With $q_0=\nint(v_0(P')^{-1})$ subtract $q_0$ times the settled rows from the last row. Then $v_0-q_0P'=O(\xi_*)$ by the rounding error. The Schur complement is unchanged, because the full determinant and the leading block are unchanged. At one step we need extra control on the last component of this remainder.

\lead{The exceptional rounding.}
For $h\ge2$ suppose $\omega_j=h+1$, so $w\asymp \xi_*/\theta$ and the next residue is $1$. This step occurs exactly once since the residues permute $0,\ldots,\ell-1$ and the final residue is $h$. In the swap operation take
\[
 \kappa=\nint(w/(c\xi_*)),\qquad b=\nint(w/\kappa),\qquad q=\nint(vP^{-1}).
\]
Then $\kappa\asymp\theta^{-1}$ and
\[
 |b-c\xi_*|\le \tfrac12+|w-\kappa c\xi_*|/\kappa\le\tfrac12+c\xi_*/(2\kappa)=O(\theta \xi_*).
\]
Thus the relative error needed for the induction is preserved. Also $|w-\kappa b|\le \kappa/2$. Subtract $q$ times the first $j$ rows and $\kappa$ times row $j+1$ from the last row. Its first $j$ entries are $v-qP=O(\xi_*)$. The next entry is
\begin{equation}\label{special}
 z-qu-\kappa b=(w-\kappa b)+(vP^{-1}-q)u
 =O(\theta^{-1}+\theta \xi_*)=O(\theta \xi_*).
\end{equation}
The last estimate uses $\theta^{-1}\le\theta\xi_*$ for $h\ge2$. The new pending column has a single $-1$ above the diagonal. Thus its diagonal becomes $\kappa$ after the subtraction, with Schur complement still $w/b$. At the following step the improved lower entry is settled unchanged, opposite an upper entry of order $\theta$ after normalization.

\lead{The exact support above the diagonal.}
Since $n_{\ell-1}=h$, the final matrix has the required Smith form and determinant. At $j=\ell-1$ the residue is $h$, so $w=\xi_* c_\ell(1+O(\theta))$ by the product condition. As $z-w=O(\theta\xi_*)$, the last diagonal after normalization is $c_\ell+O(\theta)$. When $h=1$, all steps after the first are swaps, so the only upper entries are $-1/\xi_*$ on the first superdiagonal. Assume now $h\ge2$. Every insertion with $0<\omega_j<h$ is preceded and followed by a swap insertion since $\ell>2h$. Put $a=j+1$ and $\omega=\omega_j$. Immediately before this insertion the pending upper column consists of a single $-1$ in row $a-1$. Reading off the two displayed operations and dividing by $\xi_*$ gives
\begin{equation}\label{eq:uppersupport}
 X_{a-1,a}=-b/\xi_*=O(\theta^{\omega}),\quad
 X_{a,a+1}=-z/\xi_*=O(\theta^{h-\omega}),\quad
 X_{a-1,a+1}=1/\xi_*=\theta^h .
\end{equation}
Here $X$ denotes the normalized completed group. The subsequent swap settles column $a+1$. All other possible upper entries are on the first superdiagonal of size $1/\xi_*$, including the contribution of the initial insertion. Bottom-row reductions never change settled rows. In particular the second superdiagonal just described is the only possible upper support beyond distance one.

\lead{The lower entries opposite the large upper entries.}
If $\omega=1$, \eqref{special} gives $X_{a,a-1}=O(\theta)$. If $\omega=h-1$, row $a+1$ was settled by a swap and is zero to the left of its diagonal. In particular $X_{a+1,a-1}=0$ in the triple used for $h=2$ in Section~\ref{s:rational}.

\lead{Operation sizes.}
The two-column operation factors as $E_{12}(b)\sm{0&-1\\1&0}$ on its active pair, with $b=O(\xi_*)$. The row before ordinary reduction has entries $O(\nu)$ since $w\ll \nu$, and the settled inverse is $O(1/\xi_*)$. The coefficients are therefore $O(\nu/\xi_*)$. At the exceptional step $q=O(1)$ and $\kappa\asymp\theta^{-1}\le \nu/\xi_*$. The number of operations is bounded in terms of $t$ alone.
\end{proof}

\Needspace{10\baselineskip}
\section{Local corrections and diagonal adjustment}\label{s:lower}
\subsection{Solving one block equation}
Let $e>0$ be the mesh size, which will tend to zero. Partition the coordinates into consecutive blocks. Subscripts in this subsection refer to blocks. Let $D_i$ be fixed positive rational diagonal matrices. Let $W$ be bounded block lower triangular with $W_{ii}=D_i$. We use a matrix $X$ with bounded lower blocks and
\begin{equation}\label{profile}
 X_{ii}=D_i+e(f_iD_i+E_i),\qquad E_i=O(1),\qquad
 X_{ab}=O(e^{b-a+1})\quad(a<b).
\end{equation}
The real numbers $f_i$ are constants, fixed before taking $e$ small. The initial bounds on the $E_i$, upper blocks after scaling, and lower blocks are independent of the choice of $f_i$, though the threshold for $e$ may depend on them.

\begin{lemma}\label{lem:lower}
If all $|f_j-f_i|$ for $i\ne j$ are sufficiently large in terms of the initial bounds, dimensions, target bound and $D_i$, then integral block unit lower triangular operations on both sides carry $X$ to $W+O(e)$.
\end{lemma}
\begin{proof}
Visit $(i,j)$ for $i>j$ in increasing order of $i-j$. Restore boundedness at every step. At the current pair let $G=W_{ij}-X_{ij}$. Add $P$ times row block $j$ to row block $i$, and subtract column block $i$ times $Q$ from column block $j$. The exact central increment is
\begin{equation}\label{inc}
 P X_{jj}-X_{ii}Q-P X_{ji}Q .
\end{equation}
The last term can be order one. We incorporate it before rounding.

Put $P=J D_j^{-1}$, $Q=D_i^{-1}J$, $B=eJ$ and $\alpha=f_j-f_i$. Then \eqref{inc} equals $\alpha B+\mathcal R(B)$ with
\[
 \mathcal R(B)=B D_j^{-1}E_j-E_iD_i^{-1}B
  -B D_j^{-1}(X_{ji}/e^2)D_i^{-1}B .
\]
By \eqref{profile}, $X_{ji}/e^2=O(1)$. Thus on $\htm B\le1$ the quadratic polynomial $\mathcal R$ and its Lipschitz constant are bounded independently of the shifts. Choose $|\alpha|$ at least $\htm G+\sup_{\htm B\le1}\htm{\mathcal R(B)}$, at least twice that Lipschitz constant and at least one. Thus $\mathcal T(B)=(G-\mathcal R(B))/\alpha$ maps the closed unit ball into itself and contracts distances by a factor at most $1/2$. Let $B_*$ be its unique fixed point.

\lead{Rounding at every step.}
Under repeated squaring the denominator of $1/2$ becomes $2^{2^j}$ after $j$ steps. To keep the stored iterates short, set $n=\lceil\log_2(1/e)\rceil$, start at $B_0=0$ and compute entrywise
\begin{equation}\label{eq:griditeration}
 B_{a+1}=\operatorname{clip}_{[-1,1]}\bigl(e\,\nint(\mathcal T(B_a)/e)\bigr)
       \quad(0\le a<n).
\end{equation}
Clipping projects a real number onto the indicated interval. It cannot increase its distance to an entry of $B_*$. For $d_a=\htm{B_a-B_*}$ we obtain
\[
 d_{a+1}\le \tfrac12d_a+e/2,\qquad
 d_n\le 2^{-n}d_0+\tfrac e2\sum_{a=0}^{n-1}2^{-a}\le 2e .
\]
Let $m_0$ be the least common multiple of the denominators of the entries of $D_i^{-1}$ and $D_j^{-1}$. Round $B_n/e$ entrywise to a nearest multiple of $m_0$, giving $\widehat J$. Then $\widehat B=e\widehat J$ satisfies
\[
 \htm{\widehat B-B_*}\le (2+m_0/2)e,\qquad
 \htm{\widehat B}\le1+m_0e/2\le2
\]
for sufficiently small $e$. The diagonal blocks are fixed here. For the uniform triangular family $m_0=1$. On the ball of radius two the polynomial $\mathcal R$ has a Lipschitz constant $c_2$ independent of the shifts. Consequently
\[
 \htm{\alpha\widehat B+\mathcal R(\widehat B)-G}
 \le (|\alpha|+c_2)(2+m_0/2)e=O(e).
\]
The residual constant may depend on the fixed shifts. Taking $J=\widehat J$ makes $P,Q$ integral, with $eP,eQ$ bounded independently of the shifts.

\lead{Simultaneous reduction of the other entries.}
Let $L$ consist of all blocks before $j$ and $R'$ of all blocks after $i$. The principal submatrices $X_{LL}$ and $X_{R'R'}$ have bounded inverses. Indeed the diagonal blocks tend to the fixed $D_a$, lower blocks stay bounded and upper blocks tend to zero. Expand the determinant and use cofactors. Omit empty sets. Using the matrix before this step, put
\[
 H=\nint(-P X_{jL}X_{LL}^{-1}),\qquad
 K'=\nint(X_{R'R'}^{-1}X_{R'i}Q).
\]
Both have size $O(e^{-1})$. In the same left multiplier add $H$ times rows $L$ to row $i$. In the same right multiplier add columns $R'$ times $K'$ to column $j$. These are integral unit lower triangular multipliers. The new row at $L$ is $X_{iL}+P X_{jL}+H X_{LL}=O(1)$, and the new column at $R'$ is $X_{R'j}-X_{R'i}Q+X_{R'R'}K'=O(1)$ by rounding.

\lead{Cost at the central block.}
The additional terms beyond \eqref{inc} are exactly
\[
 H X_{Lj}+X_{iR'}K'-H X_{Li}Q
       +P X_{jR'}K'+H X_{LR'}K'.
\]
The first two are $O(e)$ since the upper blocks are $O(e^2)$. In the next two the block distance is at least two, giving $O(e^3)e^{-2}=O(e)$. The final distance is at least three. Thus the desired entry is achieved within $O(e)$.

\lead{Preserving the induction.}
Only row $i$ and column $j$ change. For $b>j$ the row change is $P X_{jb}+H X_{Lb}=O(e^{b-j})$. For $a<i$ the column change is $-X_{ai}Q+X_{aR'}K'=O(e^{i-a})$. For $b>i$ one has $b-j\ge b-i+1$, and for $a<j$ one has $i-a\ge j-a+1$. Thus both estimates preserve the scaled upper bounds in \eqref{profile}. Diagonal changes are $O(e)$, and any lower entry of smaller or equal gap already treated changes by at most $O(e)$. The entries that required reduction have strictly larger gap.

\lead{Order of constants.}
The iterates lie in the unit ball. After rounding to multiples of $m_0$, use the radius-two bound on $\widehat B$ instead. Indeed $eP=\widehat B D_j^{-1}$ and $eQ=D_i^{-1}\widehat B$ are bounded independently of the shifts once $m_0e\le2$. Therefore bounds for $eH,eK'$, the scaled upper blocks, the new $E_i$ and all still untreated entries depend only on the preceding bounds. For the treated block allow $\htm{W_{ij}}+1$. Once the shifts are fixed, the residual bound $(|\alpha|+c_2)(2+m_0/2)e$ and the other $O(e)$ terms together are at most one for small enough $e$. The inverses used above are uniformly bounded once $e\max_i|f_i|$ is sufficiently small. Propagate these bounds over the finite list of pairs first, then choose the shift gaps above all the resulting contraction thresholds. Finally take $e$ small. Each left multiplier has entries off the identity in a single block row strictly below the diagonal. The right multiplier has the analogous column form. Products of two matrix units in either such support vanish, so each multiplier is a product of $O_t(1)$ shears with coefficients $O(e^{-1})$.
\end{proof}

\Needspace{6\baselineskip}
\subsection{The rational and triangular targets}\label{s:rational}
\lead{An integral reduction.}
We first reduce $U\in\SL_t(\Q)$ to unit lower triangular form by determinant-one integer operations. For $t=1$ there is nothing to do. Otherwise choose a positive integer $a$ with $aU$ integral, and let $b_1\mid\cdots\mid b_t$ be its positive Smith entries. Since $\prod_i b_i=a^t$,
\[
 b_1^t\mid a^t\mid b_t^t,\qquad
 p=a/b_1\in\Z_{>0},\qquad q=b_t/a\in\Z_{>0}.
\]
Take Smith form and divide by $a$. Both multipliers can be chosen of determinant one by simultaneous sign changes. On the first and last coordinates use
\[
 \begin{pmatrix}p&1\\-1&0\end{pmatrix}
 \begin{pmatrix}1/p&0\\0&q\end{pmatrix}
 \begin{pmatrix}1&-q\\0&1\end{pmatrix}
 =\begin{pmatrix}1&0\\-1/p&q/p\end{pmatrix}.
\]
Both outside matrices have determinant one, with no coprimality requirement on $p,q$. The first row is now $(1,0,\ldots,0)$. Expansion along it gives determinant one for the rational trailing block. Induction on that block preserves the first row and completes the reduction.

Divide the resulting matrix into $g$ consecutive groups of order $\ell$. Apply the same denominator clearing and Smith reduction within each diagonal block, stopping at the positive rational diagonal. Each such diagonal has product one. All changes depend only on $U$.

\lead{Choosing the mesh.}
Let $e_0=\nu^{-\sigma}$ be the desired error scale. For the rational construction take $\sigma=\min(h,2)\gamma$, and for the unit lower triangular family take $\sigma=\gamma$, where $\gamma=1/(2\ell)$. The estimates below hold for any mesh $e$ with $e_0\le e<2e_0$.

\lead{Which coordinates belong together.}
Suppose $h\ge2$. For each group apply Lemma~\ref{lem:bal} with the diagonal specified below.
For each insertion at $a$ in \eqref{eq:uppersupport} join $a-1$ to $a$ when $\omega=1$ and join $a$ to $a+1$ when $\omega=h-1$. Take the connected components of these edges, retaining all isolated coordinates. For $h=2$ there is one triple. For $h>2$ the two pairs are disjoint. Indeed distinct insertions are separated by at least two indices. Overlap would require an insertion with residue $h-1$ followed two steps later by one with residue $1$. Two steps advance $h-1$ to $\ell-h-1>1$. Lemma~\ref{lem:bal} bounds both entries across each joined edge by $O(\theta)$. For the triple these bounds also give $X_{a-1,a+1}=\theta^2$ and $X_{a+1,a-1}=0$.

Here $e_0=\theta$. A first superdiagonal entry crossing a block boundary is $O(e^2)$ by the choice of edges. For the second superdiagonal, when $h=2$ the entry lies inside the triple. When $h\ge3$ it is $O(e^3)$, sufficient even if its block distance is two. There are no more distant upper entries. Taking the direct sum of the $g$ groups gives the entire upper profile \eqref{profile}.

\lead{The other cases.}
For $h=1$ use singleton blocks and $e_0=\sqrt\theta$. The first superdiagonal is $O(e^2)$ and all higher entries vanish. For bounded unit lower triangular targets in any multiplicity, omit the rational reduction, use the same singleton partition and $e_0=\sqrt\theta$. For $h\ge2$ the second superdiagonal is then $O(\theta^h)=O(e^4)$, which suffices. In the latter case every diagonal entry of the target is one.

\lead{Prescribing the shifts before balancing.}
The partition is determined by the residues alone. In each group impose $\sum_i b_i f_i=0$ over its blocks of sizes $b_i$. Choose distinct rational shifts $f_i$, also across groups, and multiply them all by a sufficiently large positive integer to give the gaps of Lemma~\ref{lem:lower}. Each group has at least two blocks. For example take distinct positive integers in all but the last block of each group, and use its negative weighted sum divided by the last size for the last shift. Increase the next group's positive integers enough to make the successive negative shifts distinct.

Start with $c_s=d_s(1+e f_i)$ for each coordinate $s$ in block $i$ with target diagonal entry $d_s$. Divide the last entry of each group by the group product. The weighted sum condition makes this divisor $1+O_t(e^2\max_j f_j^2)$, so all the adjusted entries satisfy $c_s=d_s(1+e f_i+O_t(e^2\max_j f_j^2))$.
By taking $e\max_i f_i^2\le1$ the remainder is bounded by a constant times $e$ depending on the target diagonal but independent of the shifts. For small $e$ the $c_s$ lie between half the smallest and twice the largest $d_s$, so the balancing estimates are uniform. Thus \eqref{profile} holds with precisely the independence required in the local correction.

In all cases the reduced target $W$ is block lower triangular, with diagonal blocks $D_i$ whose diagonals are the $d_s$ in the corresponding block. Lemma~\ref{lem:lower} gives error $O(e)$. Undo the fixed basis changes for rational targets and restore the original orientation. This proves the first two estimates in Theorem~\ref{th:rate}. In particular for any bounded unit lower triangular $W$ we now have an admissible $A_W$ with
\begin{equation}\label{eq:perturb}
 \htm{A_W/\xi-W}\ll \nu^{-\gamma},\qquad \gamma=1/(2\ell).
\end{equation}

\Needspace{7\baselineskip}
\lead{Computing the shifts and the correction.}
The algorithm chooses $e=2^{-\lfloor\log_2(1/e_0)\rfloor}$ before prescribing the shifted diagonal. Replacing $e_0$ by this dyadic mesh can change the integer pivots. Balancing uses the resulting rational $c_s$ and the exact scale $\xi_*=\nu^{h/\ell}$ in the balanced orientation, including at the exceptional step. For the correction we normalize the balanced integer matrix $A$ by $\lfloor\xi_*\rfloor$. Appendix~\ref{app:bitround} proves that both changes preserve the error orders and gives a finite search for the shifts.

\lead{The first sharp case with $h>1$.}
For $(\ell,h)=(5,2)$ the residues are $0,3,1,4,2$. The special rounding occurs at $3$. With $e=e_0=\nu^{-1/5}$ the normalized upper and lower sizes have the pattern
\[
 \left(\begin{array}{c|ccc|c}
 d'_1&O(e^2)&0&0&0\\ \hline
 0&d'_2&O(e)&O(e^2)&0\\
 *&O(e)&d'_3&O(e)&0\\
 0&0&0&d'_4&O(e^2)\\ \hline
 *&*&*&*&d'_5
 \end{array}\right).
\]
Here stars are bounded, $d'_s=c_s+O(e)$, and the middle lower $O(e)$ is \eqref{special}. Correct the two neighboring block positions first and the lower left corner last. This yields $1/5$ for every fixed rational target. For $(7,3)$ the residues $0,4,1,5,2,6,3$ give the partition $1\mid 2,3\mid 4\mid 5,6\mid 7$. The bound is $1/7$, with ceiling $3/14$.

\lead{Singleton blocks in size three.}
At $h=1$ the first operation puts a $-1$ just above the diagonal. A swap step inserts the next $-1$. After scaling, these entries are $-e_0^2$ with $e_0=\nu^{-1/6}$. In an adjacent correction the product $P X_{ji}Q$ in \eqref{inc} can therefore stay of order one. Solving the quadratic equation before rounding is essential to this proof even in the smallest nontrivial three-row example.

\Needspace{6\baselineskip}
\subsection{Reaching a positive diagonal in one sweep}\label{s:diagonal}
To reach a positive diagonal, prescribe all the necessary lower entries before making any upper shear. A single sweep then adjusts the diagonal, with an explicit bound on the resulting products.

Let $\Lambda=\diag(d_1,\ldots,d_t)$ be positive with product one, in decreasing order (use simultaneous permutations if needed). For a positive integer $q$ with $q d_t\ge2$, set $y_i=\nint(qd_i)$ for $i<t$ and define
\[
    \beta_i=y_i/q,\qquad a_1=1,\qquad
    a_{i+1}=a_i/\beta_i,\qquad x_i=(\beta_i-a_i)/y_i\quad (1\le i<t).
\]
Let $N=\sum_{i<t}e_{i,i+1}$, $L=\sum_{i<t}x_i e_{i+1,i}$ and set
\[
 W=I+L,\qquad P_2=I+\sum_{i<t}y_i e_{i,i+1},\qquad Q_2=(I+qN)^{-1}.
\]
These choices give the bidiagonal factorization
\[
 P_2 W=\bigl(\diag(\beta_1,\ldots,\beta_{t-1},a_t)+L\bigr)(I+qN).
\]
Indeed both sides are tridiagonal with lower entries $x_i$ and upper entries $y_i=q\beta_i$. At an interior diagonal position $1+y_i x_i=\beta_i+q x_{i-1}$ since $y_i x_i=\beta_i-a_i$ and $q x_{i-1}=1-a_i$. The endpoints follow from $a_1=1$ and $a_t+q x_{t-1}=1$.

Thus $P_2WQ_2$ has the desired diagonal up to rounding, with $L$ as its only off-diagonal part. Both multipliers are integral of determinant one. Each uses $t-1$ shears, since $P_2$ and $Q_2^{-1}$ are products of adjacent upper shears in decreasing index order. The finite geometric sum for $Q_2$ gives
\[
 \htm{P_2}\le 1+\max_i y_i,\qquad \htm{Q_2}\le q^{t-1}.
\]

\lead{Uniformity when the diagonal varies.}
Every initial product of the $d_i$ is at least one by averaging their logarithms. Since $|\beta_i/d_i-1|\le1/(2qd_i)\le1/4$, all $a_{i+1}=1/(\beta_1\cdots \beta_i)$ are bounded in terms of $t$. Hence $x_i=(1-a_{i+1})/q=O_t(1/q)$. Moreover,
\[
 |a_t-d_t|=d_t\left|\prod_{i<t}(d_i/\beta_i)-1\right|
 \ll_t \frac{d_t}{q}\sum_{i<t}\frac1{d_i}\ll_t q^{-1}.
\]
Here one telescopes the product, using $d_i/\beta_i\le4/3$ and $d_t\le d_i$. Thus $\htm{P_2 W Q_2-\Lambda}\ll_t q^{-1}$ and $\htm W\le2$ for all sufficiently large $q$.

\lead{Compact diagonal families.}
When $d_i$ lie in a fixed compact subinterval of $(0,\infty)$ we have $\htm{P_2}\ll q$. With $\tau_0=\nu^\gamma$, \eqref{eq:perturb} gives
\[
 \htm{P_2(A_W/\xi)Q_2-\Lambda}\ll q^{-1}+q^t/\tau_0.
\]
Take $q=\lfloor \tau_0^{1/(t+1)}\rfloor$ for exponent $\gamma/(t+1)$. We next control the changes of basis needed when the original target has no diagonal form over the integers.

\Needspace{10\baselineskip}
\section{Approximation in arbitrary directions}\label{sec:uniform}
\subsection{A change of Smith basis with controlled entries}\label{s:smith}
Birmpilis, Labahn and Storjohann~\cite{bls} give an algorithm and size bounds for Smith multipliers. Here we need a column bound weighted by the individual invariant factors to control a subsequent shear. Take $P_0 X Q_0=D_0=\diag(s_i)$ in reverse Smith order. For $\det X>0$ simultaneous sign changes allow $P_0,Q_0\in\SL_t(\Z)$. It suffices to retain divisibility of row $i$ of $P_0X$ by $s_i$.

\begin{prop}\label{smith}
Let $X$ be integral, $\htm X\ll x$, $\chi=\det X\asymp x^t$, $\chi\ge2$. Let $D_0=\diag(s_1,\ldots,s_t)$ be its positive Smith diagonal, ordered so $s_{i+1}\mid s_i$. Write $b_\chi=\lceil\log_2(2\chi)\rceil$. One can compute $X=M_0D_0V$ with $M_0,V\in\SL_t(\Z)$, without factoring $\chi$, such that
\begin{equation}\label{eq:weightedSmith}
 \max_j |(M_0)_{ji}|\ll_t b_\chi^2\prod_{a<i}s_a,\qquad
 \htm V\ll_t x\,b_\chi^{2(t-1)} .
\end{equation}
The implied constants may also depend on the given height bound for $X$.
\end{prop}
\begin{proof}
Reduce $P_0$ to upper unitriangular form over $\Z/\chi\Z$ by ordinary elimination with one extra step at each pivot. At stage $i$ the trailing square block is invertible, since the previous pivots have been normalized to one and cleared below. Add to column $i$ a combination of columns $j>i$, making the pivot
\[
 b_{ii}+\sum_{j>i} b_{ij}c_{ji}
\]
a unit, where $b_{ij}$ are the current entries. This leaves earlier columns fixed. Scale row $i$ by the inverse pivot and clear below it. Acting on $P_0X$ by these row operations alone preserves all row divisibilities. Indeed row $i$ uses only original rows $a\le i$, and $s_i$ divides both $s_a$ and $\chi$.

\lead{Choosing a unit by gcd tests.}
Write the current pivot row from its diagonal onward as $(a_0,\ldots,a_m)$. Its entries together with $\chi$ have gcd one. Start with $a=a_0$. For $j=1,\ldots,m$, compute
\[
 d_j=\gcd(\chi,a_{j+1},\ldots,a_m),\qquad
 z_j=\min\{z\in\Z_{\ge0}:\gcd(d_j,a+za_j)=1\}.
\]
Set $c_{i+j,i}=z_j$ and replace $a$ by $(a+z_j a_j)\bmod\chi$. Here $d_m=\chi$. Before step $j$ we have $\gcd(d_j,a,a_j)=1$. Each test gives exactly the next invariant, since $d_j=\gcd(d_{j+1},a_{j+1})$ for $j<m$. Reduction modulo $\chi$ preserves the test. The last test makes the pivot a unit. For $m=0$ the pivot already is a unit.

For each prime dividing $d_j$, at most one residue of $z$ is forbidden. Indeed, either $a_j$ is invertible modulo the prime or $a$ is nonzero and $a_j$ vanishes. Since $d_j\mid\chi$, Iwaniec's bound in the form \eqref{eq:jacobsearch} gives $z_j+1\ll b_\chi^2$. We find $z_j$ by successive gcd tests without computing the prime divisors of $d_j$. Testing modulo $\chi$ too early can fail. For the row $(2,4,3)$ modulo six, every $2+4z$ is even. The first test uses $d_1=3$ and permits $z_1=0$. The last uses $d_2=6$ and gives $z_2=1$ and pivot five.

\lead{Controlling the basis change.}
Let $C$ collect the column operations and $L_0$ the row operations. Column $i$ uses only columns $j>i$, which have yet to be changed. Thus the right multiplier $C$ is lower unitriangular with entries $c_{ji}$ below the diagonal and $\htm C\ll_t b_\chi^2$. The output $Y\equiv L_0P_0C\pmod\chi$ is upper unitriangular modulo $\chi$.

Choose an integral upper unitriangular $Y_0$ by reducing the entries of $Y$ above the diagonal in each row $i$ modulo $s_i$ to representatives of absolute value at most $s_i$. We need agreement only row by row. Since $s_i\mid\chi$ and $C^{-1}X$ is integral,
\[
 (Y_0)_{i,*}\equiv Y_{i,*}\pmod{s_i}
 \quad\Longrightarrow\quad
 (Y_0C^{-1}X)_{i,*}\equiv (L_0P_0X)_{i,*}\equiv0\pmod{s_i}.
\]
In particular the reduction need not preserve $Y$ modulo $\chi$. Set
\[
 V=D_0^{-1} Y_0 C^{-1}X,\qquad M_0=C Y_0^{-1}.
\]
The row condition gives integrality, and determinants give $\det V=\det M_0=1$. Each row of $D_0^{-1} Y_0$ is bounded and $\htm{C^{-1}}\ll_t b_\chi^{2(t-1)}$. Expand $Y_0^{-1}=\sum_{j=0}^{t-1}(I-Y_0)^j$. Each product in column $i$ uses increasing indices, hence each row $a<i$ at most once. Each product is bounded by $\prod_{a<i}s_a$, proving both estimates.
\end{proof}

\Needspace{10\baselineskip}
\lead{Example modulo twelve.}
Take $P_0=\sm{4&3\\1&1}$, $D_0=\diag(6,2)$ and $X=P_0^{-1}D_0$. Neither $4$ nor $3$ is a unit modulo $12$. Adding the second column to the first gives pivot $7$, its own inverse modulo $12$. After normalizing this pivot and clearing below it, the second pivot is $7$ as well. Normalizing it gives $Y\equiv\sm{1&9\\0&1}\pmod{12}$. Reducing $9$ modulo $s_1=6$ gives $Y_0=\sm{1&3\\0&1}$. Although the elimination was performed modulo $12$, the resulting factorization is an exact identity over $\Z$.
\[
 \begin{pmatrix}6&-6\\-6&8\end{pmatrix}
 =\begin{pmatrix}1&-3\\1&-2\end{pmatrix}
  \begin{pmatrix}6&0\\0&2\end{pmatrix}
  \begin{pmatrix}-5&6\\-6&7\end{pmatrix}.
\]

\Needspace{6\baselineskip}
\subsection{Uniform approximation of a bounded family}\label{s:general}
\begin{proof}[Proof of the uniform bound in Theorem~\ref{th:rate} for $t\ge3$]
Fix $\htm U\le\zeta$. We keep track of the size of the gcd coefficients through the final multiplication. With $b_\nu,u_t,v_t$ as in Theorem~\ref{th:rate}, choose
\begin{equation}\label{eq:bit-scales}
 \tau_0=\nu^\gamma,\qquad
 x=\left\lfloor(\tau_0/b_\nu^{v_t})^{1/u_t}\right\rfloor,\qquad
 q=x^{t+2}b_\nu^{2t}.
\end{equation}
Then $x\to\infty$. For $X=\nint(xU)$, multilinearity gives, uniformly in $U$,
\[
 \chi=\det X=x^t(1+O(x^{-1})),\qquad
 \htm{X/\chi^{1/t}-U}\ll x^{-1}.
\]
In particular $\chi\ge2$ eventually and $b_\chi\ll_t b_\nu$. Apply Proposition~\ref{smith}. Write
\[
 X/\chi^{1/t}=M_0\Lambda V,\qquad
 \Lambda=D_0/\chi^{1/t}=\diag(d_i).
\]
The $d_i$ are decreasing with product one, and $q d_t\gg q/x\to\infty$. Section~\ref{s:diagonal} supplies a bounded unit lower triangular $W$ with $\htm{P_2 W Q_2-\Lambda}\ll q^{-1}$.

\lead{The combined multiplier.}
Since $s_i\prod_{a<i}s_a\le\chi$, \eqref{eq:weightedSmith} gives
\[
 \htm{M_0D_0}\ll\chi b_\nu^2,\qquad
 \htm{M_0}\htm V\ll x^{t+1}b_\nu^{2t}.
\]
The diagonal entries of $D_0^{-1}P_2$ are $1/s_i\le1$, and its superdiagonal entries are $y_i/s_i=q/\chi^{1/t}+O(1/s_i)$. Hence $\htm{D_0^{-1}P_2}\ll q/x$. Using $\htm{Q_2}\le q^{t-1}$ gives
\[
 \htm{M_0 P_2}\htm{Q_2 V}
 \ll (\chi b_\nu^2)(q/x)\, q^{t-1}(x b_\nu^{2(t-1)})
 \ll x^t b_\nu^{2t}q^t.
\]

\lead{Accumulating the errors.}
Take $A_W$ from \eqref{eq:perturb}. All outside factors are integral unimodular with determinant one, so $B=M_0P_2A_WQ_2V$ is admissible. The identity
\begin{align*}
 B/\xi-U={}&(X/\chi^{1/t}-U)+M_0(P_2WQ_2-\Lambda)V\\
           &+M_0P_2(A_W/\xi-W)Q_2V
\end{align*}
yields
\begin{equation}\label{eq:bit-errors}
 \norm{B/\xi-U}_F\ll x^{-1}+\frac{x^{t+1}b_\nu^{2t}}q+
 \frac{x^t b_\nu^{2t}q^t}{\tau_0}
 \ll x^{-1}.
\end{equation}
Indeed the second term equals $x^{-1}$, and the ratio of the third term to the second is $x^{u_t}b_\nu^{v_t}/\tau_0\le1$, since $u_t=t+1+t(t+2)$ and $v_t=2t+2t^2$. For large $\nu$ the floor in \eqref{eq:bit-scales} costs at most a factor of two. Consequently
\[
 \norm{B/\xi-U}_F\ll
 \nu^{-\gamma/u_t}b_\nu^{v_t/u_t}.
\]
This proves \eqref{eq:lograte}. Since $b_\nu^{v_t/u_t}=o(\nu^\varepsilon)$ for every $\varepsilon>0$, it also gives every exponent $0<\beta<\gamma/u_t$ for bounded families with $t\ge3$ in Theorem~\ref{th:rate}.
\end{proof}

\Needspace{10\baselineskip}
\subsection{Individual shear coefficients and word length}\label{s:cost}
A word here means a product of integer shears and signed permutations. The bounds below concern its length and individual coefficients. The error estimates above use the sizes of the matrix products at the stages where they act on approximations.

\begin{lemma}\label{lem:word}
An integer determinant-one matrix of order $t\ge2$ and maximum entry at most $b_0\ge2$ in absolute value is a product of $O_t(\log b_0)$ integer shears and signed permutations. Each coefficient may be taken $O_t(b_0^2)$.
\end{lemma}
\begin{proof}
First allow coefficients polynomial in $b_0$ for fixed $t$. Reduce the primitive first column to $e_1$ by Euclidean reduction on pairs of rows. Skip zero operands, using signs or swaps when needed. For two positive magnitudes bounded by $b\ge2$, the positive remainders at least halve every two divisions, giving $O(\log b)$ divisions. The row transformation has entries $O(b)$. Indeed for positive inputs $x,y$ the row producing zero is, up to sign, $(y,-x)/\gcd(x,y)$ by unimodularity. In each column of the transformation the nonzero coefficients alternate in sign under ordinary divisions, and their absolute values satisfy the continuant recurrence. They are bounded by the final magnitudes or one.

There are at most $t-1$ such reductions before clearing the first row by column operations and recursing in size $t-1$. Each stage takes the height to at most a fixed power of the previous bound, and the number of stages depends only on $t$. Thus the length is $O_t(\log b_0)$ and all coefficients are polynomially bounded. For $t=2$ the first pair reduction leaves height $O(b_0^2)$ and this suffices.
For $t\ge3$, use an auxiliary index $a$ distinct from $i,j$ in the full matrix, even for a shear in a trailing pair. For the commutator $[X,Y]=XYX^{-1}Y^{-1}$ we have
\[
        [E_{ia}(u),E_{aj}(v)]=E_{ij}(uv).
\]
Write each large coefficient in base $\lceil b_0\rceil$, using the sign separately. The number of digits is bounded in terms of $t$ alone. A Horner step $w\mapsto \lceil b_0\rceil w+z$ uses the commutator for multiplication and $E_{ij}(z)$ for addition. Recursing with the appropriate pair of indices at each step uses a bounded number of shears per original coefficient, all of size at most $\lceil b_0\rceil$. This completes the proof.
\end{proof}

\Needspace{6\baselineskip}
\lead{Cost for the uniform construction of Section~\ref{s:general}.}
For the complementary orientation, $B=LDR$ gives $\nu B^{-1}=R^{-1}(\nu D^{-1})L^{-1}$. The two multipliers exchange sides and the Smith multiplicities interchange. In balancing the active operation is $E_{12}(b)\sm{0&-1\\1&0}$ on its active pair. Lemma~\ref{lem:bal} gives $O_t(1)$ operations of size $O_t(\nu/\xi_*)$, since $\xi_*\le\sqrt\nu$ and $\nu/\xi_*=\max(\xi,\nu/\xi)$. After balancing the coefficients have the following bounds.
\begin{center}
\renewcommand{\arraystretch}{1.12}
\begin{tabular}{@{}lll@{}}
\toprule
Multiplier & Number of operations & Coefficient bound\\
\midrule
Local corrections & $O_t(1)$ & $O_t(\tau_0)$\\
$P_2,Q_2$ & $2(t-1)$ & $O(qx^{t-1})$\\
$M_0=C Y_0^{-1}$ & $\le t(t-1)$ & $O(\chi+b_\nu^2)$\\
$V$ & $O_t(\log \nu)$ & $O(x^2 b_\nu^{4(t-1)})$\\
\bottomrule
\end{tabular}
\end{center}
Write $Y_0$ as a product of upper shears in decreasing row order before inversion and $C$ as the column operations of Section~\ref{s:smith}. Apply Lemma~\ref{lem:word} to $V$. Since $x\le\tau_0^{1/u_t}$ and $qx^{t-1}=x^{2t+1}b_\nu^{2t}$ with $2t+1<u_t$, every bound in the table is $O_{t,\zeta}(\tau_0)$. Thus after balancing we use $O_t(\log\nu)$ operations with coefficients of size $O_{t,\zeta}(\nu^\gamma)$.

The word length counts the operations in the output. Proposition~\ref{prop:bitcost} also accounts for computing the Smith multipliers, finding unit pivots, choosing shifts and performing the rounded corrections. The gcd search serves both the initial Smith reduction and the weighted change of basis.

\Needspace{10\baselineskip}
\section{Sharper rates and a trace obstruction}\label{sec:sharp}
\subsection{A weighted line in size two}\label{s:line}
Nilsson~\cite[proof of Eq.~(7)]{nilsson} uses a difference of two squares to bound the loss in size two. We choose a line through integer points near the hyperbola $a_1a_2=\nu$. The resulting bound gives explicit constants. A shifted product will handle varying targets.

\lead{Rounding along a line.}
Let $u,v$ be coprime positive integers and put $\alpha=\sqrt{u/v}$. We round a point on $a_1a_2=\psi$ for any real $\psi\ge1$. This also covers the shifted product in Section~\ref{s:uniform2}. Set
\[
 w=(uv\psi)^{1/4},\qquad c=\lceil2w^2\rceil,\qquad
 \Delta=c^2-4w^4\le4w^2+1\le5w^2 .
\]
The line $va_1+ua_2=c$ meets this hyperbola at
\[
 \widetilde a_1=\frac{c+\sqrt\Delta}{2v},\qquad
 \widetilde a_2=\frac{c-\sqrt\Delta}{2u}.
\]
Since $\gcd(u,v)=1$, the integer points on the line are spaced by $(u,-v)$. Choose the nearest one, $(a_1,a_2)=(\widetilde a_1+u\tau,\widetilde a_2-v\tau)$ with $|\tau|\le1/2$. Expansion gives
\[
 \psi-a_1a_2=\tau\sqrt\Delta+uv\tau^2.
\]
Using $0\le c-2w^2<1$ in the two coordinates yields
\begin{equation}\label{eq:linebounds}
 \begin{aligned}
 |a_1-\alpha\sqrt\psi|&\le 2w/v+u/2,\qquad
 |a_2-\sqrt\psi/\alpha|\le 2w/u+v/2,\\
 |\psi-a_1a_2|&\le \sqrt5\,w/2+uv/4 .
 \end{aligned}
\end{equation}

Take $\psi=\nu$, $\xi=\sqrt\nu$ and $z=\nu-a_1a_2$. Then
\begin{equation}\label{eq:weighted}
 A_*=\begin{pmatrix}a_1&z\\-1&a_2\end{pmatrix},
 \qquad \norm{A_*/\xi-\diag(\alpha,1/\alpha)}_F\ll (w+uv)/\xi .
\end{equation}
The determinant is $\nu$ and the entry $-1$ gives Smith form $\diag(1,\nu)$. A fixed rational target in size two has fixed Smith data with $\alpha^2=s_1/s_2$, so the rate is $\nu^{-1/4}$ after the fixed changes of basis.

\lead{Sharp upper bound in the half-rank case.}
For $u=v=1$, the four entry errors before normalization, in row order, are bounded by $5w/2,3w/2,w,5w/2$. Their squared sum is below $16w^2$. The direct sum $B$ of $g$ such matrices gives
\[
 \boxed{\quad\norm{B/\sqrt \nu-I_{2g}}_F\le4\sqrt g\,\nu^{-1/4}
       \qquad (r=g,\ t=2g,\ \nu\ge2).\quad}
\]
The direct sum has $g$ unit invariant factors and $g$ copies of $\nu$. Section~\ref{barrier} shows why the exponent cannot be increased for all sufficiently large integers.

\lead{Example.}
For $\nu=101$ and $u=v=1$ we get $c=21$, $\Delta=37$, $\widetilde a_1=(21+\sqrt{37})/2$ and $a_1=14$. Hence $a_2=7$, $z=3$, and
\[
 A_*=\begin{pmatrix}14&3\\-1&7\end{pmatrix},\qquad
 14\cdot 7+3=101.
\]
The residual need not vanish. The next construction allows a prescribed shift in this upper entry.

\Needspace{6\baselineskip}
\subsection{Uniform approximation in size two}\label{s:uniform2}
Here $r=k=1$, $\xi=\sqrt \nu$. The following argument bypasses the Smith-basis sieve for the uniform result. The bottom row of a compact family in $\SL_2(\R)$ has length bounded above and away from zero. A signed column permutation of determinant one puts it in the form $(a,a\alpha)$ with $a$ positive, bounded away from zero and $|\alpha|\le1$.

\lead{Primitive row at adjustable height.}
Let $x_0=\lfloor \nu^{1/10}\rfloor$. By the pigeonhole principle on the fractional parts of $j\alpha$, $0\le j\le x_0$, there are coprime $b,q$ with $1\le q\le x_0$, $|b-q\alpha|\le1/x_0$ after reducing if needed. For rational input the last continued fraction convergent with denominator at most $x_0$ gives such a pair directly (Appendix~\ref{app:bitaccount}). Take integers $i,s$ with $qs-bi=1$ and $0\le i<q$. Then $|s-i\alpha|\le1/q+1/x_0$. Add a multiple $j(q,b)$ to $(i,s)$ so that $x_0\le i'=i+jq<x_0+q$. The new row $\mathbf v=(i',s')$ is primitive and $|s'-i'\alpha|\ll1$ since $j\le x_0/q+1$.

Take $x=\nint(i'/a)\asymp x_0$. Then $\mathbf v/x$ differs from the target bottom row by $O(1/x)$. Replace that row and divide the top row by the resulting determinant $1+O(1/x)$. This gives a determinant-one target $U'$ with $\htm{U'-U}\ll1/x$. Take $V$ with rows $(q,b)$ and $\mathbf v$. Then $\det V=qs'-bi'=1$ and the second row of $U'V^{-1}$ is $(0,1/x)$. Thus
\[
 U'=\begin{pmatrix}x&y\\0&1/x\end{pmatrix} V,\qquad
 \htm V,\htm{V^{-1}}\ll x,\qquad |y|\ll x .
\]

\lead{A shifted product.}
Apply \eqref{eq:linebounds} with $u=x^2$, $v=1$ and $\psi=\nu-\xi y\asymp\nu$. This shift puts the desired upper entry into $z$, since
\[
 z=\nu-a_1a_2,\qquad z-\xi y=\psi-a_1a_2 .
\]
Here $w=(x^2\psi)^{1/4}\asymp x^{1/2}\nu^{1/4}$ and $|\sqrt\psi-\xi|=\xi|y|/(\sqrt\psi+\xi)\ll x$. Thus
\[
 \left\|\begin{pmatrix}a_1&z\\-1&a_2\end{pmatrix}
  -\xi\begin{pmatrix}x&y\\0&1/x\end{pmatrix}\right\|_F
 \ll w+x^2 .
\]
The first matrix has determinant $\nu$ and a unit entry. Multiply it by $V$ and undo the initial signed permutation, preserving the required Smith form. The normalized error at the original target is
\[
 O\big(x^{-1}+x(w+x^2)/\xi\big)
 =O\big(x^{-1}+x^{3/2}\nu^{-1/4}+x^3\nu^{-1/2}\big)=O(\nu^{-1/10}).
\]

\lead{Cost.}
For $A_*=\sm{a_1&z\\-1&a_2}$, the factorization
\[
 A_*=E_{12}(-a_1)\begin{pmatrix}0&1\\-1&0\end{pmatrix}
 \diag(1,\nu)E_{12}(-a_2)
\]
has coefficients $O(x\sqrt \nu)$. Apply Lemma~\ref{lem:word} to $V$ for $O(\log \nu)$ further operations of size $O(x^2)$. This completes the upper estimates of Theorem~\ref{th:rate}.

\Needspace{17\baselineskip}
\subsection{A trace obstruction to faster rates}\label{barrier}
\begin{theorem}\label{th:trace}
Fix $1\le r<t$ and $U\in\SL_t(\Q)$. There exist a constant $c_{t,r,U}>0$ and infinitely many integers $\nu$ such that
\[
 \|B/\xi-U\|_F\ge c_{t,r,U}\, \nu^{-\min(k,r)/(2t)}
\]
for every admissible $B$ at that modulus. Consequently no larger exponent holds for that target for every sufficiently large modulus.
\end{theorem}
\begin{proof}
By the complementary construction of Section~\ref{s:overview} we may assume $k\le r$. Indeed, if $k>r$, inversion takes $B/\xi$ to the normalized complementary matrix and $U$ to the rational target $U^{-1}$, increasing small errors by at most a fixed factor. Errors outside a fixed neighborhood already satisfy the lower bound for large $\nu$.

Choose a positive integer $q$ clearing the denominators of $U^{-1}$ and write $D=U^{-1}(B/\xi-U)$. Since $\det(I+D)=1$, the linear term in the determinant expansion satisfies $|\tr D|\ll_t\norm D_F^2$ for small $D$. But $q\tr(U^{-1}B)=q\xi(t+\tr D)$ is integral. Hence
\[
 \dist(qt\xi,\Z)\le q\xi|\tr D|\ll_{t,U}\xi\norm{B/\xi-U}_F^2.
\]
The sequence $qt\nu^{k/t}$ increases to infinity with increments tending to zero. At the first index where it reaches or exceeds each sufficiently large half-integer, the overshoot is less than $1/4$. These crossings give infinitely many moduli with left side at least $1/4$, forcing error $\gg_{t,U}\xi^{-1/2}=\nu^{-k/(2t)}$ for every admissible $B$.
\end{proof}

\begin{corollary}
If $h=1$ or $2$ then for each fixed $U\in\SL_t(\Q)$ the best exponent valid for all sufficiently large integers is $h/(2\ell)$. In particular every rational target at half rank has optimal exponent $1/4$.
\end{corollary}
\begin{proof}
The upper exponent in Theorem~\ref{th:rate} is $\min(h,2)/(2\ell)$. For $h\le2$ it equals $h/(2\ell)=\min(k,r)/(2t)$. A larger exponent would contradict Theorem~\ref{th:trace} along its infinite sequence of moduli.
\end{proof}

\lead{Why the subsequence matters.}
For $\nu=w^2$ the matrix $\sm{w&0\\-1&w}$ is admissible in size two, with normalized error $1/w=\nu^{-1/2}$ at the identity. The trace obstruction vanishes there. It is the need to handle all large integers that forces the exponent $1/4$.

\lead{Remaining gap.}
For $h\ge3$ our rational exponent is $1/\ell$. The trace bound leaves open the interval $(1/\ell,h/(2\ell)]$.

\Needspace{10\baselineskip}
\section{From square matrices to rectangular lifts}\label{sec:transfer}
We use the square construction of Theorem~\ref{th:rate} to prove the set estimates in Theorem~\ref{th:rates}. The first step is a finite version of condition~\ref{cond:limits} on a ball.

\begin{lemma}[An exact cutoff on a ball]\label{lem:cutoff}
Let $r\le s\le r_{\max}$ and $b_0,\zeta,\lambda>0$. If $s=r_{\max}$ or $(s<r_{\max}$ and $\rho_{s+1}>b_0)$, then
\[
 \LL_{d,\mu}\cap\ball_{b_0}\subseteq\crit_s(\rho_s)\subseteq\RR_s .
\]
For every $T\in\ball_\zeta$, each of the sets $\LL_{d,\mu},\RR_s,\crit_s(\lambda)$ has a nearest point to $T$, and all such points lie in $\ball_{2\zeta}$.
\end{lemma}
\begin{proof}
Take $X\in\LL_{d,\mu}\cap\ball_{b_0}$. If $s<r_{\max}$, every $(s+1)$-minor of $X$ has absolute value at most $b_0^{s+1}$ by Hadamard's inequality. By \eqref{eq:minor-grid}, it is an integer multiple of $\rho_{s+1}^{s+1}$, forcing it to be zero. Thus $\rk X\le s$, which is automatic for $s=r_{\max}$. Applying \eqref{eq:minor-grid} at order $s$ gives $X\in\crit_s(\rho_s)$. Each set is closed, the first because it is contained in the discrete grid $d^{-1}\Z^{m\times n}$, the others by continuity of minors. Each contains zero, so every minimizer has norm at most $2\zeta$ by the triangle inequality. Minimization on this compact ball gives existence.
\end{proof}
In both regimes the cutoff at $b_0=2\zeta$ holds eventually. In the critical regime with $s<r_{\max}$ this follows from $\delta_{s+1}=\mu\delta_s\to\infty$, since $\delta_s\to\lambda^s>0$. The inclusion in $\crit_s(\rho_s)$ uses the current scale $\rho_s$. Passing to the limiting scale $\lambda$ requires a further dilation, as in \eqref{eq:rescale}. For the reverse approximation we must construct a liftable numerator for each target in the model set.

\lead{Comparing sets on a ball.}
For nonempty $L,S\subseteq\R^{m\times n}$ define the possibly infinite Hausdorff distance
\[
 h(L,S)=\max\left\{\sup_{X\in L}\dist_S(X),\ \sup_{Y\in S}\dist_L(Y)\right\}.
\]
Restricting the two suprema to points of norm at most $\zeta$ gives $h_\zeta$ in \eqref{eq:local-distance}. Distances are still measured to the entire opposite set.

\lead{What the supremum controls.}
For a fixed $\zeta>0$, the assertion $e_\zeta(L_i,S)\to0$ means
\[
 \forall\,\varepsilon>0\quad \exists\,i_0\quad \forall\,i\ge i_0\quad
 \forall\,X\in L_i\cap\ball_\zeta,\qquad \dist_S(X)\le\varepsilon .
\]
For example, let $S=\{0\}$ and $L_i=\{0,A\}$ for all $i$, where $\norm A_F=2$. Choosing $X_i=0$ gives a sequence converging to a point of $S$, yet $e_2(L_i,S)=2$ because the supremum also tests $A$. We have $e_1(L_i,S)=0$ since $A$ lies outside the unit ball. This is why we use every fixed radius.

\lead{How the definitions agree.}
Let $L_i,S\subseteq\R^{m\times n}$ be nonempty and closed. The two excesses in \eqref{eq:local-distance} correspond to the two conditions defining set convergence.

For condition~\ref{cond:limits}, if $X_j\in L_{i_j}$ converges to $X$, choose a ball containing the sequence. Then
\[
 \dist_S(X)\le\norm{X-X_j}_F+e_\zeta(L_{i_j},S).
\]
Thus vanishing excess on every ball implies $X\in S$ by closedness. Conversely, failure on one ball gives a subsequence of points there at distance at least some $\varepsilon>0$ from $S$. A convergent subsequence exists by compactness and its limit is outside $S$.

Condition~\ref{cond:approx} says exactly that $\dist_{L_i}(Y)\to0$ at every $Y\in S$, since nearest points exist. This convergence is uniform on $S\cap\ball_\zeta$. Indeed, choose a finite $\varepsilon$-net in that compact set when nonempty. For all sufficiently large $i$, the distance is at most $\varepsilon$ at every net point, hence at most $2\varepsilon$ throughout by the triangle inequality. The converse follows by taking a ball containing $Y$.

Consequently $L_i\to S$ if and only if $h_\zeta(L_i,S)\to0$ for every fixed $\zeta>0$.

\Needspace{7\baselineskip}
\lead{The input from square approximation.}
For each integer $r\le j\le r_{\max}$, the normalization in size $j$ and the scale in \eqref{eq:minor-grid} are related by
\[
 \xi_j=\nu^{(j-r)/j},\qquad \xi_j/d=\rho_j .
\]
At small spacing the balancing lemma alone supplies the square matrices. At positive spacing we assume that for each $U$ in a fixed compact subset of $\SL_s(\R)$ there exists an admissible $B$ with $\norm{B/\xi_s-U}_F\ll\direrr_s$, uniformly on that subset, where $\direrr_s\to0$. Theorem~\ref{th:rate} gives $\direrr_s=\nu^{-\beta}$ for fixed $0<\beta<\alpha_s$ and also for $\beta=1/10$ when $s=2$.

\Needspace{6\baselineskip}
\subsection{Rounding two factors at small spacing}
\begin{lemma}\label{lem:small}
If $r\le j\le r_{\max}$ and $\rho_j\le1$, then
\[
 e_\zeta(\RR_j,\LL_{d,\mu})\ll_\zeta \sqrt{\rho_j}.
\]
The bound is independent of the least nonzero singular value of the target.
\end{lemma}
\begin{proof}
We need only a bounded normalized matrix $J=B/\xi_j$ with the prescribed Smith data for $B$. For $j=r$ take $B=I_r$. For $j>r$, use the groups of Section~\ref{s:overview} in size $j$ and work in the balanced orientation. Lemma~\ref{lem:bal} with every $c_i=1$ bounds the entries of each normalized block $D$. Since $\det D=1$, its inverse is its adjugate. For a block of size $a$ the cofactor expansion gives
\[
 \htm{D^{-1}}\le (a-1)!\max(1,\htm D)^{a-1}.
\]
Thus the direct sum and its inverse are uniformly bounded. Restoring the original orientation gives $J=B/\xi_j$ with $r$ ones and $j-r$ copies of $\nu$ in the Smith form of $B$. For the finitely many small moduli use the Smith diagonal itself.

Write $Y=AC$ for $Y\in\RR_j\cap\ball_\zeta$ by splitting each singular value evenly between the $m\times j$ and $j\times n$ factors and padding by zeros. Then $\norm A_2,\norm C_2\le\sqrt \zeta$. Put $\eta=\sqrt{\rho_j}$. Round entrywise, incorporating $J^{-1}$ into the second factor,
\[
 P=\nint(A/\eta),\quad Q=\nint(J^{-1}C/\eta),\quad
 V=\eta P-A,\quad W=\eta JQ-C.
\]
The two rounding bounds are
\[
 \norm V_F\le\tfrac12 \eta\sqrt{mj},\qquad
 \norm W_F\le\tfrac12 \eta\norm J_2\sqrt{jn}.
\]
Since $\eta^2=\xi_j/d$ we have the exact identity
\begin{equation}\label{eq:factor}
 X=PBQ/d=(A+V)(C+W)\in\LL_{d,\mu}.
\end{equation}
Indeed $B$ has a lift of rank at most $r$ modulo $\nu$, preserved by the integer multipliers. Thus $\norm{X-Y}_F\le\norm{VC}_F+\norm{AW}_F+\norm{VW}_F\ll_\zeta \eta$. No rate of approximation to $I_j$ is needed.
\end{proof}

\lead{Which ranks does the rounding argument cover?}
In the first regime of Theorem~\ref{thm:nil}, $\rho_s\to0$, so Lemma~\ref{lem:small} with $j=s$ applies to every target in $\RR_s$.

In the second regime, $s>r$ and $\rho_s\to\lambda>0$. A target of rank below $s$ lies in $\RR_{s-1}$, and $s-1\ge r$. To apply the lemma with $j=s-1$, compare the two scales using \eqref{eq:minor-grid}. Since $\rho_j=\nu^{1-r/j}/d$,
\begin{equation}\label{eq:adjacent}
 \frac{\rho_{s-1}}{\rho_s}
 =\nu^{(1-r/(s-1))-(1-r/s)}
 =\nu^{-r/[s(s-1)]}.
\end{equation}
The ratio tends to zero as $\nu\to\infty$. Since $\rho_s$ stays bounded, $\rho_{s-1}\to0$ as well. Lemma~\ref{lem:small} therefore gives error $O_\zeta(\sqrt{\rho_{s-1}})$ on $\RR_{s-1}\cap\ball_\zeta$. Only targets of rank exactly $s$ in $\crit_s(\rho_s)$ remain.

\Needspace{7\baselineskip}
\subsection{Finitely many rational row and column spaces}
Throughout the critical argument take $r<s\le r_{\max}$ and let $0<a\le \lambda'\le b<\infty$. We need uniformity as $\lambda'$ varies over this interval. All constants may depend on $a,b,\zeta$ and the dimensions.

\begin{lemma}[Finite reduction at positive spacing]\label{lem:finite}
There is a finite list of triples
\[
 (P,Q,z)\in\GL_m(\Z)\times\GL_n(\Z)\times(\Z\setminus\{0\})
\]
such that every rank-$s$ matrix $Y\in\crit_s(\lambda')\cap\ball_\zeta$ has a representation
\begin{equation}\label{eq:finite}
 PYQ=\begin{pmatrix}W&0\\0&0\end{pmatrix},\qquad
 W=\lambda'H_z U,\quad H_z=\diag(z,1,\ldots,1),\quad U\in\SL_s(\R)
\end{equation}
using one of the triples. All $U$ obtained this way lie in a fixed compact subset. Conversely, with a fixed such triple, every $U\in\SL_s(\R)$ in \eqref{eq:finite} gives a member of $\crit_s(\lambda')$ upon undoing the two multipliers.
\end{lemma}
\begin{proof}
Divide every $s$-minor of $Y$ by $\lambda'^s$. The results are integers bounded in absolute value by $(\zeta/a)^s$ by Hadamard's inequality. Choose a nonsingular submatrix $W_0=Y_{I,J}$ of order $s$ and set $z_0=\det W_0/\lambda'^s$. The two matrices
\[
 C=z_0Y_{*,J}W_0^{-1},\qquad A=z_0W_0^{-1}Y_{I,*}
\]
have these bounded integers as entries, up to sign, by Cramer's rule. Their columns and rows respectively span the column and row spaces of $Y$ over $\R$. We need only these real spans, so the integer bases need not generate the full lattices of integral points in those spaces. Thus only finitely many choices of $C,A$ occur. For each $C$ take a left Smith multiplier $P$ carrying its column space to the first $s$ coordinates, and for each $A$ take the analogous right multiplier $Q$. Then $PYQ$ has only its invertible leading block $W$.

By Cauchy--Binet, multiplication by $P,Q$ and their integral inverses preserves the gcd of the scaled minors. Hence $\det W=z\lambda'^s$ with $1\le |z|\le(\zeta/a)^s$, since $W$ gives the only nonzero minor of order $s$. This proves finiteness. Also $U=\lambda'^{-1}H_z^{-1}W$ has determinant one and uniformly bounded norm, so it lies in a compact subset of $\SL_s(\R)$. Conversely, every such block with $U\in\SL_s(\R)$ has the required minor divisibility, which survives undoing $P,Q$.

To construct the finite list, enumerate full-rank integer matrices $C,A$ within the entry bound above, take their Smith multipliers and allow each integer $z$ with $1\le |z|\le(\zeta/a)^s$.
\end{proof}

\Needspace{10\baselineskip}
\lead{Example. Rational row and column spaces, irrational direction.}
Take $m=n=3$, $r=1$, $s=2$ and $d=\mu\ge2$. Then $\nu=d^2$ and $\lambda'=\rho_2=1$. We apply Lemma~\ref{lem:finite} to
\[
 Y=\begin{pmatrix}2&\sqrt2&2+\sqrt2\\0&1&1\\2&1+\sqrt2&3+\sqrt2\end{pmatrix}.
\]
Choose $I=J=\{1,2\}$. The third row is the sum of the first two rows, and the columns satisfy the same relation. Thus
\[
 Y=M W_0 M^{\mathsf T},\qquad
 M=\begin{pmatrix}1&0\\0&1\\1&1\end{pmatrix},\qquad
 W_0=Y_{I,J}=\begin{pmatrix}2&\sqrt2\\0&1\end{pmatrix}.
\]
For row pairs $12,13,23$, the corresponding minors of $M$ are $1,1,-1$. For any two index pairs $I',J'$, we have $\det Y_{I',J'}=2\det M_{I',*}\det M_{J',*}$ because $\det W_0=2$. Hence $\rk Y=2$, all nine minors are $\pm2$, and $Y\in\crit_2(1)$.

\lead{Recovering the integer data.}
Here $z_0=2$. The two matrices in the proof are
\[
 C=2Y_{*,J}W_0^{-1}=2M,\qquad
 A=2W_0^{-1}Y_{I,*}=2M^{\mathsf T}.
\]
The column space and row space of $Y$ are both the plane $x_3=x_1+x_2$. To carry it to the first two coordinates, subtract the first two rows from the third and perform the same operation on columns. Explicitly,
\[
 P=\begin{pmatrix}1&0&0\\0&1&0\\-1&-1&1\end{pmatrix},\qquad
 Q=P^{\mathsf T},\qquad
 PM=\begin{pmatrix}I_2\\0\end{pmatrix},\qquad
 PYQ=\begin{pmatrix}W_0&0\\0&0\end{pmatrix}.
\]
Both multipliers have determinant one. Thus $W=W_0$ and $z=\det W=2$, in agreement with the gcd of the nine minors. For this triple $(P,Q,2)$, the remaining direction in \eqref{eq:finite} is
\[
 H_2=\diag(2,1),\qquad U=H_2^{-1}W=\begin{pmatrix}1&1/\sqrt2\\0&1\end{pmatrix}.
\]
To see what is finite, replace $1/\sqrt2$ in $U$ by $u\in[0,1]$ and write $U(u)$ for the result. All matrices $Y(u)=M H_2 U(u)M^{\mathsf T}$ have the same nine minors and the same triple $(P,Q,2)$. They even lie in one fixed ball, since $\norm{Y(u)}_F^2=24+24u+16u^2\le64$. Thus a single triple in Lemma~\ref{lem:finite} accounts for a continuum of directions.

\lead{Lifting the approximation back to size three.}
For an admissible $2\times2$ matrix $B$ at modulus $d^2$, replace $U$ by $B/d$ and undo the reduction. This gives
\[
 X=M H_2(B/d)M^{\mathsf T},\qquad
 X-Y=M H_2(B/d-U)M^{\mathsf T}.
\]
If $L\equiv B\pmod{d^2}$ has rank one, then $MH_2LM^{\mathsf T}$ is a lift of $dX$ of rank at most one. Thus $X\in\LL_{d,d}$. Choosing $B$ by Theorem~\ref{th:rate} gives $\norm{X-Y}_F\ll(d^2)^{-1/10}=d^{-1/5}$.

For this shear, take the first integer $v\ge\lfloor d/\sqrt2\rfloor$ coprime to $d$. Then
\[
 B=\begin{pmatrix}d&v\\0&d\end{pmatrix},\qquad
 \norm{X-Y}_F=4\left|v/d-1/\sqrt2\right|.
\]
Indeed, the entries of $B$ have gcd one and $\det B=d^2$, so $B$ is admissible. A rank-one lift is explicit. Choose $w\in\Z$ with $wv\equiv1\pmod d$. Then
\[
 L=\begin{pmatrix}1\\dw\end{pmatrix}\begin{pmatrix}d&v\end{pmatrix}
   =\begin{pmatrix}d&v\\d^2w&dwv\end{pmatrix}\equiv B\pmod{d^2}.
\]
Exactly four entries of $X-Y$ equal $2(v/d-1/\sqrt2)$ and the rest vanish. The gcd search with starting value $\lfloor d/\sqrt2\rfloor$ and step one gives $\norm{X-Y}_F\ll d^{-1}\log^2(2d)$ by \eqref{eq:jacobsearch}.

\Needspace{7\baselineskip}
\subsection{The moving critical scale}\label{sec:critical-scale}
Along the chosen sequence write $\lambda_{d,\mu}=\rho_s=\nu^{1-r/s}/d\in[a,b]$. Even for fixed $\nu=\mu d$, the scale depends on the choice of $d$. For a general triple $(P,Q,z)$ from Lemma~\ref{lem:finite}, define the reconstruction map on real $s\times s$ matrices $V$ by
\[
 \mathcal A(V)=P^{-1}
 \begin{pmatrix}\lambda_{d,\mu} H_z V&0\\0&0\end{pmatrix} Q^{-1}.
\]
Its operator norm for Frobenius spaces is uniformly bounded over the finite list and the interval. A full-rank block target is $Y=\mathcal A(U)$. Choose an admissible $B$ with $\norm{B/\xi_s-U}_F\ll\direrr_s$. Then
\begin{equation}\label{eq:realize}
 X=\mathcal A(B/\xi_s)=\frac1d P^{-1}
 \begin{pmatrix}H_z B&0\\0&0\end{pmatrix}Q^{-1}\in\LL_{d,\mu},
 \qquad \norm{X-Y}_F\ll\direrr_s .
\end{equation}
The equality uses $\lambda_{d,\mu}=\xi_s/d$. The matrix $H_z$ need not be unimodular. Its integrality is enough to preserve the rank bound on a lift. The prescription $\det(B/\xi_s)=1$ also keeps $X$ in the same determinant level as $Y$.

Together with Lemmas~\ref{lem:cutoff} and~\ref{lem:small}, this proves, for $s=r_{\max}$ or $\rho_{s+1}>2\zeta$ and sufficiently large $\nu$,
\begin{equation}\label{eq:moving}
 h_\zeta(\LL_{d,\mu},\crit_s(\lambda_{d,\mu}))\ll
       \sqrt{\rho_{s-1}}+\direrr_s .
\end{equation}
Here $e_\zeta(\LL_{d,\mu},\crit_s(\lambda_{d,\mu}))=0$ by the cutoff. To replace $\lambda_{d,\mu}$ by a fixed $\lambda\in[a,b]$, observe that
\begin{equation}\label{eq:rescale}
 \crit_s(\lambda_{d,\mu})=(\lambda_{d,\mu}/\lambda)\crit_s(\lambda).
\end{equation}
A point of norm at most $\zeta$ in either set moves by at most $(\zeta/a)|\lambda_{d,\mu}-\lambda|$ under the corresponding dilation. In the direction from $\crit_s(\lambda)$ to $\LL_{d,\mu}$ first dilate, then use the constructive bounds on the larger ball $\ball_{\zeta b/a}$. The construction itself does not require the cutoff. In the reverse direction apply the cutoff before dilating.

\lead{Substitution of constructive rates.}
By \eqref{eq:adjacent}, the lower ranks contribute at most $O(\nu^{-r/[2s(s-1)]})$ to the set error. For $s=2$ the exponent is $1/4>1/10$. For $s\ge3$, $r/[2s(s-1)]\ge1/[2s(s-1)]>\alpha_s$ by \eqref{eq:exps}. With $\direrr_s=\nu^{-\beta}$ this proves \eqref{eq:crit1}. Lemmas~\ref{lem:small} and~\ref{lem:cutoff} prove \eqref{eq:van1} in the first regime.

For either limit set $S$, applying the estimates at radius $2\zeta$ and choosing nearest points in $\ball_{2\zeta}$ gives
\[
 \sup_{T\in\ball_\zeta}|\dist_{d,\mu}(T)-\dist_S(T)|\le h_{2\zeta}(\LL_{d,\mu},S).
\]
Indeed, Lemma~\ref{lem:cutoff} places every nearest point in $\ball_{2\zeta}$. Approximate it from the other set and use the triangle inequality in each direction. The equivalence with conditions~\ref{cond:limits} and~\ref{cond:approx} gives both set limits in Theorem~\ref{thm:nil}.

\Needspace{7\baselineskip}
\lead{Verifying condition~\ref{cond:approx} along the full sequence.}
For a fixed $Y$ the construction works at every sufficiently large index $i$. In the first regime use \eqref{eq:factor} with $j=s$. In the second use it with $j=s-1$ if $\rk Y<s$, justified by \eqref{eq:adjacent}. If $\rk Y=s$ in the second regime, choose the triple and direction $U$ in \eqref{eq:finite} just once at $\lambda$. Dilating $Y$ by $\rho_{s,i}/\lambda$ changes only the scale in that formula. Thus with $\rho_{s,i}=\rho_s(d_i,\mu_i)$ and $\nu_i=\mu_i d_i$, \eqref{eq:realize} gives
\[
 \norm{Y_i-Y}_F\le c_Y \nu_i^{-\beta}+\frac{\norm Y_F}{\lambda}|\rho_{s,i}-\lambda|\longrightarrow0
 \qquad(0<\beta<\alpha_s).
\]
In each case the Smith test of Section~\ref{sec:smith} applied to $d_iY_i$ recovers $Z_i,H_i$ with $Y_i=Z_i+\mu_i H_i$ and $\rk Z_i\le r$.

\Needspace{6\baselineskip}
\lead{Computing the approximant.}
For exact computation assume the entries of $Y$ and, in the critical case, $\lambda$ are real algebraic numbers given exactly. Use algebraic orthonormal bases for the singular subspaces. The block iteration in Section~\ref{s:lower} uses finitely many arithmetic operations and comparisons. For the uniform square step one can also use the rational approximation to the direction described in Appendix~\ref{app:bitaccount}. The bounded shift search in Appendix~\ref{app:bitround} avoids the need for any unknown asymptotic constant.

An exhaustive alternative also recovers the Hecke rate. For a direction $U$ start with the admissible Smith diagonal $D$. Enumerate admissible $B$ satisfying
\[
 \norm B_F\le \xi\norm U_F+\norm{D-\xi U}_F
\]
and minimize $\norm{B-\xi U}_F$ on this finite list. The triangle inequality places every candidate at least as good as $D$ on this list. The minimizer therefore satisfies both the constructive bound of Theorem~\ref{th:rate} and the uniform Hecke bound of Proposition~\ref{prop:hecke} whenever they apply. The search requires neither the implied constants nor the choice of an exponent.

This procedure takes a model point $Y$ as input. Finding an exact minimizer for a general rational target $T$ is a separate task, handled by the search in Section~\ref{sec:smith}. Proposition~\ref{prop:bitcost} concerns the square construction only. We make no polynomial time claim for either exhaustive search.

\Needspace{10\baselineskip}
\section{Quantitative convergence of the optimal losses}\label{sec:loss}
\Needspace{12\baselineskip}
\pdfbookmark[2]{How the limit set determines the minimum error}{limitexamples}
\phantomsection\label{ex:limits}
Section~\ref{sec:transfer} shows that the minimum error tends to the distance from the target to the limit set. What determines this distance? We first vary the grid and then rotate the target at fixed spacing.

\lead{Example 1. Varying the determinant spacing.} Take $T=I_2$, $r=1$ and $d,\mu\to\infty$. The determinant spacing is $\delta_2=\mu/d$.
\begin{center}
\renewcommand{\arraystretch}{1.12}
\begin{tabular}{@{}llll@{}}
\toprule
Limit of $\mu/d$ & Limit set & Limiting error & Limiting squared error\\
\midrule
$\infty$ & $\rk X\le1$ & $1$ & $1$\\
$2$ & $\det X\in 2\Z$ & $2-\sqrt2$ & $6-4\sqrt2$\\
$1$ & $\det X\in\Z$ & $0$ & $0$\\
$0$ & All real $2\times2$ matrices & $0$ & $0$\\
\bottomrule
\end{tabular}
\end{center}
The first row follows from the kernel argument on p.~\pageref{sec:start}. The last two limit sets contain $I_2$. To see why the second row differs, suppose $\det X\in2\Z$. A singular $X$ gives error at least one. Otherwise the singular values satisfy $\norm X_F^2=\sigma_1^2+\sigma_2^2\ge2|\det X|\ge4$, so $\norm{I_2-X}_F\ge2-\sqrt2$. Equality holds at $\sqrt2 I_2$. Condition~\ref{cond:approx} guarantees approximants to this matrix whenever $\mu/d\to2$.

\Needspace{17\baselineskip}
\phantomsection\label{ex:rotation}
\lead{Example 2. A rotation at fixed spacing.}
Take $r=1$, $d=\mu\to\infty$ and $e_1=(1,0,0)^{\mathsf T}$. Compare
\[
 T_1=[e_1\ v_1]=\begin{pmatrix}1&0\\0&1\\0&0\end{pmatrix},
 \qquad T_2=[e_1\ v_2]=\begin{pmatrix}1&0\\0&1/\sqrt2\\0&1/\sqrt2\end{pmatrix}.
\]
Padding $I_2$ with a zero row gives $T_1$ and preserves the minimum error for every $d,\mu$. Indeed, padding $Z,H$ preserves feasibility and error, and deleting the last row preserves feasibility without increasing the error. Rotating $v_1$ through $45^\circ$ gives $v_2$ and preserves the singular values $1,1$.
\begin{center}
\begin{tikzpicture}[>=Stealth,scale=2.35,font=\small]
\draw[->,black!65] (-.10,0)--(1.36,0) node[right] {$y$};
\draw[->,black!65] (0,-.08)--(0,1.08) node[above] {$z$};
\draw[dashed,black!55] (.7071,0)--(.7071,.7071)--(0,.7071);
\draw[ink,very thick,->] (0,0)--(1,0) node[above=2pt] {$v_1$};
\draw[very thick,rust,->] (0,0)--(.7071,.7071) node[above right] {$v_2$};
\draw[black!55] (.31,0) arc (0:45:.31);
\node[black!70,font=\scriptsize] at (.45,.164) {$45^\circ$};
\node[left] at (0,.7071) {$1/\sqrt2$};
\node[below=2pt] at (.7071,0) {$1/\sqrt2$};
\node[below=2pt] at (1.035,0) {$1$};
\node[anchor=west] at (1.61,.46) {%
\begin{tabular}{@{}l@{\hspace{1.6em}}ccc@{}}
\textbf{Second column} & \multicolumn{3}{c}{\textbf{Minors of $[e_1\ v]$ by row pair}}\\
$v=(0,y,z)^{\mathsf T}$ & \makebox[3.5em]{$(1,2)$} & \makebox[3.5em]{$(1,3)$} & \makebox[3.5em]{$(2,3)$}\\
\midrule
\textcolor{ink}{$v_1=(0,1,0)^{\mathsf T}$} & \textcolor{ink}{$1$} & \textcolor{ink}{$0$} & \textcolor{ink}{$0$}\\[5pt]
\textcolor{rust}{$v_2=(0,1/\sqrt2,1/\sqrt2)^{\mathsf T}$} & \textcolor{rust}{$1/\sqrt2$} & \textcolor{rust}{$1/\sqrt2$} & \textcolor{rust}{$0$}
\end{tabular}};
\end{tikzpicture}
\end{center}
Here $\delta_2=1$. The two-row minors are the signed areas of the projections onto the coordinate planes. Rotation preserves the total area, but two projected areas become $1/\sqrt2$. Thus $T_1\in\crit_2(1)$ and $T_2\notin\crit_2(1)$.
\[
 \lim_{d\to\infty}\varphi_{d,d}(I_2)=\lim_{d\to\infty}\varphi_{d,d}(T_1)=0,\qquad
 \lim_{d\to\infty}\varphi_{d,d}(T_2)=2(2^{1/4}-1)^2.
\]
\Needspace{7\baselineskip}
\phantomsection\label{ex:rotation-proof}
\lead{Why this is the minimum.}
Let $c=2^{1/4}$. The minors of $cT_2$ are $1,1,0$, so $cT_2\in\crit_2(1)$ and its distance from $T_2$ is $\sqrt2(c-1)$. For any $X\in\crit_2(1)$, Cauchy--Binet expresses $q=\det(X^{\mathsf T}X)$ as the sum of squares of its three integer minors.

If $q=0$, the columns of $X$ are dependent, so a unit kernel vector $v$ gives $\norm{T_2-X}_F\ge\norm{T_2v}_2=1$. If $q=1$, exactly one minor is nonzero. The remaining row lies in the span of each of the two independent rows of that minor, so it vanishes. The squared error is therefore at least $1/2$, the smallest squared row length of $T_2$.

If $q\ge2$, the singular values of $X$ give $\norm X_F^2=\sigma_1^2+\sigma_2^2\ge2\sqrt q\ge2\sqrt2$. Hence $\norm{T_2-X}_F\ge\norm X_F-\norm{T_2}_F\ge\sqrt2(c-1)$. Since $2(c-1)^2<1/2$, no $X$ is closer than $cT_2$.

The minimum squared error approaches a positive limit. How fast does the excess above this limit vanish? As a preview, specialize \eqref{eq:critmove}, proved below, to $\nu=d^2$, $\rho_2=1$ and $\beta=1/10$. We obtain
\[
 0\le\varphi_{d,d}(T_2)-2(2^{1/4}-1)^2\ll d^{-2/5}.
\]

\Needspace{9\baselineskip}
\subsection{First variation on the rank variety}
A distance estimate alone gives a linear bound on the discrepancy of squared losses on a ball. To obtain the quadratic bound at the actual scale, we first choose a nearest point. The first variation of the squared distance along a feasible curve through that point vanishes. We use the Frobenius inner product $\ip{A}{B}=\tr(A^{\mathsf T}B)$.

\begin{lemma}\label{lem:rankloss}
Let $r\le j\le r_{\max}$, $\norm T_F\le \zeta$, $\rho_j\le1$ and let $Y$ be a nearest point to $T$ in $\RR_j$. There is an $X\in\LL_{d,\mu}$ with
\[
 \norm{T-X}_F^2-\norm{T-Y}_F^2\ll_\zeta \rho_j .
\]
\end{lemma}
\begin{proof}
Use the factors and rounding errors of Lemma~\ref{lem:small} on $\ball_{2\zeta}$, and write $R=T-Y$. The entire curve
\[
 Y(u)=(A+uV)(C+uW)=Y+u(VC+AW)+u^2VW
\]
lies in $\RR_j$, with $Y(1)=X$ from \eqref{eq:factor}. Since $\norm{T-Y(u)}_F^2$ is minimal at zero, its linear coefficient vanishes. Hence
\begin{equation}\label{eq:ranknormal}
 \ip R{X-Y}=\ip R{VW}=O_\zeta(\rho_j).
\end{equation}
Indeed $\norm R_F\le\zeta$ and both rounding errors are $O_\zeta(\sqrt{\rho_j})$. Expanding the squared loss gives
\[
 \norm{T-X}_F^2-\norm{T-Y}_F^2
 =\norm{X-Y}_F^2-2\ip R{X-Y}\ll_\zeta\rho_j .
\]
The argument also covers zero padding when $\rk Y<j$.
\end{proof}

\lead{First regime.}
Apply the lemma at $j=s$. A nearest point in $\LL_{d,\mu}$ belongs to $\RR_s$ by Lemma~\ref{lem:cutoff} on $\ball_{2\zeta}$. This proves \eqref{eq:van2}. The comparison loss is $\sum_{i>s}\sigma_i^2$ for singular values in decreasing order~\cite{ey}. Indeed, for any $Y$ of rank at most $s$, project orthogonally onto its column space by $P$. For left singular vectors $u_i$ of $T$,
\[
 \norm{T-Y}_F^2\ge\norm{(I-P)T}_F^2
 =\sum_{i=1}^{r_{\max}}\sigma_i^2(1-\norm{Pu_i}_2^2)\ge\sum_{i>s}\sigma_i^2 .
\]
The weights $\norm{Pu_i}_2^2$ lie in $[0,1]$ and sum to at most $s$, so they remove at most the first $s$ squared singular values. Truncating the singular decomposition attains equality.

\lead{Critical regime, ranks below $s$.}
If a nearest $Y$ in $\crit_s(\lambda_{d,\mu})$ has rank at most $s-1$, it is also a nearest matrix in $\RR_{s-1}$, since that whole variety lies in $\crit_s(\lambda_{d,\mu})$. Since $\rho_{s-1}\to0$ by \eqref{eq:adjacent}, Lemma~\ref{lem:rankloss} applies at $j=s-1$ for all sufficiently large $\nu$. No regularity or uniqueness of the metric projection is assumed.

\lead{Example of the rounding step.}
Suppose $s=r_{\max}=3$, $r=1$, $d=w^{16}$ and $\mu=w$ for an integer $w\to\infty$. Then $\nu=w^{17}$ and $\rho_3=w^{-14/3}$. Lemma~\ref{lem:rankloss} gives squared loss $O_\zeta(w^{-14/3})$ for every bounded target since $\RR_3$ is the entire space. Here $\eta=\sqrt{\rho_3}$. For comparison, suppose we rounded $A/\eta$ and $C/\eta$ directly. The resulting product would contain an extra term $A(J-I)C$. Choosing $J$ by the elementary identity estimate of Theorem~\ref{th:rate} controls $\norm{J-I}_F$ by $O(\nu^{-1/6})$. Its square is $O(w^{-17/3})$, already smaller than the asserted loss bound. Rounding $J^{-1}C/\eta$ removes this term exactly and works without a rate for $J-I$.

\Needspace{6\baselineskip}
\subsection{Sharpness at vanishing spacing}\label{sec:sharpvan}
Assume $m,n\ge2s$ and work in the first regime of Theorem~\ref{thm:nil}. Since $s<r_{\max}$, the hypotheses are $\rho_s\to0$ and $\rho_{s+1}\to\infty$. We prove both lower bounds of Theorem~\ref{th:rates} with one family of targets. The construction uses two disjoint sets of $s$ rows and two disjoint sets of $s$ columns. Set
\[
 \eta=\sqrt{\rho_s},\qquad a=\frac1{4\sqrt{s}},\qquad
 b=\frac{\sqrt a}{4},\qquad \kappa=b/2 .
\]
Pad the following $2s$-square matrix with zeros to size $m\times n$,
\begin{equation}\label{eq:witness}
 Y_\eta=\begin{pmatrix}
 aI_s & b\eta I_s\\ b\eta I_s & (b^2/a)\eta^2I_s
 \end{pmatrix}.
\end{equation}
The second block row is $b\eta/a$ times the first, so the rank is exactly $s$. Moreover $\norm{Y_\eta}_F=\sqrt{s}(a+b^2\eta^2/a)\le1$ for all sufficiently small $\eta$.

Suppose some $X\in\LL_{d,\mu}$ satisfies $\norm{X-Y_\eta}_F<\kappa \eta$. Eventually $\norm X_F\le2$ and $\rho_{s+1}>2$, so Lemma~\ref{lem:cutoff} gives $\rk X\le s$. Denote its leading $2s$-square corner by
\[
 \begin{pmatrix}P&Q\\ V&W\end{pmatrix}.
\]
Each block changes by less than $b\eta/2$ in operator norm. Hence every singular value of $P$ is at least $a/2$ for small $\eta$, and those of $Q,V$ lie between $b\eta/2$ and $3b\eta/2$. Since the first $s$ columns already have rank $s$, the last $s$ are their combinations with coefficient matrix $P^{-1}Q$. Thus $W=VP^{-1}Q$, and
\[
 0<|\det W|=\frac{|\det V|\,|\det Q|}{|\det P|}
 \le\left(\frac{(3b\eta/2)^2}{a/2}\right)^s
 =\left(\tfrac9{32}\rho_s\right)^s .
\]
This contradicts $\det W\in\rho_s^s\Z$.
Thus $\dist_{d,\mu}(Y_\eta)\ge\kappa \eta$. Since $Y_\eta\in\RR_s\cap\ball_\zeta$,
\[
 h_\zeta(\LL_{d,\mu},\RR_s)\ge\kappa\sqrt{\rho_s},\qquad
 \varphi_{d,\mu}(Y_\eta)-\varphi_{\RR_s}(Y_\eta)\ge\kappa^2\rho_s .
\]
Together with \eqref{eq:van1} and \eqref{eq:van2} these prove the asserted sharp orders.

\lead{Scope of the lower bound.}
The witnesses depend on $d,\mu$ through $\eta$. Their two off-diagonal blocks force the last block to be nonsingular on the scale $\eta^2$. The minor condition excludes that block. This proves worst-case sharpness on a fixed ball and leaves open the rate for individual fixed targets.

\Needspace{6\baselineskip}
\subsection{First variation on a determinant level}
Suppose now that a nearest $Y$ in $\crit_s(\lambda_{d,\mu})$ has rank exactly $s$. Apply Lemma~\ref{lem:finite} on $\ball_{2\zeta}$, write $Y=\mathcal A(U)$ and let $X=\mathcal A(B/\xi_s)$ be the point in \eqref{eq:realize}. Set
\[
 R=T-Y,\qquad D=U^{-1}(B/\xi_s-U).
\]
As in the rank argument, follow the direction from $Y$ to $X$. Normalize the segment to keep its determinant level fixed,
\[
 Y(u)=\frac{Y+u(X-Y)}{\det(I_s+uD)^{1/s}}\qquad (|u|\text{ small}).
\]
The denominator is positive near zero. By linearity, $Y(u)=\mathcal A\bigl(U(I_s+uD)/\det(I_s+uD)^{1/s}\bigr)$. The matrix inside $\mathcal A$ has determinant one, so Lemma~\ref{lem:finite} puts $Y(u)$ in $\crit_s(\lambda_{d,\mu})$. Differentiating the squared distance at zero gives $\ip R{Y'(0)}=0$. Since the derivative of the denominator at zero is $\tr D/s$, we obtain
\begin{equation}\label{eq:tracevariation}
 \ip R{X-Y}=\frac{\tr D}{s}\ip{R}{Y}=O_\zeta(\direrr_s^2).
\end{equation}
Indeed $\norm D_F\ll\direrr_s$ by compactness, and $\det(I_s+D)=1$ gives $|\tr D|\ll_s\norm D_F^2$ as in Theorem~\ref{th:trace}. Also $\norm R_F\le\zeta$ and $\norm Y_F\le2\zeta$. Since $X$ itself lies on this level, \eqref{eq:realize} now gives
\[
 0\le \norm{T-X}_F^2-\norm{T-Y}_F^2
 =\norm{X-Y}_F^2-2\ip R{X-Y}\ll_\zeta \direrr_s^2 .
\]
The segment is taken in the original coordinates because $P,Q$ need not preserve the Frobenius norm. Only minimality at $Y$ is needed, so ties between nearest points cause no difficulty.

\begin{prop}[Transfer at the actual scale]\label{prop:transfer}
Suppose $r<s\le r_{\max}$, $\lambda_{d,\mu}=\rho_s\in[a,b]\subset(0,\infty)$ and either $s=r_{\max}$ or $\rho_{s+1}>2\zeta$. Uniformly for $\norm T_F\le \zeta$ and all sufficiently large $\nu$,
\begin{equation}\label{eq:transfer}
 0\le \varphi_{d,\mu}(T)-\varphi_{\crit_s(\lambda_{d,\mu})}(T)
 \ll_{a,b,\zeta} \rho_{s-1}+\direrr_s^2 .
\end{equation}
\end{prop}
\begin{proof}
The cutoff gives the lower bound. For the upper bound use the preceding two cases, according to the rank of any selected minimizer. For rank below $s$, the factorization estimate on $\ball_{2\zeta}$ uses only $\rho_{s-1}\le1$, which holds uniformly for large $\nu$ by \eqref{eq:adjacent}. At rank $s$, Lemma~\ref{lem:finite} on the same ball gives finitely many multipliers and a common compact set of directions. Taking the larger of the two constants makes the estimate independent of which rank minimizes the loss, including at ties.
\end{proof}
Using the exponents already compared after \eqref{eq:rescale} proves \eqref{eq:critmove}. In particular one obtains a quadratic error bound even at a target where two different ranks attain the same minimum.

\Needspace{6\baselineskip}
\subsection{Moving from the actual scale to its limit}\label{sec:drift}
For $\lambda,\lambda_{d,\mu}\in[a,b]$, recall $\Delta_\rho=|\lambda_{d,\mu}-\lambda|$. Dilate a nearest point in either critical set as in \eqref{eq:rescale}. Its norm is at most $2\zeta$, so
\[
 |\dist_{\crit_s(\lambda_{d,\mu})}(T)-\dist_{\crit_s(\lambda)}(T)|\le (2\zeta/a)\Delta_\rho.
\]
Each distance is at most $\zeta$. Multiplying by the sum of the distances and applying \eqref{eq:transfer} gives
\[
 |\varphi_{d,\mu}(T)-\varphi_{\crit_s(\lambda)}(T)|
 \ll_{a,b,\zeta}\Delta_\rho+\rho_{s-1}+\direrr_s^2 .
\]
This proves \eqref{eq:crit2} and completes Theorems~\ref{th:rates} and~\ref{thm:nil}. All arguments following the square construction use only the indicated approximation errors, integrality, rank and the exact determinant.

\lead{Why a linear term can be necessary.}
Take $m=n=s>r$, $\lambda=1$, and $T=cI_s$ with $0<c<1$ so close to one that $\sqrt s(1-c)<c$. For $u\ge1$ sufficiently close to one,
\[
 \varphi_{\crit_s(u)}(T)=s(u-c)^2.
\]
Indeed a singular candidate has distance at least $c$ by a unit kernel vector. Every nonsingular candidate has $|\det X|\ge u^s$, so $\norm X_F\ge\sqrt s\,u$ by the arithmetic--geometric mean inequality on the squared singular values. The reverse triangle inequality gives distance at least $\sqrt s(u-c)$, attained by $u I_s$. Thus when $\lambda_{d,\mu}>1$ approaches one,
\[
 \varphi_{d,\mu}(T)-\varphi_{\crit_s(1)}(T)
 \ge s(\lambda_{d,\mu}-1)(\lambda_{d,\mu}+1-2c)\ge 2s(1-c)(\lambda_{d,\mu}-1).
\]
For instance, take $d=w^{s-r}$ and $\mu=\lceil w^r(1+1/\log w)^{s/(s-r)}\rceil$ for integers $w\ge3$. Then $\lambda_{d,\mu}=(\mu/w^r)^{(s-r)/s}=1+1/\log w+O(w^{-r})$ and $\nu\asymp w^s$. No fixed power of $\nu^{-1}$ can by itself control the discrepancy from the limiting loss over all such sequences.

\lead{Returning to Example~1.}
For the second row of the table on p.~\pageref{ex:limits}, we have $\mu/d\to2$. The constructive estimates give
\[
 \varphi_{d,\mu}(I_2)=6-4\sqrt2+O\!\left(|\mu/d-2|+\nu^{-1/5}\right).
\]
For this special target the nearest point of the moving set is $\lambda_{d,\mu} I_2$ for $\lambda_{d,\mu}$ near $\sqrt2$, by the same norm comparison. Here $U=I_2$ in \eqref{eq:realize}, so \eqref{eq:tracevariation} gives the stronger $O(|\mu/d-2|+\nu^{-1/2})$, consistent with Nilsson's size-two estimate~\cite[(7)]{nilsson}.

\Needspace{6\baselineskip}
\subsection{Sharp excess loss at half rank}\label{sec:fixed}
We now keep the target fixed and allow \emph{all} feasible lifts. The model minimum is positive. The distance from the trace of the scaled model minimizer to the nearest integer gives a lower bound on the excess.

\begin{theorem}\label{th:fixed}
Let $m=n=s=2g$, $r=g$ and $0<c<1$ with $\sqrt{s}(1-c)<c$. Set $T=cI_s$, $\nu=\mu d$, $u=\sqrt{\mu/d}$ and $\gap_{d,\mu}=\varphi_{d,\mu}(T)-s(u-c)^2$. Uniformly for $u$ sufficiently close to one and $\nu$ sufficiently large,
\begin{equation}\label{eq:tracegap}
 \boxed{\quad \frac{2\min(c,u-c)}{d}\dist(s\sqrt \nu,\Z)
       \ \le\ \gap_{d,\mu}\ \ll_{g,c}\ \nu^{-1/2} .\quad}
\end{equation}
In particular $\gap_{d,\mu}\asymp_{g,c} \nu^{-1/2}$ for every sufficiently large $d$ and all integers $\mu$ satisfying
\begin{equation}\label{eq:window}
 \frac{2}{\sqrt{3g}}\le \frac{\mu-d}{\sqrt d}\le 2\sqrt{\frac{2}{3g}} .
\end{equation}
For every sufficiently small fixed $\eps>0$, the same order holds for a positive fraction of the integers $\mu$ in $[(1+\eps)d,(1+2\eps)d]$ for each sufficiently large $d$. Here the fraction may depend on $g,c,\eps$.
\end{theorem}
\begin{proof}
Here $\rho_s=\nu^{1/2}/d=u$. The strict hypothesis at $u=1$ gives a closed interval around one on which $u>c$ and $c^2-s(u-c)^2\ge\eta>0$. A nonsingular $Y\in\crit_s(u)$ has $|\det Y|\ge u^s$, hence $\norm Y_F\ge\sqrt s\,u$. The reverse triangle inequality gives $\norm{Y-cI_s}_F\ge\sqrt s\,(u-c)$, attained by $Y=uI_s$. A singular $Y$ has squared error at least $c^2$ by a unit kernel vector. Thus $\varphi_{\crit_s(u)}(T)=s(u-c)^2$ throughout the interval, including the portion where $u<1$.

\lead{An inequality for every lift.}
For $X\in\LL_{d,\mu}$ put $\tau=\tr(dX)-s\sqrt \nu$. Since $du=\sqrt \nu$, direct expansion gives
\begin{align}
 \norm{X-cI_s}_F^2-s(u-c)^2
 &=\norm X_F^2-su^2-2c\tau/d \notag\\
 &=\norm{X-uI_s}_F^2+2(u-c)\tau/d .\label{eq:twotraces}
\end{align}
If $X$ is nonsingular then $|\det X|\ge u^s$ by the minor condition. The arithmetic--geometric mean inequality on the squared singular values gives $\norm X_F^2\ge su^2$. Use the first line when $\tau<0$ and the second when $\tau\ge0$. The excess is at least $2\min(c,u-c)|\tau|/d$. Since $\tr(dX)$ is integral, $|\tau|\ge\dist(s\sqrt \nu,\Z)$.

A singular $X$ has a unit kernel vector and costs at least $c^2$, giving excess at least $\eta$. The left side of \eqref{eq:tracegap} is at most $c/d$ since the distance to $\Z$ is at most $1/2$. For $d\ge c/\eta$ this is at most $\eta$, and $d=\sqrt\nu/u$ tends to infinity uniformly on our interval. Minimizing proves the first inequality. Only the minor spacing and the integrality of $dX$ enter this lower bound.

\lead{Upper bound from the weighted line.}
Take $B$ to be the direct sum of $g$ blocks \eqref{eq:weighted} with both weights one. Then $X=B/d\in\LL_{d,\mu}$ and Section~\ref{s:line} gives
\[
 \norm{X-uI_s}_F\le4u\sqrt g\,\nu^{-1/4},\qquad
 \tau=g\bigl(\lceil2\sqrt\nu\rceil-2\sqrt\nu\bigr)\in[0,g).
\]
The trace formula follows from the line equation in each block. Since $1/d=u/\sqrt\nu$, the second line of \eqref{eq:twotraces} proves the upper bound. Nilsson's difference-of-squares block~\cite[proof of (7)]{nilsson} gives the same order.

\lead{Intervals approaching the critical ratio.}
Define $f(x)=g(d+x)-2g\sqrt{dx}=g(\sqrt x-\sqrt d)^2$. For integer $\mu$ we have $\dist(f(\mu),\Z)=\dist(s\sqrt \nu,\Z)$. Put $y=(\mu-d)/\sqrt d$. Uniformly in \eqref{eq:window},
\[
 f(\mu)=\frac{gy^2}{(1+\sqrt{\mu/d})^2}
      =\frac{gy^2}{4}+O_g(d^{-1/2}).
\]
The main term lies in $[1/3,2/3]$. Thus $\dist(s\sqrt \nu,\Z)\ge1/4$ eventually for every one of these $\asymp_g\sqrt d$ integers $\mu$. Since $u\to1$, \eqref{eq:tracegap} proves the asserted order.

\lead{A positive fraction in a fixed interval.}
Choose $\eps$ small enough that $u$ stays in the chosen neighborhood and, on $[(1+\eps)d,(1+2\eps)d]$,
\[
 0<g(1-(1+\eps)^{-1/2})\le f'(x)=g(1-\sqrt{d/x})\le1/4 .
\]
Let $x_-$ and $x_+$ be the first and last integers in this interval. Since $x_+-x_-\ge\eps d-2$, the derivative bound gives $f(x_+)-f(x_-)\gg_{g,\eps}d$. This range contains $\gg_{g,\eps}d$ half-integers. For each half-integer in this range, take the first integer $\mu$ at which $f(\mu)$ reaches or exceeds it. The overshoot is at most $1/4$ by the mean value theorem. Distinct crossings give distinct integers and $\dist(f(\mu),\Z)\ge1/4$ at each of them. Apply \eqref{eq:tracegap} once more.
\end{proof}

\lead{Two sequences of moduli.}
Taking $d=2gw^2$ and $\mu=d+2w$ in \eqref{eq:window} gives $gy^2/4=1/2$. The shift in the model minimum is of order $w^{-1}$ while the excess is of order $w^{-2}$. At $\mu=d$, the block $\sm{d&1\\0&d}$ in the same direct sum gives excess at most $g/d^2$. Thus a matching lower bound for every pair is impossible.

\Needspace{12\baselineskip}
\subsection{Constructive and Hecke bounds at positive spacing}
The two proofs differ at one step of the rectangular construction. For a rank-$s$ model point, \eqref{eq:realize} requires a square matrix near a prescribed direction. Theorem~\ref{th:rate} constructs that matrix by elementary operations. Proposition~\ref{prop:hecke} gives a stronger uniform bound without selecting the matrix. For lower ranks, both arguments use the elementary rounding in Lemma~\ref{lem:small}.

\begin{corollary}[Alternative exponents from Hecke theory]\label{cor:spec}
In the second regime of Theorem~\ref{th:rates}, estimates \eqref{eq:crit1}--\eqref{eq:critmove} hold for every fixed $0<\beta<\alpha_s^{\mathrm H}$, where
\[
 \alpha_s^{\mathrm H}=\begin{cases}
 25/192 & s=2,\\
 \min(r,s-r)/[2(s^2-1)]&s\ge3.
 \end{cases}
\]
\end{corollary}
\begin{proof}
Here $1\le r<s$ and $\nu=\mu d$ is an integer tending to infinity. Section~\ref{sec:operator} applies with $(t,k)=(s,s-r)$, even when $d$ and $\mu$ have common factors. The scales $\rho_s$ eventually lie in a compact subinterval of $(0,\infty)$. Thus Lemma~\ref{lem:finite} on $\ball_{2\zeta}$ puts all rank-$s$ directions in one compact subset of $\SL_s(\R)$. Proposition~\ref{prop:hecke} gives $\direrr_s=\nu^{-\beta}$ uniformly there. For $s\ge3$,
\[
 \alpha_s^{\mathrm H}\le \frac{r}{2(s^2-1)}\le\frac{r}{2s(s-1)} .
\]
For $s=2$ we have $25/192<1/4$. Thus \eqref{eq:adjacent} gives $\sqrt{\rho_{s-1}}\ll \nu^{-\beta}$ in every case. Substitution in \eqref{eq:moving} and \eqref{eq:transfer}, followed by dilation, proves the result.
\end{proof}

\begin{center}
\renewcommand{\arraystretch}{1.12}
\begin{tabular}{@{}lcccc@{}}
\toprule
& \multicolumn{2}{c}{Set error $O(\nu^{-\beta})$} & \multicolumn{2}{c}{Excess squared loss $O(\nu^{-2\beta})$}\\
\cmidrule(lr){2-3}\cmidrule(lr){4-5}
$(s,r)$ & Constructive & Hecke & Constructive & Hecke\\
\midrule
$(2,1)$ & $1/10$ & $<25/192$ & $1/5$ & $<25/96$\\
$(3,1)$ & $<1/114$ & $<1/16$ & $<1/57$ & $<1/8$\\
$(4,2)$ & $<1/116$ & $<1/15$ & $<1/58$ & $<2/15$\\
$(5,2)$ & $<1/410$ & $<1/24$ & $<1/205$ & $<1/12$\\
$(6,3)$ & $<1/220$ & $<3/70$ & $<1/110$ & $<3/35$\\
\bottomrule
\end{tabular}
\end{center}
The table compares the pure power exponents $\beta$ and $2\beta$ at the actual scale $\rho_s$. An entry $<a$ permits every fixed positive exponent below $a$. For $s\ge3$ the constructive estimates can be sharpened by substituting $\direrr_s=\nu^{-\alpha_s} b_\nu^{v_s/u_s}$ from \eqref{eq:lograte} into \eqref{eq:moving} and \eqref{eq:transfer}. The lower-rank error is smaller by the strict inequality in Section~\ref{sec:critical-scale}. Thus at $(s,r)=(5,2)$ the excess squared loss is $O(\nu^{-1/205}b_\nu^{120/41})$. The Hecke argument gives $O(\nu^{-1/12+\eps})$ for every $\eps>0$. Comparison with the fixed limiting set adds $O(\Delta_\rho)$ in both methods.

\lead{Why the full spectral exponent survives.}
For $(s,r)=(6,3)$, the size-five spectral threshold is $1/24$, smaller than $3/70$. Using the size-five spectral rate for a separate approximation to the identity would give a weaker guarantee. Lemma~\ref{lem:small} instead gives $\sqrt{\rho_5}\ll \nu^{-1/20}$ when $\rho_6$ stays bounded. Since $1/20>3/70$, the size-six estimate alone determines the exponent in the last row.

\Needspace{10\baselineskip}
\section{Applications and further questions}\label{sec:appl}
\subsection{A sharp threshold for a common radix}\label{sec:threshold}
The threshold follows from the determinant constraint and a specialization of Pullagurla's construction. We also explain how Nilsson's limit theorem gives the same threshold. We make no priority claim for the threshold or the special identity estimates.

Here $t=n$ and $k=n-r$. In the original orientation, each group has $r_0$ unit factors and $k_0$ copies of $\nu$. Thus
\[
 g=\gcd(n,r),\qquad r_0=r/g,\qquad k_0=(n-r)/g,\qquad
 \ell=r_0+k_0,\qquad h=\min(r_0,k_0).
\]

\begin{corollary}\label{cor:den}
Fix integers $a\ge2$ and $1\le r<n$. Consider $I_n=Z+a^qH+E$ with $\rk Z=r$ and $a^b Z,H$ integral, where $q\ge1$ and $b\ge0$ are integers. For every fixed $0<\eta<1/(2n)$, the least $b$ allowing $\norm E_F\le\eta$ is, for all sufficiently large $q$,
\[
                  b_*(q)=\left\lceil\frac{q(n-r)}r\right\rceil=\left\lceil\frac{k_0q}{r_0}\right\rceil .
\]
For $\nu=a^{q+b_*(q)}$ the error can be taken $O_{a,n}(\nu^{-1/\ell})$.
\end{corollary}

\begin{proof}
The minor condition gives $\det(I_n-E)\in a^{q(n-r)-br}\Z$. Each singular value lies between $1-\eta$ and $1+\eta$. The absolute determinant is positive and at most $(1+\eta)^n<e^{1/2}<2$. Thus $q(n-r)-br\le0$.

Conversely, at $b=b_*(q)$ the cyclic construction in Section~\ref{sec:band} gives a matrix $Z$ of rank exactly $r$ and satisfies \eqref{eq:bandrate} for every $q$. The bound tends to zero, proving sufficiency and the stated rate.
\end{proof}

\lead{The threshold from Nilsson's theorem.}
To see the threshold from Nilsson's theorem, set $b=b_*(q)$, $d=a^b$, $\mu=a^q$ and $\chi_q=r_0b-k_0q$. Then
\[
 0\le\chi_q<r_0,\qquad \rho_n^n=a^{-g\chi_q},\qquad
 (q+b)/\ell=q/r_0+\chi_q/(r_0\ell).
\]
On each residue class of $q$ modulo $r_0$, the scale $\rho_n$ is constant and $I_n\in\crit_n(\rho_n)$ since $\det I_n=1\in a^{-g\chi_q}\Z$. Theorem~\ref{thm:nil} therefore gives approximants tending to $I_n$. Their ranks before correction must eventually equal $r$, since a budget of $r-1$ would force the determinant into $a^{q+b-g\chi_q}\Z$. This proves sufficiency qualitatively on all residue classes. Since $\gcd(r_0,k_0)=1$, $\chi_q=0$ exactly when $r_0\mid q$.

\Needspace{8\baselineskip}
\lead{When does the dyadic formula apply?}
For $a=2$ let $r_{\min}$ be the least rank of $Z$ allowing $\norm E_F\le\eps\sqrt n$ at $I_n$. For integers $b,q\ge1$ and $d_0=\gcd(b,q)$, Pullagurla~\cite[Theorem~1]{pullone} proves
\begin{equation}\label{eq:pullwindow}
 r_{\min}=\left\lceil\frac{nq}{b+q}\right\rceil
 \quad\text{if}\quad
 (4^{d_0}-1)^{-1/2}\le\eps<
 \min\{n^{-1/2},2^{d_0/n}-1\}.
\end{equation}
Since $\norm{I_n}_F=\sqrt n$, our tolerance corresponds to $\eps=\eta/\sqrt n$. The inequality $\lceil nq/(b+q)\rceil\le r$ is equivalent to $b\ge b_*(q)$.

For the rest of this comparison, take the least candidate denominator exponent $b=b_*(q)=\lceil k_0q/r_0\rceil$. Then $0\le\chi_q=r_0b-k_0q<r_0$. If $q=r_0u$ for a positive integer $u$, then $b=k_0u$ and $d_0=u$ since $\gcd(r_0,k_0)=1$. Thus Pullagurla's formula applies for all large $u$.

If $r_0\nmid q$, then $\chi_q>0$ and $d_0\mid\chi_q$. Hence $1\le d_0\le r_0-1$, and the lower endpoint of the tolerance range in \eqref{eq:pullwindow} stays bounded away from zero. For example, with $(n,r)=(5,2)$ and $q=2u+1$ one has $b=3u+2$ and $d_0=1$. The required $\eps\ge1/\sqrt3$ contradicts $\eps<1/\sqrt5$. The next two arguments explain why the underlying methods still work for every residue class.

\Needspace{11\baselineskip}
\subsection{A direct estimate from cyclic bands}\label{sec:band}
We give a self-contained derivation of the single-matrix consequence of Pullagurla's construction~\cite[Section~3.7]{pullone}, \cite[Theorem~1, parts 1--2]{pulltwo}. For $b=b_*(q)$ it gives the bound
\begin{equation}\label{eq:bandrate}
 \boxed{\quad \norm E_F^2\le g\sum_{j=1}^{k_0}(\ell-j)a^{-2\lfloor jq/r_0\rfloor},
 \qquad \norm E_F\ll_{a,n}\nu^{-1/\ell}.\quad}
\end{equation}
The estimate concerns the identity. It does not require an estimate for arbitrary directions.

\lead{Pullagurla's cyclic windows.}
For $1\le r_0\le\ell$ construct a $r_0\times\ell$ matrix $U_{\ell,r_0}$ beginning with $I_{r_0}$. All square minors lie in $\{0,\pm1\}$ and every $r_0$ cyclically consecutive columns have determinant $\pm1$. Start with $U_{r_0,r_0}=I_{r_0}$.
\begin{itemize}\setlength\itemsep{2pt}
\item If $2r_0\le\ell$, prepend $I_{r_0}$ to $U_{\ell-r_0,r_0}$. Repeated columns preserve the minor property. A window beginning in the new copy runs through a cyclic permutation of the standard basis. Other windows are old cyclic windows since the new prefix duplicates the old one.
\item If $r_0<\ell<2r_0$, write $U_{\ell,\ell-r_0}=[I_{\ell-r_0}\mid A]$ and use $[I_{r_0}\mid-A^{\mathsf T}]$. Before cyclically permuting the blocks this is $[-A^{\mathsf T}\mid I_{r_0}]$. Expansion along identity columns gives the minor property. A maximal minor before the permutation equals up to sign the complementary maximal minor of $[I_{\ell-r_0}\mid A]$, since both expansions leave transposed submatrices of $A$. The complement of a cyclic window is cyclic.
\end{itemize}
The second step reduces $r_0$ at fixed $\ell$, and the first reduces $\ell$, proving termination.

Index the columns $u_i$ from zero modulo $\ell$. For $W_i=[u_i,u_{i-1},\ldots,u_{i-r_0+1}]$, take row $i$ of $C$ to be the first row of $W_i^{-1}U_{\ell,r_0}$. Cramer's rule gives entries $0,\pm1$. Row $i$ is one at $i$ and zero at the preceding $r_0-1$ cyclic positions. Thus
\[
 C_{ij}=0\quad\text{if }(j-i)\bmod\ell>k_0,\qquad \rk C=r_0 .
\]
Indeed the first $r_0$ rows and columns form a unit upper triangular block, and every row lies in the row space of $U_{\ell,r_0}$.

\lead{Rounding the weights.}
Use ordinary indices $0\le i,j<\ell$ for the weights, with no cyclic reduction. For arbitrary $q$ take $w_i=\lfloor iq/r_0\rfloor$ and $Z_{ij}=a^{w_i-w_j}C_{ij}$. This diagonal similarity preserves rank. Below the diagonal a nonzero entry has $i-j\ge r_0$, so $w_i-w_j\ge q$. Above it a nonzero entry has $1\le j-i\le k_0$ and
\[
 \lfloor(j-i)q/r_0\rfloor\le w_j-w_i\le\lceil k_0q/r_0\rceil=b .
\]
Cancel the lower entries by $a^qH$ and the upper entries by $E$. Taking $g$ copies gives rank $r$ and \eqref{eq:bandrate} by counting entries on each superdiagonal, since $(q+b)/\ell=q/r_0+\chi_q/(r_0\ell)$. The floor weights are used for a single matrix only.

\lead{Cost for a common radix.}
For fixed $n,r$ the integer window matrix $C$ is independent of $a,q$. Its nonzero entries are signs, and the exponents $w_i-w_j$ have magnitude $O_n(q)$. Since $\nu=a^{q+b}$, every numerator and denominator in the displayed construction has $O_n(\log\nu)$ bits. Binary powering therefore constructs $Z,H,E$ in polynomial time in $\log\nu$. Here the radix and exponents are given. Appendix~\ref{app:bitcost} treats arbitrary moduli and general square directions without a radix representation.

\Needspace{6\baselineskip}
\subsection{What this gives for prescribed Smith forms}\label{sec:aligned}
Write $\xi_n=\nu^{(n-r)/n}$. At perfect $\ell$th powers we can approximate $I_n$ while prescribing the Smith form exactly. The two cases with $h=1$ illustrate how inversion exchanges the two multiplicities.

\Needspace{11\baselineskip}
\lead{The two identity constructions when $h=1$.}
With the notation of this section, $h=1$ exactly when $r=g$ or $r=n-g$. Both cases use $g$ blocks of size $\ell$. Fix an integer $a\ge2$ and take $\nu=a^\ell$.

First suppose $r=g$. We use OpenAI's rank-one matrix~\cite[p.~21]{atg} on each block. Nilsson~\cite[Section~5]{nilsson} computes the error for its transpose and discusses disjoint copies. Feng~\cite[Section~15.3]{feng} and Zhan~\cite[Section~1.2]{zhan} also assemble these blocks. In our orientation,
\[
 Z_+=(a^{i-j})_{1\le i,j\le\ell}
     =(1,a,\ldots,a^{\ell-1})^{\mathsf T}(1,a^{-1},\ldots,a^{1-\ell}).
\]
Take $d_+=a^{\ell-1}$ and $\mu_+=a$. Then $d_+Z_+$ is integral. Set $(H_+)_{ij}=-a^{i-j-1}$ for $i>j$ and zero otherwise. This cancels the strictly lower entries. With $S$ the $\ell\times\ell$ matrix of ones on the first superdiagonal and zeros elsewhere, the corrected numerator is
\[
 B_+=d_+(Z_++aH_+)=d_+\sum_{j=0}^{\ell-1}(S/a)^j
       \equiv d_+Z_+\pmod\nu .
\]
The lift criterion makes the last $\ell-1$ Smith entries divisible by $\nu$. Since $\det B_+=d_+^\ell=\nu^{\ell-1}$, its Smith form is $D=\diag(1,\nu I_{\ell-1})$. For $a=2^q$ the denominator exponent is $b=(\ell-1)q$, exactly the threshold in Corollary~\ref{cor:den}.

For $r=n-g$ we invert the corrected numerator $B_+$. The rank-one matrix $Z_+$ is singular. Since $S^\ell=0$,
\[
 B_-=\nu B_+^{-1}=aI_\ell-S,\qquad d_-=\nu/d_+=a,\qquad \mu_-=a^{\ell-1}.
\]
Indeed, if $B_+=P D Q$ with $P,Q$ unimodular, then $B_-=Q^{-1}(\nu D^{-1})P^{-1}$. Reordering the diagonal gives $\SN(B_-)=\diag(I_{\ell-1},\nu)$. This proves the complementary lift condition even for composite $a$. One can also see the lift directly. Subtract $\nu e_\ell e_1^{\mathsf T}$ from $B_-$, where $e_i$ are the coordinate vectors. The result annihilates $(1,a,\ldots,a^{\ell-1})^{\mathsf T}$ and retains the leading minor $a^{\ell-1}$ of order $\ell-1$. Its rank is therefore exactly $\ell-1$.

For either sign take $B$ to be the direct sum of $g$ copies of $B_\pm$ and $E=I_n-B/d_\pm$. The unit Smith entries now number $r$, and $d_\pm=\nu^{(n-r)/n}$ in the respective cases. Counting the entries above the diagonal gives
\[
 \norm E_F^2=
 \begin{cases}
 g\displaystyle\sum_{j=1}^{\ell-1}(\ell-j)a^{-2j},&r=g,\\[3pt]
 g(\ell-1)a^{-2},&r=n-g .
 \end{cases}
\]
The formulas agree for $\ell=2$. Both give $\norm E_F\ll_n\nu^{-1/\ell}$ along perfect $\ell$th powers. The cyclic construction gives the same order for all multiplicities, as we now show.

\Needspace{8\baselineskip}
\lead{An admissible matrix at every perfect $\ell$th power.}
Let $\nu=a^\ell$ with any integer $a\ge2$. Apply Section~\ref{sec:band} with this radix, $q=r_0$ and $b=k_0$, so $d=a^{k_0}=\xi_n$. The integral numerator $B=d(I_n-E)$ is upper triangular with diagonal $d$, and
\[
 B\equiv dZ\pmod \nu,\qquad
 \rk(dZ)=r,\qquad \det B=d^n=\nu^{n-r}.
\]
By the lift criterion of Section~\ref{sec:smith}, the last $n-r$ Smith entries are divisible by $\nu$. The determinant forces them to equal $\nu$ and the rest to equal one. Hence $B$ is admissible in the sense of Theorem~\ref{th:rate}. The finite sum in \eqref{eq:bandrate} gives
\[
 \norm{B/\xi_n-I_n}_F\le
 \Big(g\sum_{j=1}^{k_0}(\ell-j)a^{-2j}\Big)^{1/2}\ll_n \nu^{-1/\ell}.
\]
We use the finite sum directly because the radix now varies. At half rank $\ell=2$ this gives $\nu^{-1/2}$ for squares. The sharp $\nu^{-1/4}$ in Theorem~\ref{th:rate} concerns a bound for all sufficiently large integers. At $d=\mu=a$, the unit diagonal of $B/d$ also implies
\[
 \norm{B/d-cI_n}_F^2-n(1-c)^2=\norm{B/d-I_n}_F^2
\]
at the scalar target of Theorem~\ref{th:fixed}. Its trace obstruction vanishes on these pairs.

\lead{The determinant matters.}
Now allow arbitrary $q\ge1$ and set $b=b_*(q)$, $d=a^b$, $\nu=a^{q+b}$. For the triangular numerator $B=d(I_n-E)$ obtained by cancelling the lower entries in Section~\ref{sec:band},
\[
 \det B=d^n=\nu^{n-r}a^{g\chi_q}.
\]
When $\chi_q>0$ this particular $B$ has the desired lift but its determinant is too large for the prescribed class. A different specialization of Pullagurla's polynomial gives the class for every $\nu$ without targeting a direction. Write $C=C_++C_-$ for the upper triangular and strictly lower parts of the matrix constructed in Section~\ref{sec:band}. Then~\cite[Theorem~1, part 3]{pulltwo}
\[
 \det(C_++xC_-)=(1-x)^{k_0} .
\]
Indeed the first $r_0$ rows of $C_-$ vanish, so the degree is at most $k_0$. Expanding $C+(x-1)C_-$ by rows, a nonzero term must use at least $k_0$ rows of $C_-$. At $x=0$ the determinant is one. Evaluating at $x=1-\nu$ gives a matrix congruent to $C$ modulo $\nu$ with determinant $\nu^{k_0}$. The same lift and determinant argument gives the specified invariant factors after $g$ copies. This representative has normalized diagonal $1/\xi_n$, tending to zero. The additional task in Theorem~\ref{th:rate} is control of the real direction.

\Needspace{6\baselineskip}
\subsection{The triangular construction at the rounded threshold}
Pullagurla's first construction~\cite[Section~3.1]{pullone} gives another route to the order $\nu^{-1/\ell}$ in \eqref{eq:bandrate}. We detail the specialization because the error estimate stated in terms of $\gcd(b,q)$ can obscure this consequence. Use one reduced block of length $\ell$, radix $a\ge2$, $b=\lceil k_0q/r_0\rceil$, $m_0=b+q$ and $\nu=a^{m_0}$.

\lead{Relations and rank.}
Work with coordinate vectors in $(\Z/\nu\Z)^\ell$. At step $i=1,\ldots,\ell$ keep $a^{v_i}e=u$, where $e$ is the current coordinate, $1\le v_i\le m_0$ and $u$ is a formal integer combination of earlier outputs. Initially $v_1=m_0$ and $u=0$. Write $v=v_i$.
\begin{itemize}\setlength\itemsep{2pt}
\item For $v\ge b$, output $x_i=a^{v-b}e$ and record $a^b x_i=u$. If $v>b$, continue with $(v-b,x_i)$ on the same coordinate. If $v=b$, finish it and reset to $(m_0,0)$ on the next.
\item For $v<b$, let $e'$ be the next coordinate. Output $x_i=e+a^qe'$ and record $a^b x_i=a^{b-v}u$. Finish $e$ and continue on $e'$ with $(v+q,a^v x_i-u)$, since $a^v x_i-u=a^{v+q}e'$.
\end{itemize}
Each step consumes $b$ exponent units, with $m_0$ per coordinate. Thus $\lfloor\ell b/m_0\rfloor=k_0$ coordinates finish for large $q$, since $\ell b=k_0m_0+\chi_q$ and $0\le\chi_q<r_0<m_0$ eventually. The recorded relations form a lower triangular matrix $A$ with diagonal $a^b$. With $X$ the matrix of output rows restricted to finished coordinates, $AX\equiv0\pmod\nu$. Let $J$ index the finishing steps in order. Each such output has coefficient one on the coordinate it finishes and can involve only the next coordinate as well. Hence the row submatrix $X_J$ is unit upper triangular and has an integral inverse. Writing $A_{:,J}$ for the columns indexed by $J$ gives
\[
 A_{:,J}\equiv-A_{:,J^c}X_{J^c}X_J^{-1}\pmod\nu .
\]
Choose integer representatives for the coefficients on the right and replace the columns in $J$ by these combinations. The result has rank $r_0$ since the unchanged columns are independent.

\lead{The spacing of the exponents.}
Each update replaces $v_i$ by the representative of $v_i-b$ in $\{1,\ldots,m_0\}$ modulo $m_0$. Thus $v_i\equiv-(i-1)b\pmod{m_0}$. For $2\le i\le\ell$, coprimality of $k_0$ and $\ell$ gives $\dist((i-1)k_0/\ell,\Z)\ge1/\ell$. Since $b/m_0=k_0/\ell+\chi_q/(\ell m_0)$, the triangle inequality yields
\[
 \dist(v_i,m_0\Z)\ge m_0/\ell-(i-1)\chi_q/\ell .
\]
We need only one bound on the formal coefficients of $u$ at the start of step $i$,
\[
 |\text{coefficient of }x_j\text{ in }u|\le a^{\max(0,v_i-q)}\qquad (j<i).
\]
It holds initially and after resetting to $0$ or $x_i$. In the remaining case $u$ becomes $a^{v_i}x_i-u$ and $v_{i+1}=v_i+q$. The new coefficient is exactly $a^{v_i}$ and the older coefficients only change sign, proving the bound by induction.

In either branch row $i$ of $A/a^b$ records the coefficients of $x_i-a^{-\min(b,v_i)}u$. Thus every off-diagonal entry is at most $a^{-z_i}$ in absolute value, where
\[
 z_i=\min(b,v_i)-\max(0,v_i-q)=\min(b,q,v_i,m_0-v_i).
\]
The first row has no error. For $i>1$ the residue bound above and $b=(k_0m_0+\chi_q)/\ell$, $q=(r_0m_0-\chi_q)/\ell$ give $z_i\ge m_0/\ell-O_n(1)$.
If $\widetilde A$ denotes the lift, take $Z=\widetilde A/a^b$, $H=(A-\widetilde A)/\nu$ and $E=I_\ell-A/a^b$ on each block. Taking $g$ copies gives rank $r$ and $\norm E_F=O_{a,n}(\nu^{-1/\ell})$.

\Needspace{6\baselineskip}
\subsection{An example with bounded gcd}
For integers $u\ge0$, take $(n,r)=(5,2)$, $q=2u+1$ and $b=3u+2$. The cyclic construction gives
\[
 C=\begin{pmatrix}
 1&-1&1&-1&0\\
 0&1&0&1&-1\\
 1&0&1&0&-1\\
 0&1&0&1&-1\\
 -1&0&-1&0&1
 \end{pmatrix},\qquad
 (w_0,w_1,w_2,w_3,w_4)=(0,u,2u+1,3u+1,4u+2).
\]
Rows three, four and five are respectively the sum of the first two, the second, and the negative of the third. The leading $2\times2$ minor is one. The strictly lower nonzero entries of $C$ are at least two positions below the diagonal, and each such weight difference is at least $q$. The upper entries have weight differences at most $3u+2=b$. Scaling and cancelling as in Section~\ref{sec:band} gives
\[
 \norm E_F^2=a^{-2u}+a^{-2(u+1)}+3a^{-2(2u+1)}
                   +a^{-2(3u+1)}+a^{-2(3u+2)} .
\]
Here $\nu=a^{5u+3}$ and $\gcd(b,q)=1$ for every $u$. Thus the error is $O_a(\nu^{-1/5})$. For $a=2$ the window in \eqref{eq:pullwindow} is empty for every $u$. For comparison, the arbitrary-direction estimate \eqref{eq:lograte} gives $O(\nu^{-1/410} b_\nu^{60/41})$ and Proposition~\ref{prop:hecke} gives every exponent below $1/24$. The specialization here uses the common radix and the identity direction.

\lead{Related two-error problems.}
The preprint~\cite{rankbounds} gives related rank bounds for shared-index flattenings. Nilsson~\cite{cuts} studies simultaneous cuts for independent copies with binary supports and integral approximants.

\Needspace{11\baselineskip}
\subsection{Further questions}
\lead{Optimal rates.}
For $h\ge3$ in Theorem~\ref{th:rate}, can another construction attain $h/(2\ell)$ at every rational target? Section~\ref{sec:sharpvan} settles the worst-case order when $m,n\ge2s$. What is the sharp order when $r_{\max}<2s$, and which fixed targets exhibit the worst-case rate?

\lead{Rates attainable in polynomial time.}
For rational input in fixed dimension $t\ge3$, Appendix~\ref{app:bitcost} gives a polynomial time construction with error \eqref{eq:lograte}. Can one remove its logarithmic factor while retaining polynomial time? Can a deterministic algorithm reach the uniform exponents of Proposition~\ref{prop:hecke} with polynomial bit cost and comparable bounds on the number and size of the shears?

\Needspace{10\baselineskip}
\appendix
\section{Exact examples and reproducibility}\label{s:examples}
The finite checks below illustrate the proofs and verify the order of the matrix products.

\lead{Checking the local corrections.}
The program constructs $A$ together with integral certificates $U,V$ and a permutation $D_*$ of its required Smith diagonal. It checks $A=UD_*V$ and $\det U\det V=1$ before and after the corrections. For a composite modulus testing $\det A=\nu^k$ and integrality of $\nu A^{-1}$ alone would be insufficient. For example $\diag(1,1,2,2,4)$ passes both tests at $\nu=4$, $k=2$.

The tests include identity, rational diagonal and dense lower targets and up to three groups. The upper entries, diagonal deviations and boundedness are checked after every step. The local tests use $a^\ell<\nu<(a+1)^\ell$. Rounding in the balancing step uses exact comparisons of $\ell$th powers, including for $\kappa$ in the exceptional step. The subsequent sweep replaces $\xi_*$ by $a^h$ in the balanced orientation. This changes the scale by a relative $O(1/a)$, adequate for the finite checks. The contraction is implemented by rounded iteration, with the final residual tested separately.

\lead{Reproducing the checks.}
Run the exact checks from the source directory with Python 3.9 or later and assertions enabled.
\par{\small\ttfamily python3 -B Arithmetic\_matrix\_Approx\_Lifts.py}\par
\begingroup\small
\begin{itemize}\setlength\itemsep{1pt}\setlength\parskip{0pt}\setlength\parsep{0pt}
\item Of 111 local correction tests, 95 include a total of 446 nonzero quadratic interactions and cover the coprime pairs $2\le h<\ell/2$, $\ell\le17$. The other 16 test singleton corrections with $h=1$. The shifted-product tests use a variable primitive row in size two.
\item In 210 tests of ordinary rounding with $\nu\equiv2\pmod4$, we keep the original orientation and compare $\ell$th powers to handle the irrational scale $\xi=\nu^{k/t}$.
\item We test 252 rational Smith diagonals in Section~\ref{s:rational}, the example modulo twelve, 300 Smith basis changes and 21 products with three error terms. For comparison, 63 tests use a global recurrence in place of local corrections.
\item For each $2\le \nu\le1001$, six choices of $u$ with $v=1$ test the row bounds with outward integer rounding and the shear factorization. Two additional choices of $(u,v)$ test the general weighted line.
\item Two hundred rectangular cases check rounding with $J^{-1}$, lift congruences, first variation and dilation. Another 400 check the trace gap on $d=2gw^2$, $\mu=d+2w$.
\item For \eqref{eq:witness}, 64 tests exclude all grid points satisfying the minor condition in the open ball of radius $1/(16w)$ for $s=r=1$, $m=n=2$, $d=w^2$, $\mu=16d^2$. We check 4,950 exponent comparisons for $2\le s\le100$.
\item For $T=3I_2/4$ the script minimizes over all lifts for $2\le d\le16$, $d\le \mu\le\lfloor3d/2\rfloor$. A rank-one competitor bounds the search radius. A nonsingular numerator $B$ qualifies exactly when $\nu\gcd(B_{ij})\mid\det B$ by Smith form. All 79 optima satisfy the lower bound in \eqref{eq:tracegap} and both block upper estimates. We also check 1,257 pairs in \eqref{eq:window} and eight fixed intervals.
\item In Section~\ref{sec:appl}, 891 tests check both constructions and the coefficient bound on $u$ for coprime $1\le r_0<\ell\le9$, radices $2,3,6$ and eleven choices of $q$.
\end{itemize}\endgroup

\Needspace{6\baselineskip}
\lead{Additional checks for Appendix~\ref{app:bitcost}.}
\par{\small\ttfamily python3 -B Arithmetic\_matrix\_Approx\_Lifts\_Appendix\_B.py}\par
The supplemental script checks 3,096 modular pivots, 305 Smith reductions with their basis changes, 352 continued fraction cases and 71 block corrections using the floor normalization of Appendix~\ref{app:bitround}. It also checks the two scale identities in \eqref{eq:bit-errors} for $3\le t\le50$. For $(t,r)=(3,2)$ the script also composes the full construction for a dense rational target at $\nu=2^p+2$ with $p=2048,2816,3584$. It checks the two multipliers and $\norm{B/\xi-U}_F\le10/x$ for these examples by testing both endpoints of the interval for $1/\xi$ given by $\lfloor\xi\rfloor$. The norm is convex on this segment. These tests use prescribed shifts. The script also checks 32 instances each of the two mesh choices and the denominator example of Appendix~\ref{app:bitround}, runs the full shift search there for $\nu=65536$, and verifies the two thresholds for $x\ge2$.

\Needspace{12\baselineskip}
\section{Bit complexity of the square construction}\label{app:bitcost}
Fix $1\le r<t$. Write $k=t-r$, $g=\gcd(t,r)$, $\ell=t/g$, $h=\min(k,r)/g$, $\gamma=1/(2\ell)$ and $\xi=\nu^{k/t}$. For $\nu\ge2$ let $b_\nu=\lceil\log_2(2\nu)\rceil$. Let $h_0$ be the total binary length of the numerators and positive denominators of the entries of $U\in\SL_t(\Q)$, including signs. Write $b_{\rm in}=b_\nu+h_0$ for the input size parameter.

\begin{prop}\label{prop:bitcost}
For any fixed $\zeta\ge1$ and rational inputs with $\htm U\le\zeta$, the square estimates of Theorem~\ref{th:rate} can be attained by deterministic algorithms using polynomially many bit operations in $b_{\rm in}$, without integer factorization. They return integral unimodular $P,Q$ and
\[
             B=P\diag(I_r,\nu I_k)Q,\qquad \det P\det Q=1.
\]
With ordinary binary arithmetic, the cost is $O_{t,\zeta}(b_{\rm in}^4)$ bit operations uniformly in the rational input. The faster approximation estimate for a fixed rational target is pointwise in $U$, with a constant and threshold that may depend on $U$.
\end{prop}

For the uniform construction in size $t\ge3$ use the scales \eqref{eq:bit-scales} throughout. For real directions the cost of obtaining the input approximation is additional. This proposition concerns the square construction and gives no complexity bound for exact rectangular minimization. We first bound the gcd searches, then implement Section~\ref{s:lower} with rational arithmetic and count the bit operations.

\Needspace{7\baselineskip}
\subsection{The gcd search and Iwaniec's bound for Jacobsthal's function}\label{app:gcdscan}
Let $d\ge1$ and let $v,w$ be integer vectors of the same length with $\gcd(d,v,w)=1$, where the gcd includes all entries. Test $z=0,1,\ldots$ in order and stop at
\[
 z_*=\min\{z\in\Z_{\ge0}:\gcd(d,v+zw)=1\}.
\]
The search takes exactly $z_*+1$ tests. Iwaniec's bound controls both this cost and the size of the coefficient $z_*$ used in the Smith basis change. Storjohann~\cite[Section~2.1]{bitsto} considers the scalar search under the stronger assumption $\gcd(v,w)=1$.

\lead{The bound we use.}
For $n\ge1$, Jacobsthal's function $j(n)$ is the least positive integer $\ell$ such that every $\ell$ consecutive integers include one coprime to $n$. In particular $j(1)=1$. Iwaniec's unconditional estimate~\cite[p.~226]{bitiwa} implies the following bound (see also~\cite[(0.1)]{bithag}).
\begin{equation}\label{eq:jacobsthal}
 j(n)\ll \log^2(2n).
\end{equation}
For prime powers $j(n)=2$. If $n$ has $\omega\ge2$ distinct prime factors, then $j(n)-1$ is the longest run of integers each divisible by one or more of those primes. Iwaniec bounds its length by $O((\omega\log\omega)^2)$. Since $n\ge(\omega+1)!\ge(\omega/2)^{\omega/2}$, we have $\omega\log\omega\ll\log(2n)$.

\lead{A translation by the Chinese remainder theorem.}
For a prime $p\mid d$, failure at $p$ means that every coordinate of $v+zw$ vanishes modulo $p$. If some coordinate of $w$ is nonzero modulo $p$, it determines the only possible residue of $z$. If all vanish, some coordinate of $v$ is nonzero modulo $p$, so failure is impossible. Call $p$ active if a failing residue $a_p$ exists.

Let $d'$ be the product of the active primes, with empty product one. By the Chinese remainder theorem choose $\tau$ with $\tau\equiv-a_p\pmod p$ for every active $p$. Then
\[
 \gcd(d,v+zw)=1\quad\Longleftrightarrow\quad \gcd(d',\tau+z)=1 .
\]
Among $\tau,\tau+1,\ldots,\tau+j(d')-1$ at least one integer is coprime to $d'$. Thus, writing $s=\lceil\log_2(2d)\rceil$ and using $d'\mid d$, we obtain from \eqref{eq:jacobsthal}
\begin{equation}\label{eq:jacobsearch}
 \boxed{\quad z_*+1\le j(d')\ll\log^2(2d')\le\log^2(2d)\ll s^2 .\quad}
\end{equation}
If $d'=1$ the first test succeeds. The algorithm just takes gcds. It never computes $d'$, $\tau$ or the implied constant.

\lead{Example.}
Take $d=420$, $v=(2,32)$ and $w=(1,1)$. The two coordinates of $v+zw$ differ by $30$, so
\[
 \gcd(420,2+z,32+z)=\gcd(30,2+z).
\]
Here $d'=30$ and $\tau=2$. The integers $2,3,4,5,6$ all fail and $7$ succeeds, even though $7\mid420$. Thus $z_*=5$. The reduced residues $1,7,11,13,17,19,23,29$ modulo $30$ have largest cyclic gap six, so the search takes exactly $j(30)=6$ tests.

\lead{Where the exponent $2$ enters Theorem~\ref{th:rate}.}
For the scalar pivot in Section~\ref{s:smith}, use $d=d_j$, $v=a$ and $w=a_j$. The pivot invariant is $\gcd(d_j,a,a_j)=1$. Since $d_j\mid\chi$, \eqref{eq:jacobsearch} gives $z_j+1\ll b_\chi^2$. The quadratic factor enters the column bound in \eqref{eq:weightedSmith}. In \eqref{eq:bit-errors} the resulting factor $b_\nu^{2t}$ in the second term cancels against the same factor in $q=x^{t+2}b_\nu^{2t}$, leaving $x^{-1}$. Appendix~\ref{app:bitaccount} uses the same test count to bound the running time.

\lead{The initial Smith multipliers.}
The vector test also constructs the initial Smith multipliers. At a nonsingular square stage of positive determinant divide out the positive gcd of all entries, obtaining $F$. For size one we are done. Otherwise take $d=\det F$ and successively add multiples of columns $j=2,\ldots,n$ to the first. Use the same invariant with the current first column and column $j$ as vectors and with $d_j$ the gcd of $d$ and the entries strictly to the right of column $j$. At the end the gcd of the first column is coprime to $d$ and divides $d$ by determinant expansion. Thus it is one.

Use extended Euclidean row operations to send this column to the first coordinate vector, clear the first row off the diagonal, and recurse on the trailing block. For a pair $(u,v)\ne(0,0)$ with positive gcd $c$, take the two rows $(p,q),(-v/c,u/c)$ with $pu+qv=c$. This has determinant one. Skip zero pairs. Restore the common factor to every invariant factor on return. This proves the divisibility chain. Track both multipliers and reverse the diagonal if needed by paired signed permutations. All Smith reductions, including those in Section~\ref{s:rational}, precede the shift trials.

\Needspace{7\baselineskip}
\subsection{Rational block corrections}\label{app:bitround}
Work in the balanced orientation of Section~\ref{s:overview}. Let $\xi_*=\nu^{h/\ell}$ in this orientation, and let $\sigma=\gamma$ for the unit lower triangular construction or $\sigma=\min(h,2)\gamma$ for a fixed rational target after reduction. Choose
\[
 e_0=\nu^{-\sigma},\qquad n=\lfloor\log_2(1/e_0)\rfloor,\qquad e=2^{-n},\qquad
 s_*=\lfloor\xi_*\rfloor .
\]
Thus $e_0\le e<2e_0$. Use this $e$ in the rational shifts and product adjustment of Section~\ref{s:rational}. Keep the exact scale $\xi_*$ during balancing. For a valid balancing step, comparisons of a positive rational times $\xi_*^{\pm1}$ with a rational reduce to comparing $\ell$th powers. The pending pivot $w$ is rational by the determinant formula. Check the positivity of every required pivot before dividing.

\lead{The mesh can change the first pivot.}
Take $t=2$, $r=1$, $\xi_*=\sqrt{\nu}=9\cdot4^a$ for an integer $a\ge1$, unit target diagonal and shifts $(1,-1)$. The first pivot is $\nint((1+e)\xi_*)$. The ideal mesh $e_0=\nu^{-1/4}=1/(3\cdot 2^a)$ gives $\xi_*+3\cdot2^a$, whereas the dyadic mesh $e=2^{-(a+1)}$ gives $\xi_*+9\cdot2^{a-1}$. Both calculations use the exact $\xi_*$.

\lead{Normalization for the correction.}
For the balanced integer matrix $A$ use $X=A/s_*$ in the block equations. The multiplier relative to $A/\xi_*$ is $1+\rho=\xi_*/s_*$, with $0\le\rho\le 2/\xi_*=O(e)$. All upper bounds in the block profile persist, since they are multiplied by this same scalar and $\nu^{-\sigma}\le e$. In a diagonal block write the expansion of $A/\xi_*$ as $D_i+e(f_iD_i+E_i)$. The new remainder is
\[
                 E_i'=(1+\rho)E_i+(\rho/e)D_i+\rho f_iD_i .
\]
It is uniformly bounded independently of the fixed shifts once $e\max_i f_i^2\le1$. In fact the product adjustment is $O(e^2\max_i f_i^2)$ and the original balancing error is $O(\nu^{-1/\ell})=O(e)$. This verifies the required independence before choosing the shift gaps. At the end, returning from $s_*$ to $\xi_*$ adds $O(e)$ on bounded targets.

\lead{Cost of rounding.}
With this normalization, $G$, the coefficients of $\mathcal R$ and $\alpha$ defining the map in \eqref{eq:griditeration} are rational. The iteration from zero has exactly $n$ steps. Its stored entries are multiples of $2^{-n}$ of absolute value at most one. The final rounding to multiples of $m_0$ is separate. By Section~\ref{s:lower} the resulting residual is $O(e)$ for fixed suitable shifts. In the uniform case $m_0=1$. On the rational branch the diagonal blocks and $m_0$ may depend on the exact target, so the fast rational error estimate is asserted only for each fixed target.

\lead{Why the rational threshold depends on the target.}
For an integer $a\ge2$, put $m=a(a+1)$ and $U_a=\diag((a+1)/a,a/(a+1))$. Although $U_a\to I_2$, the entries of $mU_a$ on the diagonal are coprime squares, so its Smith entries are $1,m^2$. Section~\ref{s:rational} first gives $I_2-e_{21}/m$. Clearing denominators in this single group gives a matrix with an entry $-1$ and determinant $m^2$. Hence the second reduction gives $\diag(1/m,m)$. The singleton blocks have $m_0=m$, so the sufficient condition $m_0e\le2$ in Section~\ref{s:lower} is not uniform in $a$. The uniform triangular construction always has $m_0=1$.

\lead{Finding the shifts.}
Fix a list of distinct rational shifts with groupwise weighted sum zero as in Section~\ref{s:rational}, depending only on the partition. Try common multipliers $j=1,\ldots,b_\nu$ in order, restarting from the same data. Reject a trial if a shifted factor is nonpositive, a required operation is undefined or the integral certificate fails. No test for contraction is required.

For a completed trial write $A'_j$ for its corrected integer output, $W$ for the reduced target and $c_{1,j},c_{2,j}$ for the largest absolute shear coefficients in balancing and correction, respectively, with empty maxima zero. Assign the rational score
\[
 \operatorname{score}(j)=\max\left\{\htm{A'_j/s_*-W}/e,\quad
               c_{1,j}/\max(s_*,\nu/s_*),\quad e c_{2,j}\right\}.
\]
Give discarded trials score $+\infty$. Retain the first finite minimum, using the original Smith diagonal if there is none.

By Section~\ref{s:lower} we can first bound the block data and the rounded corrections, then fix one integer multiplier $j_0$ giving sufficient gaps, and finally take $\nu$ large. The bounds are uniform for the bounded unit lower triangular family. For a fixed rational target they may depend on that target. The trial $j_0$ succeeds eventually, with bounded score by the balancing and correction estimates. For all sufficiently large $\nu$ we have $b_\nu\ge j_0$, so the selected index $\widehat j$ satisfies
\[
 \operatorname{score}(\widehat j)=\min_{1\le j\le b_\nu}\operatorname{score}(j)\le\operatorname{score}(j_0)\ll1 .
\]
The certificate gives admissibility. The score bounds the balancing coefficients by $O(\max(s_*,\nu/s_*))$ and the correction coefficients by $O(e^{-1})$. It also gives $A'_{\widehat j}/s_*=W+O(e)$, so multiplication by $s_*/\xi_*=1+O(e)$ preserves the error order. Undo the fixed basis changes and the complementary orientation as in Sections~\ref{s:rational} and~\ref{s:overview}.

\lead{A minimum need not come from a contraction.}
In the unit lower triangular construction take $W=I_2$, $r=1$, $\nu=65536$, $s_*=256$, $e=1/16$ and shifts $(j,-j)$. For $j=1$ the pivot is $272$ and the row coefficient is $\nint(\nu/272)=241$. Thus
\[
 A=\begin{pmatrix}272&-1\\-16&241\end{pmatrix},\qquad
 z\longmapsto z+\frac{16-31z-z^2}{32},\qquad z=B/e .
\]
Indeed the lower entry after applying the two shears is $\nu-(241-z)(272+z)$. Substitution in \eqref{inc} gives the displayed unrounded update. Its maximum absolute derivative on $[-16,16]$ is $33/32$. Yet zero maps to $1/2$, which rounds to zero under ties to even. Thus $A'_1=A$. The scaled entrywise error is $1$, the balancing term is $272/256$ and the correction term vanishes, giving $\operatorname{score}(1)=17/16$. Every other completed trial has pivot $256+16j\ge288$, so its score is at least $288/256$. Thus the selected trial has a noncontractive unrounded map.

\Needspace{9\baselineskip}
\lead{Exceptional inputs.}
When $x<1$, $\chi<2$ or $qd_t<2$ in the uniform construction, use the original diagonal on that branch. Make the same provision for any undefined quantity in size two. The large-$\nu$ estimates exclude all these failures eventually, uniformly on the specified bounded family. In every branch keep the left and right multipliers, checking their determinants and product. In the complementary orientation use
\[
 \nu(P D Q)^{-1}=Q^{-1}(\nu D^{-1})P^{-1}
\]
for the unnormalized Smith diagonal $D$, and reorder the diagonal by paired permutations.

\lead{Size of the asymptotic scale.}
Polynomial running time alone gives little information about accuracy at moderate input lengths. For $\nu=2^p$ with integer $p\ge1$, the scale $x$ in \eqref{eq:bit-scales} satisfies
\[
 x\ge2\quad\Longleftrightarrow\quad
 2^p\ge 2^{2\ell u_t}(p+1)^{2\ell v_t}.
\]
The first such $p$ is $1654$ for $(t,r)=(3,1)$ and $8213$ for $(5,2)$, by successive integer comparisons. These thresholds concern $x$ alone.

\Needspace{7\baselineskip}
\subsection{Bit count and input precision}\label{app:bitaccount}
\lead{Size two.}
In Section~\ref{s:uniform2} let $x_0=\lfloor\nu^{1/10}\rfloor$. Use the last continued fraction convergent $p/q$ of the rational slope $\alpha$ with $q\le x_0$. If inexact, the preceding convergent $p'/q'$ and next complete quotient $\lambda$ give
\[
 |q\alpha-p|=1/(q\lambda+q')\le 1/q_{\rm next}<1/x_0
\]
by the determinant-one recurrence. The exact case gives zero error. From $qs-pi=1$, $0\le i<q$, use $j=\lceil(x_0-i)/q\rceil$ to obtain the required primitive row in one step. The shifted product uses $\psi=\nu-\sqrt\nu\,y$ with rational $y$. Compare $2\sqrt{uv\psi}$ with integers by squaring after checking signs. Once its ceiling $c$ is known, compare $\sqrt{c^2-4uv\psi}$ with rational thresholds in the same way to round the line parameter. Each remaining sign of $a+b'\sqrt\nu$ for rational $a,b'$ takes one more comparison of squares when the signs oppose. This handles ties exactly.

\lead{Size of the operands.}
All stored integers and rational numerators and denominators have $O_t(b_{\rm in})$ bits. The scales and their fixed powers have this size by their formulas. Each Smith stage on $b_0$-bit entries has determinant of $O_t(b_0)$ bits, mixing coefficients of $O_t(\log(2b_0))$ bits and pairwise B\'ezout matrices of $O_t(b_0)$ bits. The latter bound follows from the Euclidean recurrence, whose final zero row has absolute coefficients $|v|/c,|u|/c$ and bounds earlier coefficients up to one. There are $O_t(1)$ pair reductions, clearings and recursive stages. Clearing rational denominators, taking cofactors and multiplying a fixed number of matrices likewise increase bit lengths by at most a fixed factor per stage.

Across an iteration only the clipped grid point is retained, with numerator bounded by $2^n$. Each update uses a fixed number of rational operations on it and the unchanged block data. Rebuild the next block from the integral matrix. Thus no growing chain of fractions is stored, even for failed trials. Store the best finite score as a rational number and compare by cross multiplication. Reuse the Smith reductions and restart each trial from the original data. For the uniform shear word, the Euclidean operations of Section~\ref{s:cost} can be recorded during reduction and the bounded-depth commutators emitted directly.

\lead{Operation counts.}
Use ordinary binary arithmetic, with nearest-integer ties to even. Multiplication and division on $O_t(b_{\rm in})$-bit operands cost $O_t(b_{\rm in}^2)$. The same bound holds for an entire extended Euclidean calculation. After ordering the two positive inputs, the quotient bit lengths sum to $O_t(b_{\rm in})$ because the logarithms of successive input ratios telescope and the nonzero remainder halves at least every two steps. Division yielding a $j$-bit quotient and the accompanying coefficient updates take $O_t(b_{\rm in}(j+1))$ by long division and multiplication by that quotient. Zeros and signs require only initial or final adjustments.

Each gcd test, including forming the candidate vector, costs $O_t(b_{\rm in}^2)$ bit operations. For each of the $O_t(1)$ Smith and pivot searches, the modulus $d$ satisfies $s=\lceil\log_2(2d)\rceil=O_t(b_{\rm in})$. Hence \eqref{eq:jacobsearch} gives the total search cost
\[
 \underbrace{O_t(1)}_{\text{searches}}\quad\cdot\quad
 \underbrace{O_t(b_{\rm in}^2)}_{\text{tests per search}}\quad\cdot\quad
 \underbrace{O_t(b_{\rm in}^2)}_{\text{bit operations per test}}
 =O_t(b_{\rm in}^4).
\]

Integer parts and nearest integers of fixed rational powers, including the scales of Sections~\ref{s:diagonal} and~\ref{s:general}, use $O_t(b_{\rm in})$ comparisons by doubling and binary search. Each uses $O_t(b_{\rm in}^2)$ work by fixed powers and sign tests. This includes $y_i=\nint(qs_i/\chi^{1/t})$ in the diagonal sweep. For example, the integer $x$ in \eqref{eq:bit-scales} is the largest integer $z\ge0$ with $z^{2\ell u_t} b_\nu^{2\ell v_t}\le\nu$. The rational sweep target $W$ is computed from the integers $y_i,q$. Counting discarded trials as well, there are $O_t(b_\nu)$ balancing trials with $O_t(1)$ such roundings each, and $O_t(b_\nu^2)$ rational block updates in total at $O_t(b_{\rm in}^2)$ cost each. Thus the work beyond the searches is $O_t(b_{\rm in}^4)$.

The different branches may be run separately. For a rational direction run the uniform construction and the fixed-target construction, including the applicable special families if desired. For completed candidates $B_1,B_2$ compare the squared errors after multiplying by $\xi^2$. Their difference is
\[
 \norm{B_1}_F^2-\norm{B_2}_F^2-2\xi\ip{U}{B_1-B_2}.
\]
The coefficients are rational, so a sign check and comparison of $t$th powers suffice. Retain the first candidate in case of equality. This proves Proposition~\ref{prop:bitcost}.

\lead{Real targets.}
For bounded real $U$, take a dyadic approximation $A$ of length $O_t(b_\nu)$ with $\htm{A-U}\le\nu^{-1}$. Multilinearity gives $\det A=1+O(\nu^{-1})$. For large $\nu$ divide the first row of $A$ by $\det A$ to obtain a rational direction with the same error order. For triangular inputs round only the strict lower part, and for positive diagonal inputs recover the last entry by the reciprocal product. This suffices for the family rates by the triangle inequality, with the cost of obtaining the input added separately. The fixed rational rate uses the exact rational direction.

\Needspace{9\baselineskip}
\section*{Declaration of generative AI and AI-assisted technologies}
The author used OpenAI's Codex to assist in exploring mathematical constructions, developing and refining proofs, reviewing related literature, implementing computational checks, and preparing the manuscript. The author has independently examined the mathematical arguments, verified the claims and references, and assumes full responsibility for the contents of this article.

\Needspace{10\baselineskip}
\phantomsection

\end{document}